\documentclass[11pt,reqno,oneside]{amsart}
\usepackage[T1]{fontenc}
\usepackage{lmodern}
\usepackage[letterpaper,textwidth=445pt,textheight=654pt,centering]{geometry}
\usepackage{amssymb,mathtools,graphicx,microtype}
\usepackage{tikz,tikz-cd}
\definecolor{linkink}{RGB}{21,60,101}
\usepackage[unicode,hidelinks,bookmarksdepth=2,linktoc=all]{hyperref}
\hypersetup{pdfauthor={Anonymous},
 pdftitle={One-ended Cayley graphs with uniqueness threshold one},
 pdfsubject={Uniqueness of infinite clusters in Bernoulli bond and site percolation}}
\usepackage{bookmark}
\allowdisplaybreaks[1]
\numberwithin{equation}{section}
\theoremstyle{plain}
\newtheorem{theorem}{Theorem}[section]
\newtheorem{proposition}[theorem]{Proposition}
\newtheorem{corollary}[theorem]{Corollary}
\newtheorem{lemma}[theorem]{Lemma}
\newtheorem{example}[theorem]{Example}
\theoremstyle{definition}
\newtheorem{question}[theorem]{Question}
\newcommand{\Pp}{\mathbb P}

\newcommand{\id}{\mathrm{id}}
\newtheorem{definition}[theorem]{Definition}
\theoremstyle{remark}
\newtheorem{remark}[theorem]{Remark}
\renewcommand{\theenumi}{\arabic{enumi}}
\renewcommand{\labelenumi}{(\theenumi)}
\begin{document}
\title[One-ended Cayley graphs and uniqueness]{One-ended Cayley graphs with uniqueness threshold one}
\author{Lu-Jing Huang\qquad Pengfei Tang}
\thanks{\emph{L.-J. Huang:}
School of Mathematics and Statistics \& Key Laboratory of Analytical Mathematics and Applications
(Ministry of Education), Fujian Normal University, Fuzhou, China.
  \texttt{huanglj@fjnu.edu.cn}}
\thanks{\emph{P. Tang:} 
Center for Applied Mathematics and KL-AAGDM, Tianjin University, Tianjin, 300072, China. \texttt{pengfei\_tang@tju.edu.cn}}

\begin{abstract}
There exists a finitely generated one-ended nonamenable group whose Cayley graph with respect to any finite symmetric generating set has uniqueness threshold one
for both Bernoulli bond and site percolation. 
This answers a question of Benjamini and Schramm \cite{bs} and disproves
a conjecture of Lyons \cite{lyons}. The group is constructed using Bass--Serre theory
as a
direct limit of groups with infinitely many ends. A variant of this construction yields a cubic counterexample.
\end{abstract}
\maketitle
\tableofcontents
\clearpage

\section{Introduction}\label{sec:intro}

Let $G=(V,E)$ be an infinite, connected, locally finite simple graph.
For Bernoulli bond percolation on $G$ with parameter $p\in[0,1]$, each edge is open independently with probability $p$.
Denote by $\Pp_p$ the corresponding probability measure and by $N_p$ the number of infinite open clusters.
We also define the critical probability
$p_c=p_c(G)$ and the uniqueness threshold $p_u=p_u(G)$ by
\begin{equation}\label{eq:thresholds}
p_c=\inf\left\{p\in[0,1]:\Pp_p(N_p>0)=1\right\}
\quad\text{and}\quad
p_u=\inf\left\{p\in[0,1]:\Pp_p(N_p=1)=1\right\}.
\end{equation}
Additionally, for Bernoulli site percolation, each vertex is open independently with probability $p$, and the open clusters are the connected components of the subgraph induced by the open vertices.
We denote the corresponding thresholds by $p_c^{\mathrm s}$ and $p_u^{\mathrm s}$.
When there is no ambiguity, we use $\Pp_p$ and $N_p$ for either model.

Since $G$ is connected, we have $\Pp_1(N_1=1)=1$. The question we are interested in this paper is whether $p_u<1$, that is, whether there exists $p<1$ such that $\Pp_p(N_p=1)=1$.
We first explain how this question is related to the number
of ends of $G$.

Denote by $\operatorname{Aut}(G)$ the group of automorphisms of $G$.
We say that $G$ is \emph{transitive} if for any $x,y\in V$
there exists $\gamma\in\operatorname{Aut}(G)$ such that $\gamma x=y$.
Moreover, $G$ is said to have \emph{one end} if for any finite $K\subset V$, the graph $G\setminus K$ has exactly one infinite connected component.
Suppose that $G$ is transitive and fix $x\in V$.
For any $y\in V$, we write $x\leftrightarrow y$ if $x$ and $y$ are connected by an open path, and write $x\leftrightarrow\infty$ if $x$ belongs to
an infinite open cluster. Then by transitivity, it is easy to see that
\[
\theta(p):=\Pp_p(x\leftrightarrow\infty)
=\Pp_p(y\leftrightarrow\infty)
\qquad\text{for all }y\in V.
\]
In either model, the connection probability
$\Pp_p(x\leftrightarrow y)$, viewed as a function of $x$ and $y$,
is called the \emph{two-point function}.
If $\Pp_p(N_p=1)=1$, then $\theta(p)>0$ and any two vertices
belonging to infinite open clusters are almost surely connected.
Hence, by the
FKG inequality~\cite{fkg}, for all $y\ne x$,
\begin{equation}\label{eq:transitive-lower}
\Pp_p(x\leftrightarrow y)
\geq \Pp_p(x\leftrightarrow\infty,\ y\leftrightarrow\infty)
\geq \theta(p)^2.
\end{equation}

Suppose now that $G$ has more than one end.
We briefly recall why $p_u=1$ in this case~(see \cite[Section~8]{hps} for more details).
By transitivity and the construction in the proof of { Lemma~\ref{prop:many}} below, there exists a finite set $C\subset E$ such that for each $n\geq1$,
we can find $y_n\ne x$ and $n$ pairwise disjoint translates
$C_1,\ldots,C_n$ of $C$, each separating $x$ from $y_n$.
Let $\xi$ denote the set of open edges.
Since every path from $x$ to $y_n$ must contain at least one edge of each $C_i$, it follows from the independence of the edge states that for any fixed $p<1$,
\begin{align*}
\Pp_p(x\leftrightarrow y_n)
&\leq \Pp_p\bigl(\xi\cap C_i\ne\varnothing
\text{ for all }1\leq i\leq n\bigr)
=\big[1-(1-p)^{|C|}\big]^n\longrightarrow0
\qquad\text{as }n\to\infty.
\end{align*}
Combining this with \eqref{eq:transitive-lower}, we can see that $\Pp_p(N_p=1)<1$ for every $p<1$, and hence $p_u=1$.
Therefore, for a transitive graph, having one end is necessary for $p_u<1$.
This leads naturally to the following question of Benjamini and Schramm~\cite[Question~3]{bs}.

\begin{question}\label{q:one-end}
	Does every one-ended transitive graph satisfy $p_u<1$?
\end{question}

Lyons formulated the nonamenable case of Question~\ref{q:one-end}
as a conjecture. For $A\subseteq V$, let
$
\partial_E A=\{\{x,y\}\in E:x\in A,\ y\notin A\}
$
denote the edge boundary of $A$. A graph $G$ is called
\emph{nonamenable} if its edge isoperimetric constant is strictly
positive, i.e.,
\begin{equation*}\label{eq:isoperimetry}
\kappa(G):=
\inf_{A\subseteq V:\,0<|A|<\infty}
\frac{|\partial_E A|}{|A|}>0.
\end{equation*}
If  $\kappa(G)=0$, we say that  $G$ is \emph{amenable}.
\theoremstyle{plain}
\newtheorem{conjecture}[theorem]{Conjecture}
\begin{conjecture}[Lyons~{\cite[Conjecture~3.6]{lyons}}]\label{conj:lyons}
	Every one-ended nonamenable transitive graph satisfies $p_u<1$.
\end{conjecture}

In light of what is known for amenable graphs, Conjecture~\ref{conj:lyons}
is equivalent to an affirmative answer to Question~\ref{q:one-end}.
Indeed, every one-ended transitive graph has superlinear growth
and hence satisfies $p_c<1$ by a theorem of Duminil-Copin, Goswami,
Raoufi, Severo and Yadin~\cite[Theorem~1.3]{dgrsy}.
See also Hutchcroft and Tointon~\cite[Theorem~1.7]{ht} for a
quantitative estimate. If the graph is amenable, the Burton--Keane
uniqueness theorem~\cite{bk} in its transitive-graph form
\cite[Theorem~7.6]{lp} gives $p_u=p_c<1$.

In this paper, we disprove Lyons' conjecture and thereby give
a negative answer to Question~\ref{q:one-end} by constructing a
one-ended nonamenable Cayley graph with $p_u=1$.

In order to state the result, let
$\Gamma$ be a finitely generated group with identity $\id$.
A set $S\subseteq\Gamma\setminus\{\id\}$ is called a
\emph{finite symmetric generating set} of $\Gamma$ if
\[
|S|<\infty,\qquad S=S^{-1}\quad\text{and}\quad
\langle S\rangle=\Gamma,
\]
where $S^{-1}=\{s^{-1}:s\in S\}$. Denote by
$\operatorname{Cay}(\Gamma,S)$ the graph with vertex set $\Gamma$
and edge set $\{\{x,xs\}:x\in\Gamma,\ s\in S\}$. We call
$\Gamma$ \emph{one-ended} if $\operatorname{Cay}(\Gamma,S)$ has
one end for some, equivalently every, finite symmetric generating
set $S$.

A discrete group $\Gamma$ is called \emph{amenable} if it admits a left-invariant mean, that is, a finitely additive probability measure $\mu$ on all subsets of $\Gamma$ satisfying $\mu(gA)=\mu(A)$ for every $g\in\Gamma$ and $A\subseteq\Gamma$. This notion of amenability for groups and graphs agree in this  setting. More precisely, the group $\Gamma$ is amenable if and only if  $\operatorname{Cay}(\Gamma,S)$ is amenable as a graph for some, or equivalently every, finite symmetric generating set $S$ of $\Gamma$. 
This follows from the theorem of Soardi and Woess, stated in greater generality by Benjamini, Lyons, Peres and Schramm~\cite[Theorem~3.4]{blps}.

By the invariance under left translations, we have
for both bond and site percolation,
\[
\inf_{x,y\in\Gamma:\, x\ne y}\Pp_p(x\leftrightarrow y)
=\inf_{y\in\Gamma\setminus\{\id\}}\Pp_p(\id\leftrightarrow y).
\]
Therefore, in view of \eqref{eq:transitive-lower}, it suffices to construct a one-ended group for which the right-hand side vanishes for every $p<1$.

\begin{theorem}\label{thm:example}
	There exists a finitely generated, one-ended, nonamenable group
	$\Gamma_\infty$ such that for any finite symmetric generating set
	$S$ of $\Gamma_\infty$, we have
	\[
	p_u=p_u^{\mathrm s}=1
	\qquad\text{on }\operatorname{Cay}(\Gamma_\infty,S).
	\]
	Moreover, $\Gamma_\infty$ can be generated by two elements of
	order four.
\end{theorem}

We next explain the role of the choice of the generating set
$S$ in Theorem~\ref{thm:example}.
Recall that Lyons and Schramm~\cite[Theorem~6.1]{ls} proved that for a fixed finitely generated group, the property $p_u<1$ is independent of the choice of the finite symmetric generating set.
Consequently, in order to establish $p_u=1$ in Theorem~\ref{thm:example}, it suffices to verify this for one such generating set.

In addition, since $\operatorname{Cay}(\Gamma_\infty,S)$
is $|S|$-regular, it is natural to ask how small the degree of a counterexample to Question~\ref{q:one-end} can be.
By the last assertion of Theorem~\ref{thm:example}, we may take $S=\{a,a^{-1},b,b^{-1}\}$, where $a$ and $b$ are two generators of order four.
This gives a $4$-regular counterexample.
By modifying the initial group in our construction, we further obtain a $3$-regular counterexample, as stated in
Corollary~\ref{cor:cubic} below.
We mention that this is optimal, since an infinite connected $2$-regular graph is a doubly infinite path and hence
has two ends.

\subsection{Related work}

Recall from \eqref{eq:thresholds} that $p_c\leq p_u\leq1$.
For nonamenable graphs, the question of which of these two
inequalities are strict has also been studied in the more general
setting of quasi-transitive graphs. Here $G$ is said to be
\emph{quasi-transitive} if the action of $\operatorname{Aut}(G)$
on $V$ has finitely many orbits.

For nonamenable quasi-transitive graphs, OpenAI~\cite{oa}
reports $p_c<p_u$ for bond percolation in a recent preprint.
In a separate preprint, Pei~\cite{pei} reports the analogous
inequality $p_c^{\mathrm s}<p_u^{\mathrm s}$ for site percolation.
Our proofs do not rely on either result. We focus on the other
inequality, namely, whether $p_u<1$. In particular, for the
graphs in Theorem~\ref{thm:example}, we have almost surely
infinitely many infinite open clusters for each fixed $p\in(p_c,1)$
for bond percolation and each fixed $p\in(p_c^{\mathrm s},1)$
for site percolation, see Section~\ref{subsec:criterion}.

We next recall some sufficient conditions for $p_u<1$
in the nonamenable setting.

For a one-ended Cayley graph of a finitely \textit{presented} group,
Babson and Benjamini~\cite{bb} proved that $p_u<1$ by studying
the connectivity of minimal cutsets. See also Tim\'ar~\cite{timarcut}.
It follows, in particular, that the group $\Gamma_\infty$ in
Theorem~\ref{thm:example} cannot be finitely presented.

Other examples for which $p_u<1$ include one-ended nonamenable
planar transitive graphs~\cite{bsplane}, Cartesian products of two
infinite transitive graphs~\cite{hps,peres}, and Cayley graphs
of infinite Kazhdan groups and of certain wreath products~\cite{ls}.
Moreover, Hutchcroft and Tointon~\cite[Corollary~1.9]{ht} proved
that $p_u<1$ if the internal isoperimetric dimension of $G$ is
greater than $6+2\sqrt{7}$. Here the isoperimetric inequality is
required to hold uniformly within the finite induced subgraphs of
an exhaustion of $G$. For further results on Question~\ref{q:one-end}
and on percolation at $p_u$, we refer to
\cite[pp.~4290--4291]{ht} and \cite[Section~1]{hpanu}.

\subsection{Outline of the proof}

Recall that  on a transitive graph with more than
one end, for every $m\geq1$, one can find two
vertices separated by $m$ pairwise disjoint
translates of a fixed finite separating set.
For each $p<1$, the probability of connecting
these two vertices tends to zero as $m\to\infty$.
Our main idea is to construct a sequence of
groups $(\Gamma_n)_{n\geq0}$ such that each
$\Gamma_n$ has infinitely many ends, whereas
the limiting group $\Gamma_\infty$ has only
one end. The main difficulty is to preserve
the decay of connection probabilities when
passing to the limit.

By Corollary~\ref{cor:generating-set} below, to establish
the percolation assertions of
Theorem~\ref{thm:example}, it suffices to find
a finite symmetric generating set $S$ of
$\Gamma_\infty$ such that, for Bernoulli site
percolation on $\operatorname{Cay}(\Gamma_\infty,S)$,
\begin{equation}\label{eq:main-two-point}
 \inf_{y\in\Gamma_\infty\setminus\{\id\}}
 \Pp_p(\id\leftrightarrow y)=0
 \qquad\text{for every }p\in[0,1).
\end{equation}
This reduction relies on the two-point function
criterion for uniqueness, the quasi-isometry
invariance of $p_u^{\mathrm s}<1$ and the
correspondence between bond percolation on a
graph and site percolation on its line graph
(see Section~\ref{sec:comparison}).

\smallskip
\noindent\emph{Construction of the approximating groups.}
We start with the free product of two cyclic
groups of order four, i.e., 
\[
 \Gamma_0=C_4*C_4
 =\langle a,b\mid a^4=b^4=\id\rangle,
\]
and take $S=\{a,a^{-1},b,b^{-1}\}$.
As illustrated in Figure~\ref{fig-freeprod},
the Cayley graph $\operatorname{Cay}(\Gamma_0,S)$
consists of four-cycles arranged in a tree-like
structure, with adjacent cycles intersecting at
a single site. In Section~\ref{sec:groups}, we will 
construct a sequence of quotients
\[
 \Gamma_0\xrightarrow{\pi_0}\Gamma_1
 \xrightarrow{\pi_1}\Gamma_2
 \xrightarrow{\pi_2}\cdots
\]
and take $\Gamma_\infty$ to be their direct limit.
We use the same notation for the images of
$a$, $b$ and $S$ under the quotient maps.

For each $n\geq0$, the group $\Gamma_n$ is
obtained by successively amalgamating finite
$2$-groups along a finite path $X_n$, with
each edge group of order $2^n$.
Then by Bass--Serre theory, we can see that the Cayley graph of
$\Gamma_n$ is covered by finite sets of sites,
called \emph{bags}, indexed by the vertices
of a tree $T_n$. Each bag is a left coset of
a vertex group of $X_n$, and for every
$f=\{t,t'\}\in E(T_n)$, the intersection
$
 C_f:=B_t\cap B_{t'}
$
is a separating set given by a left coset of
the corresponding edge group. In particular, we have 
$|C_f|=2^n$.

To pass from $\Gamma_n$ to $\Gamma_{n+1}$,
we enlarge each edge group to a subgroup of
twice its order in each of the two adjacent
vertex groups. We then insert a new finite
$2$-group containing both enlarged subgroups
and amalgamate along them. The construction
depends on an integer parameter $N_n$ for which
arbitrarily large admissible values are available
(see Section~\ref{subsec:induction}).
Moreover, the quotient map $\pi_n$ is injective on each
vertex group of $X_n$, and every edge group of
$X_{n+1}$ has order $2^{n+1}$.

For each fixed $n$, along a ray in $T_n$
starting at a vertex whose bag contains $\id$,
one can find arbitrarily many pairwise disjoint
sets $C_f$, since infinitely many of them are
distinct left cosets of the same edge group.
Consequently, for every $m\geq1$, there exists
$y_m\in\Gamma_n\setminus\{\id\}$ such that
every path from $\id$ to $y_m$ intersects
$m$ pairwise disjoint separating sets, each
of cardinality $2^n$. By independence, we can get 
\[
 \Pp_p^{\Gamma_n}(\id\leftrightarrow y_m)
 \leq\left[1-(1-p)^{2^n}\right]^m
 \rightarrow0
 \qquad\text{as }m\to\infty
\]
for every fixed $n\geq0$ and $p<1$.
The same estimate holds even if all sites outside
the union of these separating sets are declared
open (see Lemma~\ref{lem:initial-separation}).

\smallskip
\noindent\emph{One-endedness of the limiting group.}
Although each $\Gamma_n$ has infinitely many ends
as presented in  Proposition~\ref{prop:many-ends-before-limit},
we will show that $\Gamma_\infty$ has only one end.
The key observation is that, while increasing the
size of the separating sets weakens the above
probability estimate, their growth allows us to
rule out the existence of more than one end
in the limiting group.

More precisely, let $A_v$ denote the vertex group
at $v\in V(X_n)$. By construction, the natural
quotient map $\pi_{n,\infty}:\Gamma_n\to\Gamma_\infty$
is injective on each $A_v$. Identifying these
groups with their images in $\Gamma_\infty$,
we have
\[
 \Gamma_\infty=\langle A_v:v\in V(X_n)\rangle
\]
and
\[
 |A_v\cap A_w|\geq 2^n
 \qquad\text{for every }\{v,w\}\in E(X_n).
\]

Suppose, to the contrary, that $\Gamma_\infty$
has more than one end. By Hamann, Lehner,
Miraftab and R\"uhmann~\cite[Corollary~4.3]{hlmr},
the Cayley graph of $\Gamma_\infty$ admits a
splitting tree-decomposition. As we show in
Section~\ref{subsec:limit}, the induced action
of $\Gamma_\infty$ on the associated tree
$\mathcal T$ has no global fixed vertex and
satisfies
\[
 M:=\sup_{f\in E(\mathcal T)}
 |\operatorname{Stab}_{\Gamma_\infty}(f)|<\infty.
\]
Choose $n$ such that $2^n>M$. Since each $A_v$
is finite and has order greater than $M$, it
must fix a vertex $u_v$ of $\mathcal T$. Indeed,
a finite group acting on a tree either fixes a
vertex or preserves an edge. For every
$\{v,w\}\in E(X_n)$, the subgroup $A_v\cap A_w$
fixes both $u_v$ and $u_w$. If $u_v\ne u_w$,
then every edge on the unique path joining them
has a stabilizer of order at least $2^n>M$,
leading to a contradiction. Thus $u_v=u_w$. Since $X_n$
is connected and the vertex groups generate
$\Gamma_\infty$, the whole group fixes a common
vertex of $\mathcal T$, leading to a contradiction.

Finally, the construction ensures that the
natural surjection
$
 C_4*C_4\rightarrow C_2*C_4
$ 
factors through $\Gamma_\infty$. Since $C_2*C_4$
is nonamenable, so is $\Gamma_\infty$.

\smallskip
\noindent\emph{Controlling detours in the quotients.}
The main difficulty in establishing
\eqref{eq:main-two-point} is that a path in a
quotient may bypass the image of a separating
set in the original Cayley graph, as illustrated
in Example~\ref{ex:first-detour}. Even if the two
Cayley graphs agree on a large ball containing
the separating set, a path in the quotient may
leave this ball and return on the other side
of the separating set.

To overcome this difficulty, we introduce an
auxiliary connection probability. For distinct
sites $x,y\in\Gamma$ and a finite set
$F\subseteq\Gamma$ containing $x$ and $y$,
let $\tau_{p,F}^\Gamma(x,y)$ denote the probability
that $x$ and $y$ are connected when the sites
in $F$ are independently open with probability
$p$ and all sites outside $F$ are declared open.
Set
\[
 \widehat\tau_p^\Gamma(x,y)
 =\inf_{\{x,y\}\subseteq F\subseteq\Gamma:\,
                    |F|<\infty}
 \tau_{p,F}^\Gamma(x,y)
 \geq\Pp_p^\Gamma(x\leftrightarrow y).
\]
The separating-set estimate above yields
\[
 \inf_{y\in\Gamma_n\setminus\{\id\}}
 \widehat\tau_p^{\Gamma_n}(\id,y)=0,
 \qquad n\geq0,\ p<1.
\]

The key estimate is a comparison of these
auxiliary connection probabilities before and
after taking a quotient. 
To do this, fix $\Gamma=\Gamma_n$
and let $\pi_N:\Gamma\to\Gamma^+(N)$ be the
quotient map corresponding to an admissible
parameter $N$. We show in Lemma~\ref{lem:transfer}
that, for every $y\in\Gamma\setminus\{\id\}$
and $p<1$, we have $\pi_N(y)\ne\id$ for all
sufficiently large admissible $N$ and
\[
 \limsup_{N\to\infty}
 \widehat\tau_p^{\Gamma^+(N)}(\id,\pi_N(y))
 \leq\widehat\tau_p^\Gamma(\id,y).
\]

The proof relies on an auxiliary graph $Y$
whose vertices index the images of the bags
under the quotient map. The only simple cycles
in $Y$ are polygons of length $2N$. Each edge
carries a label consisting of $2^n$ sites at
which a change of bag can occur, and the labels
on each polygon are pairwise disjoint
(see Section~\ref{subsec:geometry}).

The key observation is that a detour around an
edge of a polygon must traverse all the remaining
edges of that polygon. Each of these edges has
probability $(1-p)^{2^n}$ of having an entirely
closed label, in which case no open path can
change bags across it. Since the labels are
pairwise disjoint, the probability of such a
detour tends to zero as the polygon length
$2N$ tends to infinity.

Fix a finite set $F\subseteq\Gamma$ containing
$\id$ and $y$. By applying this observation to
a bounded number of polygons near the image of
$F$, we show that, with probability tending to
one, every excursion outside a suitable neighborhood
must return along the same edge by which it left
(see Figure~\ref{fig:extension}). The two crossing
sites can then be lifted and joined in the original
Cayley graph by a path avoiding $F$. Since all
sites outside $F$ are declared open, this allows
us to replace each excursion by an open path
and obtain the desired comparison.

\smallskip
\noindent\emph{Passing to the limit.}
Let $p_j\uparrow1$ with $p_j<1$ and let
$(\varepsilon_j)_{j\geq0}$ be a summable sequence
of positive numbers. For each $j\geq0$, choose
$y_j\in\Gamma_j\setminus\{\id\}$ such that
$
 \widehat\tau_{p_j}^{\Gamma_j}(\id,y_j)
 <\varepsilon_j.
$ 
When passing from $\Gamma_n$ to $\Gamma_{n+1}$,
we choose $N_n$ sufficiently large so that, for
every $0\leq j\leq n$, the image of $y_j$
remains nontrivial and the corresponding
auxiliary connection probability increases
by at most $\varepsilon_n$. Writing $y_j^{(m)}$
for the image of $y_j$ in $\Gamma_m$, we obtain
\[
 \Pp_{p_j}^{\Gamma_m}
 \left(\id\leftrightarrow y_j^{(m)}\right)
 \leq\varepsilon_j+\sum_{n=j}^{m-1}\varepsilon_n,
 \qquad m\geq j.
\]
The above bound passes to
$\Gamma_\infty$ by first considering open paths
in a fixed ball and then letting its radius tend
to infinity. Since $p_j\uparrow1$, for every
$p<1$ and all sufficiently large $j$, we have
\[
 \Pp_p^{\Gamma_\infty}
 \left(\id\leftrightarrow y_j^{(\infty)}\right)
 \leq\varepsilon_j+\sum_{n=j}^{\infty}\varepsilon_n
 \longrightarrow0
 \qquad\text{as }j\to\infty,
\]
where $y_j^{(\infty)}\ne\id$ denotes the image
of $y_j$ in $\Gamma_\infty$.
This proves \eqref{eq:main-two-point}
(see Proposition~\ref{prop:choice}).

Finally, replacing the initial free product
$C_4*C_4$ by $C_8*C_2$ allows us to carry out
the same construction with one generator of
order two, yielding the cubic example in
Corollary~\ref{cor:cubic}.

\section{Preliminaries}\label{sec:comparison}

In this section, we collect some preliminary results on Bernoulli percolation.
Our main purpose is to show that for any infinite connected locally finite quasi-transitive graph,
\begin{equation}\label{eq:main}
 p_u<1\quad\Longleftrightarrow\quad p_u^{\mathrm s}<1.
\end{equation}
This is the analogue for the uniqueness threshold of the classical equivalence $p_c<1\iff p_c^{\mathrm s}<1$ for graphs
of bounded degree (see Grimmett~\cite[Theorem~1.33]{grimmett}).
In view of \eqref{eq:main}, it suffices to prove
$p_u^{\mathrm s}=1$ in Theorem~\ref{thm:example}.
In Section~\ref{subsec:many}, we also give a direct proof of the fact that $p_u=p_u^{\mathrm s}=1$ for quasi-transitive graphs with more than one end.
The argument will motivate the construction of our counterexample in Sections~\ref{sec:groups} and~\ref{sec:separate}.

Throughout this section, let $G=(V,E)$ be an infinite, connected, locally finite quasi-transitive graph.
We denote by
$d_G$ the graph distance on $G$ and by $G[W]$ the subgraph of $G$ induced by $W\subseteq V$. Note that quasi-transitivity and local finiteness imply that
\[
 \Delta=\Delta(G):=\sup_{x\in V}\deg_G(x)<\infty.
\]
For both Bernoulli bond and site percolation on $G$, we denote by $\Pp_p^G$ the corresponding probability measure with parameter $p$ and by $N_p$ the number of infinite open clusters.
We omit the superscript $G$ whenever the underlying graph is clear from the context.

\subsection{A two-point function criterion for uniqueness}\label{subsec:criterion}

For Bernoulli bond percolation, by the
monotonicity theorem of H\"aggstr\"om and Peres~\cite{hp}
and Schonmann~\cite{sch}, we have
\begin{equation}\label{eq:uniqueness-above}
 \Pp_p(N_p=1)=1
 \qquad\text{for any }p\in(p_u,1].
\end{equation}
Moreover, by H\"aggstr\"om, Peres and Schonmann
\cite[Theorem~1.2]{hps},
\begin{equation*}\label{eq:nonuniqueness-phase}
 \Pp_p(N_p=\infty)=1
 \qquad\text{for any }p\in(p_c,p_u).
\end{equation*}
The same statements hold for Bernoulli site percolation with
$p_c$ and $p_u$ replaced by $p_c^{\mathrm s}$ and
$p_u^{\mathrm s}$, respectively. See also the survey of
H\"aggstr\"om and Jonasson~\cite{hj}.

In order to compare the uniqueness thresholds for bond and
site percolation, we will use the following criterion in terms
of the two-point function. It is a consequence of the
connectivity decay theorem of Lyons and Schramm
\cite[Theorem~4.1]{ls} and its extension to quasi-transitive
graphs by Tang~\cite[Theorem~1.3 and Remark~1.4]{tang}.

\begin{lemma}\label{lem:criterion}
Let $G$ be an infinite  quasi-transitive graph. For Bernoulli bond or site percolation on $G$ and every fixed
$p\in[0,1]$,
\begin{equation*}\label{eq:connectivity}
 \Pp_p(N_p=1)=1
 \quad\Longleftrightarrow\quad
 \inf_{x,y\in V:\,x\ne y}\Pp_p(x\leftrightarrow y)>0.
\end{equation*}
\end{lemma}

%

\subsection{Quasi-isometry invariance for site percolation}\label{subsec:qi}

Let $G$ and $G'$ be two infinite, connected, locally finite quasi-transitive graphs that are quasi-isometric.
Lyons and Schramm~\cite[Remark~6.3]{ls} observed that
\[
 p_u(G)<1\quad\Longleftrightarrow\quad p_u(G')<1.
\]
As noted in~\cite[Remark~6.3]{ls}, this observation was also made independently by Peres.

In Section~\ref{subsec:bond-site}, we will compare bond and site percolation on $G$ by considering site percolation on $G$ and its line graph.
To this end, we need the analogous result for site percolation.
For completeness, we give a proof below by adapting the coupling argument of Lyons and Schramm \cite[Theorem~6.1 and Remark~6.2]{ls}.

\begin{lemma}\label{prop:qi}
Let $G$ and $H$ be quasi-isometric quasi-transitive graphs. Then
\[
 p_u^{\mathrm s}(G)<1\quad\Longleftrightarrow\quad p_u^{\mathrm s}(H)<1.
\]
\end{lemma}

\begin{proof}
By symmetry, it suffices to show that
$p_u^{\mathrm s}(G)<1$ implies $p_u^{\mathrm s}(H)<1$.
The idea is to construct a coupling that transfers open connections
in $G$ to open connections in $H$.

Let $f:V(G)\to V(H)$ be a quasi-isometry. That is, there exist
constants $A\geq1$ and $B\geq0$ such that for any $x,y\in V(G)$,
\begin{equation}\label{eq:qi-distance}
 A^{-1}d_G(x,y)-B
 \leq d_H(f(x),f(y))
 \leq A d_G(x,y)+B
\end{equation}
and
\[
 \sup_{z\in V(H)}\inf_{x\in V(G)}
 d_H(z,f(x))\leq B.
\]
For each $x\in V(G)$, denote
$
 U_x=B_H(f(x),A+B)
$
for simplicity,
where $B_H(z,r):=\{w\in V(H):d_H(z,w)\leq r\}$.
It follows from the definition of $f$ that
\begin{equation}\label{eq:qi-cover}
 \bigcup_{x\in V(G)}U_x=V(H)
 \quad\text{and}\quad
 U_x\cap U_y\ne\varnothing
 \quad\text{whenever }\{x,y\}\in E(G).
\end{equation}

For each $z\in V(H)$, denote by
$
 I_z=\{x\in V(G):z\in U_x\}.
$
We claim that
\begin{equation}\label{eq:qi-bounds}
 m:=\sup_{x\in V(G)}|U_x|<\infty
 \quad\text{and}\quad
 n:=\sup_{z\in V(H)}|I_z|<\infty.
\end{equation}
Indeed, the first inequality follows from the bounded degree
of $H$. To see the second, note that for any $x,y\in I_z$,
\[
 d_H(f(x),f(y))
 \leq d_H(f(x),z)+d_H(z,f(y))
 \leq 2(A+B).
\]
Combining this with \eqref{eq:qi-distance}, we obtain
$
 d_G(x,y)\leq A(2A+3B).
$
Consequently, for any $x\in I_z$,
$
 I_z\subseteq B_G(x,A(2A+3B)),
$
which, together with the bounded degree of $G$, yields the
second inequality in \eqref{eq:qi-bounds}.

Suppose now that $p_u^{\mathrm s}(G)<1$. Fix
$p\in(p_u^{\mathrm s}(G),1)$ and set $t=p^{1/m}$ and $q=1-(1-t)^n<1$.
Let
\[
 \{\xi_{x,z}:x\in V(G),\ z\in U_x\}
\]
be a family of independent Bernoulli random variables with
parameter $t$. For $x\in V(G)$ and $z\in V(H)$, define
\[
 X_x=\min_{w\in U_x}\xi_{x,w}
 \quad\text{and}\quad
 Y_z=\max_{y\in I_z}\xi_{y,z}.
\]
Note that the random variables in each of the two families
$X=(X_x)_{x\in V(G)}$ and $Y=(Y_z)_{z\in V(H)}$ are independent.
Moreover, by \eqref{eq:qi-bounds},
\begin{align*}
 \Pp(X_x=1)
 &=t^{|U_x|}\geq t^m=p,\\
 \Pp(Y_z=1)
 &=1-(1-t)^{|I_z|}
 \leq 1-(1-t)^n=q.
\end{align*}
Since the variables within $X$ and $Y$ are independent, it
follows by coupling with independent uniform random variables
that $X$ stochastically dominates Bernoulli site percolation
on $G$ with parameter $p$, whereas $Y$ is stochastically
dominated by Bernoulli site percolation on $H$ with parameter
$q$. In particular, for any increasing events
$\mathcal A\subseteq\{0,1\}^{V(G)}$ and
$\mathcal B\subseteq\{0,1\}^{V(H)}$, we have
\begin{equation}\label{eq-stocdom}
 \Pp_p^G(\mathcal A)\leq\Pp(X\in\mathcal A)
 \quad\text{and}\quad
 \Pp(Y\in\mathcal B)\leq\Pp_q^H(\mathcal B).
\end{equation}
From this, the key observation is that for any $x\in V(G)$ and $z\in U_x$,
\begin{equation}\label{eq:qi-coupling}
 X_x\leq\xi_{x,z}\leq Y_z.
\end{equation}
In particular, if $X_x=1$, then $Y_z=1$ for all $z\in U_x$.

In the following, for $x,y\in V(G)$, we write $x\xleftrightarrow{X}y$
if there exists a path in $G$ joining $x$ to $y$ along
which all vertices are $X$-open. We define
$z\xleftrightarrow{Y}w$ analogously for $z,w\in V(H)$.
Fix distinct $z,w\in V(H)$. By \eqref{eq:qi-cover}, there
exist $x,y\in V(G)$ such that $z\in U_x$ and $w\in U_y$.
Suppose first that $x\ne y$. If
$\gamma=(x_0,x_1,\ldots,x_k)$ is an $X$-open path in $G$
with $x_0=x$ and $x_k=y$, then by \eqref{eq:qi-coupling},
\[
 \bigcup_{i=0}^k U_{x_i}
 \subseteq\{v\in V(H):Y_v=1\}.
\]
Since each $U_{x_i}$ is connected and
$U_{x_i}\cap U_{x_{i+1}}\ne\varnothing$ for all $0\leq i<k$,
the above union is connected and contains both $z$ and $w$.
It follows that
\[
 \left\{x\xleftrightarrow{X}y\right\}
 \subseteq\left\{z\xleftrightarrow{Y}w\right\}.
\]
By \eqref{eq-stocdom}, we obtain
\begin{align*}
 \Pp_q^H(z\leftrightarrow w)
 \geq \Pp\left(z\xleftrightarrow{Y}w\right)
 \geq \Pp\left(x\xleftrightarrow{X}y\right)
 \geq \Pp_p^G\left(x\leftrightarrow y\right).
\end{align*}
In addition, if $x=y$, then $z,w\in U_x$ and hence
\[
 \Pp_q^H(z\leftrightarrow w)
 \geq \Pp(X_x=1)\geq p.
\]
Combining the above two cases, we have
\begin{equation}\label{eq:qi-comparison}
 \inf_{z,w\in V(H):\, z\ne w}
 \Pp_q^H(z\leftrightarrow w)
 \geq
 \min\left\{p,\,
 \inf_{x,y\in V(G):\, x\ne y}
 \Pp_p^G(x\leftrightarrow y)\right\}.
\end{equation}
Since $p>p_u^{\mathrm s}(G)$, it follows from the site version of
\eqref{eq:uniqueness-above} and Lemma~\ref{lem:criterion} that the right-hand side of
\eqref{eq:qi-comparison} is strictly positive.
Applying Lemma~\ref{lem:criterion} again, we conclude that
$
 p_u^{\mathrm s}(H)\leq q<1.
$
Hence, the proof is complete.
\end{proof}

\subsection{Proof of \texorpdfstring{\eqref{eq:main}}{the bond--site equivalence}}\label{subsec:bond-site}

We are now ready to prove \eqref{eq:main}. The main idea is to apply Lemma~\ref{prop:qi} to $G$ and its line graph $L(G)$.

Recall that the line graph $L(G)$ of $G=(V,E)$ is the graph
with vertex set $E$ and edge set
\[
 E(L(G))=\{\{e,f\}:e,f\in E,\ e\ne f,\ e\cap f\ne\varnothing\}.
\]
We first recall the classical correspondence between Bernoulli
bond percolation on $G$ and Bernoulli site percolation on $L(G)$
(see, e.g., Grimmett~\cite[Section~1.6]{grimmett}).

Let $\xi\subseteq E$ be the set of open edges in Bernoulli
bond percolation on $G$ with parameter $p$. Since $V(L(G))=E$,
we may also regard $\xi$ as a Bernoulli site percolation
configuration on $L(G)$ with the same parameter $p$.
For any distinct $e,f\in\xi$, we have
\[
 \begin{aligned}
 &e\text{ and }f\text{ belong to the same open cluster in }G\\
 &\Longleftrightarrow\
 e\text{ and }f\text{ belong to the same connected component
 of }L(G)[\xi].
 \end{aligned}
\]
Consequently, the map
$
\mathcal C\longmapsto E(\mathcal C)
$
gives a one-to-one correspondence between the open clusters
of $G$ containing at least one edge and the open clusters
of $L(G)$. Moreover, for any such cluster $\mathcal C$,
\[
 |V(\mathcal C)|=\infty
 \quad\Longleftrightarrow\quad
 |E(\mathcal C)|=\infty.
\]
In particular, the numbers of infinite open clusters in the
two configurations coincide. It follows that
\begin{equation}\label{eq:line-identity}
 p_u(G)=p_u^{\mathrm s}(L(G)).
\end{equation}

We next show that $L(G)$ is quasi-transitive and quasi-isometric
to $G$. Since $G$ is locally finite and quasi-transitive,
there are only finitely many orbits of edges under the action
of $\operatorname{Aut}(G)$. As each automorphism of $G$ induces
an automorphism of $L(G)$, we see that $L(G)$ is also
quasi-transitive. Moreover, $L(G)$ and $G$ are quasi-isometric, as is readily seen by mapping each edge of $G$ to either of its endpoints.

Combining \eqref{eq:line-identity} with Lemma~\ref{prop:qi},
we obtain
\[
 p_u(G)<1
 \quad\Longleftrightarrow\quad
 p_u^{\mathrm s}(L(G))<1
 \quad\Longleftrightarrow\quad
 p_u^{\mathrm s}(G)<1.
\]
This completes the proof of \eqref{eq:main}.

We conclude this subsection with the following consequence
of Lemmas~\ref{lem:criterion} and~\ref{prop:qi}, together
with \eqref{eq:main}. Recall that the invariance of the
condition $p_u<1$ under a change of the finite generating
set was proved by Lyons and Schramm~\cite[Theorem~6.1]{ls}.
For a finite symmetric generating set $S$ of $\Gamma$, we write $\Pp_p^S$ for the law of Bernoulli percolation on $\operatorname{Cay}(\Gamma,S)$.

\begin{corollary}\label{cor:generating-set}
Let $\Gamma$ be an infinite finitely generated group.
Suppose that for some finite symmetric generating set $S$
of $\Gamma$ and for Bernoulli site percolation on
$\operatorname{Cay}(\Gamma,S)$, we have
\[
 \inf_{y\in\Gamma\setminus\{\id\}}
 \Pp_p^S(\id\leftrightarrow y)=0
 \qquad\text{for every }p<1.
\]
Then for any finite symmetric generating set $S'$ of
$\Gamma$ and for both Bernoulli bond and site percolation
on $\operatorname{Cay}(\Gamma,S')$, we have
\[
 \inf_{y\in\Gamma\setminus\{\id\}}
 \Pp_p^{S'}(\id\leftrightarrow y)=0
 \qquad\text{for every }p<1.
\]
In particular,
$
 p_u(\operatorname{Cay}(\Gamma,S'))
 =p_u^{\mathrm s}(\operatorname{Cay}(\Gamma,S'))=1.
$
\end{corollary}

\begin{proof}
For simplicity, we write
$
 G=\operatorname{Cay}(\Gamma,S)
 \ \text{and}\
 G'=\operatorname{Cay}(\Gamma,S').
$
By our assumption and Lemma~\ref{lem:criterion}, we have
$p_u^{\mathrm s}(G)=1$.

Let $d_S$ and $d_{S'}$ denote the graph distances on $G$
and $G'$, respectively, and set
\[
 L=\max\left\{
 \max_{s\in S}d_{S'}(\id,s),\
 \max_{s'\in S'}d_S(\id,s')
 \right\}<\infty.
\]
For any $x,y\in\Gamma$, we have
$
 L^{-1}d_S(x,y)\leq d_{S'}(x,y)\leq Ld_S(x,y).
$
Thus $G$ and $G'$ are quasi-isometric. Applying
Lemma~\ref{prop:qi} and \eqref{eq:main}, we obtain
$
 p_u^{\mathrm s}(G')=p_u(G')=1.
$
Consequently, for both bond and site percolation on $G'$
and any $p<1$, it follows from transitivity and
Lemma~\ref{lem:criterion} that
\[
 \inf_{y\in\Gamma\setminus\{\id\}}
 \Pp_p^{S'}(\id\leftrightarrow y)
 =
 \inf_{x,y\in\Gamma:\ x\ne y}
 \Pp_p^{S'}(x\leftrightarrow y)=0.
\]
This completes the proof.
\end{proof}

\subsection{Graphs with more than one end}\label{subsec:many}

Recall that H\"aggstr\"om, Peres and Schonmann~\cite[Section~8]{hps}
proved that for any quasi-transitive graph $G$ with more than
one end, we have $p_u(G)=1$. As noted in the introduction
of~\cite{hps}, their argument also applies to Bernoulli site
percolation, yielding $p_u^{\mathrm s}(G)=1$. The latter
conclusion also follows directly from \eqref{eq:main}.

We give a direct proof of this result, as the argument will also be used in the construction of our counterexample in Section~\ref{sec:separate}. The key observation is that
one can separate two suitably chosen vertices by arbitrarily many pairwise disjoint translates of a fixed finite vertex set.
In the proof of Lemma~\ref{lem:initial-separation}, the role
of these separating sets will be played by cosets of finite subgroups.

\begin{lemma}\label{prop:many}
Suppose that $G$ is quasi-transitive and has more than one end. Then there exist
$x\in V$, a sequence $(y_n)_{n\geq1}$ in $V\setminus\{x\}$ and
integers $m,k\geq1$ such that for all $p\in[0,1)$ and $n\geq1$,
\begin{equation}\label{eq:cuts}
 \Pp_p(x\leftrightarrow y_n)\leq
 \begin{cases}
  \big[1-(1-p)^m\big]^n & \text{for bond percolation},\\
  \big[1-(1-p)^k\big]^n & \text{for site percolation}.
 \end{cases}
\end{equation}
In particular, $p_u=p_u^{\mathrm s}=1$.
\end{lemma}

\begin{proof}
Since $G$ has more than one end, there exists a finite set
$K_0\subset V$ such that $G\setminus K_0$ has at least two
infinite connected components. Fix $o\in V$ and choose
$r<\infty$ sufficiently large such that
$
 K_0\subseteq B_G(o,r)=:K.
$
Since $G$ is locally finite, $K$ is finite and connected.
Moreover, each infinite connected component of
$G\setminus K_0$ contains an infinite connected component
of $G\setminus K$. Thus $G\setminus K$ has at least two
infinite connected components.
Fix $x\in K$
and let
\[
 k=|K|,\qquad m=|\partial_E K|
 \quad\text{and}\quad D=\operatorname{diam}_G(K).
\]
We first note that, by quasi-transitivity, there exists a
constant $R<\infty$ such that
\begin{equation}\label{eq:orbit-dense}
 \sup_{v\in V}\inf_{\gamma\in\operatorname{Aut}(G)}
 d_G(v,\gamma x)\leq R.
\end{equation}
Indeed, let $v_1,\ldots,v_\ell$ be representatives of the
vertex orbits under $\operatorname{Aut}(G)$ and set
$
 R=\max_{1\leq j\leq\ell}d_G(v_j,x).
$
For any $v\in V$, there exist $1\leq j\leq\ell$ and
$\gamma\in\operatorname{Aut}(G)$ such that $v=\gamma v_j$.
Consequently,
\[
 d_G(v,\gamma x)=d_G(\gamma v_j,\gamma x)
 =d_G(v_j,x)\leq R,
\]
which proves \eqref{eq:orbit-dense}.

We now construct, by induction, a sequence
$(\gamma_i)_{i\geq1}$ in $\operatorname{Aut}(G)$ and a decreasing sequence $(U_i)_{i\geq1}$ of infinite subsets of $V$ such that, writing $K_i=\gamma_i K$, the following properties hold.
\begin{enumerate}
 \item[(i)] $K_1=K$ and $U_i$ is an infinite connected
 component of $G\setminus K_i$ for each $i\geq1$;
 \item[(ii)] for each $i\geq1$,
 $
  K_{i+1}\subset U_i,\
  d_G(K_{i+1},V\setminus U_i)\geq2
  \ \text{and}\  U_{i+1}\subset U_i.
 $
\end{enumerate}

Let $\gamma_1$ be the identity automorphism and choose any
infinite connected component $U_1$ of $G\setminus K_1$.
Suppose that $\gamma_1,\ldots,\gamma_i$ and
$U_1,\ldots,U_i$ have been chosen. We proceed to construct
$\gamma_{i+1}$ and $U_{i+1}$.
Since $U_i$ is a connected component of $G\setminus K_i$,
we have
\[
 d_G(v,V\setminus U_i)=d_G(v,K_i)
 \qquad\text{for any }v\in U_i.
\]
Moreover, as $K_i$ is finite and $G$ is locally finite, for any $r<\infty$,
\[
 \big|\{v\in V:d_G(v,K_i)\leq r\}\big|<\infty.
\]
Combining this with $|U_i|=\infty$, we can choose $v\in U_i$
such that
$
 d_G(v,V\setminus U_i)\geq R+D+2.
$
By \eqref{eq:orbit-dense}, there exists
$\gamma_{i+1}\in\operatorname{Aut}(G)$ such that
$
 d_G(v,\gamma_{i+1}x)\leq R.
$
Now let $K_{i+1}=\gamma_{i+1}K$. Since
$
 K_{i+1}\subseteq B_G(\gamma_{i+1}x,D)
 \subseteq B_G(v,R+D),
$
we obtain
\begin{equation}\label{eq:translate-distance}
 K_{i+1}\subset U_i
 \quad\text{and}\quad
 d_G(K_{i+1},V\setminus U_i)\geq2.
\end{equation}

It remains to choose $U_{i+1}$. Note that $K_i$ is connected
and every connected component of $G\setminus K_i$ is adjacent
to $K_i$. Consequently, $G[V\setminus U_i]$ is connected.
Together with \eqref{eq:translate-distance}, this implies
that $V\setminus U_i$ is contained in a single connected
component of $G\setminus K_{i+1}$.
Since $K_{i+1}$ is a translate of $K$, the graph
$G\setminus K_{i+1}$ has at least two infinite connected
components. Thus we can choose an infinite connected component
$U_{i+1}$ of $G\setminus K_{i+1}$ such that
\[
 U_{i+1}\cap(V\setminus U_i)=\varnothing,
\]
or equivalently, $U_{i+1}\subset U_i$. This completes the
inductive construction.

For any $n\geq1$, choose $y_n\in U_n$. By construction,
for each $1\leq i\leq n$, we have
\[
 x\notin U_i\quad\text{and}\quad y_n\in U_n\subseteq U_i.
\]
Since $U_i$ is a connected component of $G\setminus K_i$,
every path from $x$ to $y_n$ must intersect $K_i$ and
traverse at least one edge in $\partial_E K_i$.
Moreover, for any $1\leq i<j\leq n$, we have
\[
 K_i\subseteq V\setminus U_{j-1}
 \quad\text{and hence}\quad
 d_G(K_i,K_j)\geq2.
\]
In particular, both families $(K_i)_{1\leq i\leq n}$ and
$(\partial_E K_i)_{1\leq i\leq n}$ consist of pairwise
disjoint sets.

We now turn to the proof of \eqref{eq:cuts}. For Bernoulli
bond percolation, denote by $\xi\subseteq E$ the set of
open edges. By independence and the fact that
$|\partial_E K_i|=m$ for all $i\geq1$, we obtain
\begin{align*}
 \Pp_p(x\leftrightarrow y_n)
 &\leq \Pp_p\bigl(\xi\cap\partial_E K_i\ne\varnothing
                  \text{ for all }1\leq i\leq n\bigr)\\
&=\prod_{i=1}^n
   \Pp_p(\xi\cap\partial_E K_i\ne\varnothing)
 =\big[1-(1-p)^m\big]^n.
\end{align*}
Similarly, for Bernoulli site percolation, denoting by
$\eta\subseteq V$ the set of open vertices, we have
\begin{align*}
 \Pp_p(x\leftrightarrow y_n)
 &\leq \Pp_p\bigl(\eta\cap K_i\ne\varnothing
                  \text{ for all }1\leq i\leq n\bigr)
 =\big[1-(1-p)^k\big]^n.
\end{align*}
This proves \eqref{eq:cuts}.

Finally, letting $n\to\infty$ in \eqref{eq:cuts}, we obtain
for both bond and site percolation and any fixed $p<1$,
\[
 \inf_{u,v\in V:\,u\ne v}
 \Pp_p(u\leftrightarrow v)
 \leq\lim_{n\to\infty}\Pp_p(x\leftrightarrow y_n)=0.
\]
It follows from Lemma~\ref{lem:criterion} that
$p_u=p_u^{\mathrm s}=1$.
\end{proof}


\section{A sequence of amalgamated products}\label{sec:groups}

Recall that in the proof of Lemma~\ref{prop:many}, we fix
a vertex $x\in V$ and a finite set $K\subset V$ and, for
each $m\geq1$, find a vertex $y_m$ separated from $x$ by
$m$ pairwise disjoint translates of $K$. This yields
\[
 \inf_{y\in V\setminus\{x\}}
 \Pp_p(x\leftrightarrow y)=0
 \qquad\text{for every }p<1.
\]
Our aim is to construct a sequence of groups whose limiting
Cayley graph has one end and still satisfies the above property.

\begin{figure}[htbp]
\centering
\begin{tikzpicture}[font=\normalfont\small,thick,line join=round]
\definecolor{bagA}{RGB}{0,91,168}
\definecolor{bagB}{RGB}{194,69,10}
\definecolor{shared}{RGB}{0,111,94}
\tikzset{site/.style={circle,inner sep=2pt,fill=#1}}
\coordinate (one) at (0,0);
\foreach \s/\dir/\col in {a/-1/bagA,b/1/bagB}{
  \coordinate (\s1) at (2*\dir,1.3);
  \coordinate (\s2) at (4*\dir,0);
  \coordinate (\s3) at (2*\dir,-1.3);
  \draw[\col] (one)--(\s1)--(\s2)--(\s3)--cycle;
}
\node[bagA] at (-2,0) {$A$};
\node[bagB] at ( 2,0) {$B$};
\foreach \s/\dir/\col/\coset in {a/-1/bagB/B,b/1/bagA/A}{
  \foreach \i/\power/\dx/\dy in {1/{}/0/.76,2/2/.90/0,3/3/0/-.76}{
    \begin{scope}[shift={(\s\i)},shift={(\dir*\dx,\dy)}]
      \draw[\col] (0,.76)--(.90,0)--(0,-.76)--(-.90,0)--cycle;
      \foreach \p in {(0,.76),(.90,0),(0,-.76),(-.90,0)}
        \node[site=\col] at \p {};
      \node[\col] at (0,0) {$\s^{\power}\coset$};
    \end{scope}
  }
}
\foreach \p/\pos/\name in {a1/right/a,a2/right/a^2,a3/right/a^3,
                           b1/left/b,b2/left/b^2,b3/left/b^3}
  \node[site=shared,label distance=4pt,label={\pos:$\name$}] at (\p) {};
\node[site=shared,inner sep=2.6pt,label={[shared]below:$\id$}] at (one) {};
\end{tikzpicture}
\caption{A portion of the Cayley graph
$\operatorname{Cay}(\Gamma_0,S)$. The blue and orange cycles correspond to left cosets of $A=\langle a\rangle$ and $B=\langle b\rangle$, respectively. The two central cycles intersect only at $\id$, while the six outer cycles correspond to $a^iB$ and $b^iA$, $i=1,2,3$.
Removing $\id$ leaves two infinite connected components in the full Cayley graph.}
\label{fig-freeprod}
\end{figure}
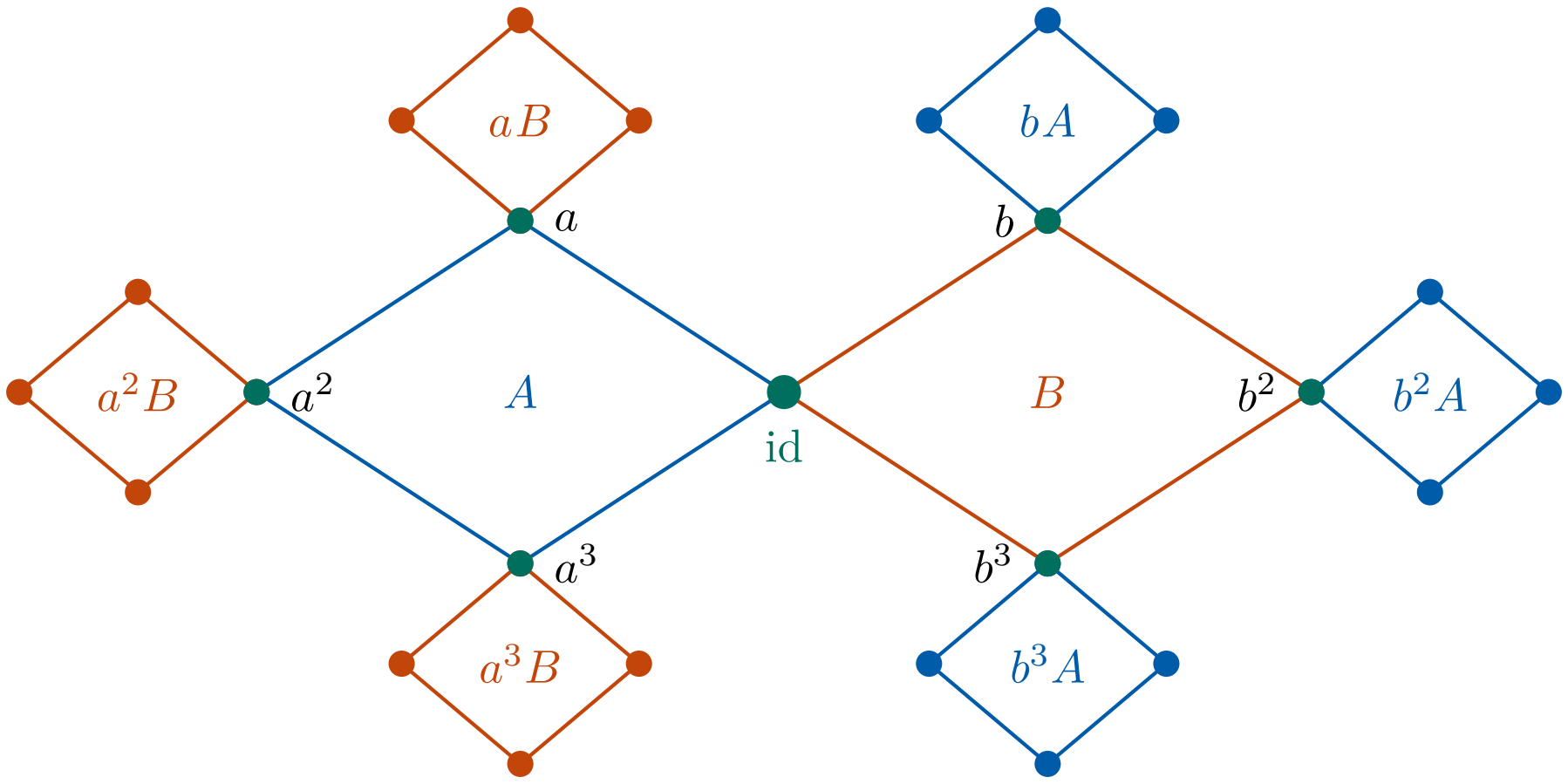

We start with a Cayley graph in which the removal of any
single vertex leaves exactly two infinite connected
components. For $j\geq1$, let $C_j$ denote the cyclic group
$\mathbb Z/j\mathbb Z$ of order $j$, written multiplicatively.
Consider the free product
\[
 \Gamma_0=C_4*C_4
 =\langle a,b\mid a^4=b^4=\id\rangle
\]
and let $S=\{a,a^{-1},b,b^{-1}\}$. We use the same notation
for the images of $a,b$ and $S$ in the subsequent quotients.
Denote the two factors of $\Gamma_0$ by $A=\langle a\rangle$
and $B=\langle b\rangle$. For any $x\in\Gamma_0$, the left
cosets
\[
 xA=\left\{x,xa,xa^2,xa^3\right\}
 \quad\text{and}\quad
 xB=\left\{x,xb,xb^2,xb^3\right\}
\]
induce two cycles of length four in
$\operatorname{Cay}(\Gamma_0,S)$ with
$xA\cap xB=\{x\}$. See Figure~\ref{fig-freeprod} for the
case $x=\id$.

We next show that the removal of $x$ separates
$xA\setminus\{x\}$ from $xB\setminus\{x\}$.
By left translation, it suffices to consider $x=\id$.
Recall that each $g\in\Gamma_0\setminus\{\id\}$ admits a
unique reduced word representation
$
 g=g_1\cdots g_k,\  k\geq1,
$
where the $g_i$ are nonidentity elements belonging
alternately to $A$ and $B$. Let
\[
 V_A=\{g\ne\id:g_1\in A\}
 \quad\text{and}\quad
 V_B=\{g\ne\id:g_1\in B\}.
\]
Clearly,
$
 \Gamma_0\setminus\{\id\}=V_A\sqcup V_B.
$
Since each step in $\operatorname{Cay}(\Gamma_0,S)$
corresponds to right multiplication by an element of $S$,
the first factor of the reduced word remains in the same
group along any path avoiding $\id$. Hence there is no
edge between $V_A$ and $V_B$.
For any $g=g_1\cdots g_k\in V_A$, successively cancelling
$g_k,\ldots,g_2$ gives a path in $V_A$ from $g$ to $g_1$.
Since $A\setminus\{\id\}$ is connected, so is $V_A$.
The same holds for $V_B$.
Moreover, both sets are infinite, since
\[
 (ab)^m\in V_A
 \quad\text{and}\quad
 (ba)^m\in V_B
 \qquad\text{for all }m\geq1.
\]
Consequently, $V_A$ and $V_B$ are precisely the two infinite
connected components of
$\operatorname{Cay}(\Gamma_0,S)\setminus\{\id\}$.

We now generalize the above construction by replacing the
four-cycles with finite sets of vertices whose intersections
increase in size while retaining the separation property.
Starting with $\Gamma_0$, we construct in
Section~\ref{subsec:induction} a sequence of groups and
surjective homomorphisms
\begin{equation}\label{eq-induct}
 \Gamma_0\xrightarrow{\pi_0}\Gamma_1
 \xrightarrow{\pi_1}\Gamma_2
 \xrightarrow{\pi_2}\cdots
\end{equation}
and denote by $\Gamma_\infty$ the direct limit of this
sequence (see Section~\ref{subsec:limit} below).

More precisely, for each $n\geq0$, we construct a tree
$T_n$ and a family of finite subsets
$(B_t)_{t\in V(T_n)}$ of $\Gamma_n$, called \emph{bags},
such that
\[
 \Gamma_n=\bigcup_{t\in V(T_n)}B_t.
\]
For each $f=\{t,t'\}\in E(T_n)$, the intersection
$
 C_f=B_t\cap B_{t'}
$
is a left coset of a subgroup of $\Gamma_n$ of order $2^n$
and separates the two sides of $f$ in the sense of
Lemma~\ref{lem:bag-separator}. For $n=0$, the bags are
the vertex sets of the four-cycles described above, and
each $C_f$ is a singleton.

As we will see in the proof of
Lemma~\ref{lem:initial-separation}, for each fixed $n\geq0$
and any $m\geq1$, we can find $y_m\in\Gamma_n\setminus\{\id\}$
such that $\id$ and $y_m$ are separated by $m$ pairwise
disjoint sets of the form $C_f$. Since $|C_f|=2^n$, the
same argument as in the proof of Lemma~\ref{prop:many}
gives, for Bernoulli site percolation with parameter $p<1$,
\[
 \Pp_p^{\Gamma_n}(\id\leftrightarrow y_m)
 \leq\big[1-(1-p)^{2^n}\big]^m
 \longrightarrow0
 \qquad\text{as }m\to\infty.
\]

The growth of the separating sets is also crucial for
establishing the one-endedness of $\Gamma_\infty$.
Indeed, the quotient map from $\Gamma_n$ to $\Gamma_\infty$
is injective on each subgroup whose left cosets give rise
to the separating sets $C_f$. Consequently, for each
$n\geq1$, there exists a subgroup $H_n\leq\Gamma_\infty$
with $|H_n|=2^n$. In Section~\ref{subsec:limit}, we use
the fact that $|H_n|\to\infty$, together with the above
tree structure, to prove that $\Gamma_\infty$ has one end.
We also establish its nonamenability. Both conclusions
hold for every admissible choice of the parameters.

It remains to choose the parameters so that
$p_u(\operatorname{Cay}(\Gamma_\infty,S))=1$.
The difficulty is that the above estimate is not uniform
in $n$. Indeed, for any fixed $m\geq1$ and $p\in(0,1)$,
\[
 \lim_{n\to\infty}\big[1-(1-p)^{2^n}\big]^m=1.
\]
Moreover, even if $C_f$ separates $x$ and $y$ in
$\operatorname{Cay}(\Gamma_n,S)$, its image $\pi_n(C_f)$
need not separate $\pi_n(x)$ and $\pi_n(y)$ in
$\operatorname{Cay}(\Gamma_{n+1},S)$.

In Section~\ref{subsec:geometry}, we describe how paths
bypassing $\pi_n(C_f)$ can arise in the quotient.
Using this description, we choose the parameters
inductively in Section~\ref{sec:separate} so that, for
Bernoulli site percolation on
$\operatorname{Cay}(\Gamma_\infty,S)$,
\begin{equation*}\label{eq:site-target}
 \inf_{y\in\Gamma_\infty\setminus\{\id\}}
 \Pp_p^{\Gamma_\infty}(\id\leftrightarrow y)=0
 \qquad\text{for every }p<1.
\end{equation*}
The assertion of Theorem~\ref{thm:example} concerning
percolation then follows from
Corollary~\ref{cor:generating-set}.

\subsection{Paths of groups, Bass--Serre trees and separating sets}\label{subsect-trees}

In this subsection, we explain how to construct groups
whose Cayley graphs admit the tree decomposition described
above. More precisely, we use Bass--Serre theory to associate
a tree with a group obtained by successively amalgamating
groups along a finite path. We then show how the edges of
this tree give rise to separating sets in the Cayley graph.

We begin with the simplest case of two groups sharing
a common subgroup.

\smallskip
\noindent\textbf{Amalgamated products.}
Let $A$, $B$ and $C$ be groups and let
$
 i:C\hookrightarrow A
 \ \text{and}\
 j:C\hookrightarrow B
$
be two embeddings, that is, injective group homomorphisms.
The \emph{free product of $A$ and $B$ with amalgamation
over $C$}, denoted by $A*_C B$, is obtained from the free
product $A*B$ by imposing the additional relations
\[
 i(c)=j(c)\qquad\text{for all }c\in C.
\]
In other words, we identify the two copies $i(C)$ and $j(C)$
of $C$ element by element, while retaining the relations
within each factor
(see Serre~\cite[Chapter~I, \S1.2]{serre}).
In particular, if $C=\{\id\}$, then
$
 A*_C B=A*B,
$
as in the case of our initial group $\Gamma_0=C_4*C_4$.

We will use two basic properties of amalgamated products.
The first gives a normal form for their elements, while
the second allows us to construct homomorphisms by
specifying their restrictions to the two factors.

\begin{theorem}[Normal form for amalgamated products]
\label{thm:normal-form}
Let $A$, $B$ and $C$ be as above. Identify $C$ with its
images in $A$ and $B$ under $i$ and $j$, respectively.
Let $S_A$ and $S_B$ be sets of representatives of the
right cosets of $C$ in $A$ and $B$, respectively, chosen
so that $\id\in S_A\cap S_B$. Thus
\[
 A=\bigsqcup_{s\in S_A}Cs
 \quad\text{and}\quad
 B=\bigsqcup_{s\in S_B}Cs.
\]
Then every $g\in A*_C B$ admits a unique representation
\begin{equation}\label{eq:normal-form}
 g=c\,s_1\cdots s_m,\qquad c\in C,\quad m\geq0,
\end{equation}
where the $s_i$ belong alternately to
$S_A\setminus\{\id\}$ and $S_B\setminus\{\id\}$.
In particular, the following statements hold.
\begin{enumerate}
\item[(1)] The natural homomorphisms
$
 A\rightarrow A*_C B
 \ \text{and}\
 B\rightarrow A*_C B
$
are injective. Identifying $A$ and $B$ with their images
in $A*_C B$, we have
$
 A\cap B=C.
$

\item[(2)] For any $m\geq1$ and any $g_1,\ldots,g_m$
belonging alternately to $A\setminus C$ and
$B\setminus C$, we have
$
 g_1\cdots g_m\notin C.
$
In particular, $g_1\cdots g_m\ne\id$.
\end{enumerate}
\end{theorem}

\begin{proof}
The existence and uniqueness of the representation
\eqref{eq:normal-form} follow from
Serre~\cite[Chapter~I, \S1.2, Theorem~1]{serre}.
For (1), every element of $A$ has a unique representation
$cs$, where $c\in C$ and $s\in S_A$, and similarly for $B$.
By uniqueness of the normal form, the natural homomorphisms
from $A$ and $B$ into $A*_C B$ are injective.
Moreover, an element of $A\setminus C$ and an element
of $B\setminus C$ have distinct normal forms, since their
nontrivial representatives belong to different factors.
Hence $A\cap B=C$.

To prove (2), write $g_m=c_ms_m$, where $c_m\in C$
and $s_m\ne\id$. Proceeding from right to left, we write
$
 g_i c_{i+1}=c_i s_i,\  i=m-1,\ldots,1,
$
where $c_i\in C$ and $s_i$ is the representative of the
corresponding right coset. Since $g_i\notin C$ and
$c_{i+1}\in C$, we have $g_i c_{i+1}\notin C$ and hence
$s_i\ne\id$. Consequently,
$
 g_1\cdots g_m=c_1s_1\cdots s_m
$
is a normal form of length $m\geq1$. By uniqueness,
$g_1\cdots g_m\notin C$.
\end{proof}

The following universal property (see Serre~\cite[Chapter~I, \S1.1]{serre}) will be used in
Section~\ref{subsec:induction} to construct the quotient
maps between successive groups.

\begin{proposition}[Universal property of amalgamated products]
\label{thm:universal-amalgam}
Let $A$, $B$, $C$, $i$ and $j$ be as above. Let $L$ be
a group and let
$
 f_A:A\rightarrow L
 \ \text{and}\
 f_B:B\rightarrow L
$
be two homomorphisms satisfying
\begin{equation}\label{eq:amalgam-compatibility}
 f_A\circ i=f_B\circ j.
\end{equation}
Then there exists a unique homomorphism
$
 f:A*_C B\rightarrow L
$
such that
$
 f|_A=f_A
 \ \text{and}\
 f|_B=f_B.
$
Equivalently, the following diagram commutes.
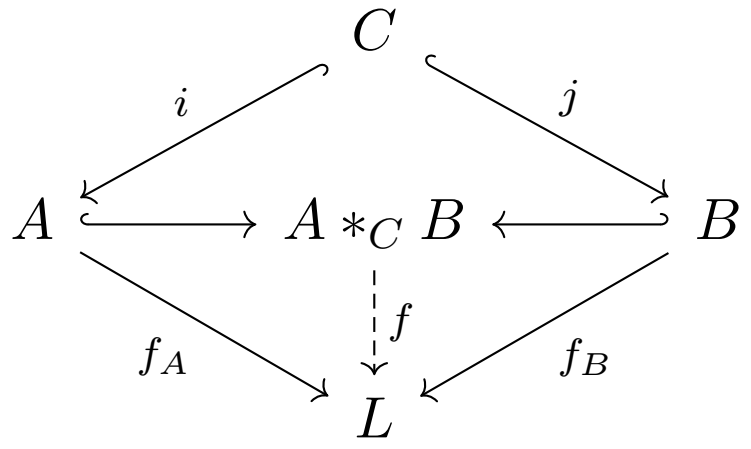
\[
\begin{tikzcd}[column sep=3em,row sep=1.8em]
 & C \arrow[dl,hook,"i"'] \arrow[dr,hook,"j"] & \\
 A \arrow[r,hook] \arrow[dr,"f_A"'] &
 A*_C B \arrow[d,dashed,"f"] &
 B \arrow[l,hook'] \arrow[dl,"f_B"] \\
 & L &
\end{tikzcd}
\]
\end{proposition}

\begin{proof}
By the universal property of the free product, there
exists a unique homomorphism
$\widetilde f:A*B\to L$ whose restrictions to $A$ and
$B$ are $f_A$ and $f_B$, respectively.
By \eqref{eq:amalgam-compatibility},
\[
 \widetilde f(i(c)j(c)^{-1})
 =f_A(i(c))f_B(j(c))^{-1}
 =\id
 \qquad\text{for all }c\in C.
\]
Thus $\widetilde f$ induces a homomorphism
$f:A*_C B\to L$ with the desired restrictions. In addition,
uniqueness follows since $A$ and $B$ generate $A*_C B$.
\end{proof}

Since $A*_C B$ is generated by $A$ and $B$, we have
\begin{equation*}\label{eq:amalgam-image}
 f(A*_C B)=\langle f_A(A),f_B(B)\rangle.
\end{equation*}
Consequently, $f$ is surjective if and only if
$f_A(A)$ and $f_B(B)$ generate $L$.

\smallskip
\noindent\textbf{Paths of groups.}
We now extend the above construction to a finite
collection of groups indexed by the vertices of a path.
Let $X$ be a finite path with successive vertices
$v_0,v_1,\ldots,v_m$ and edges
$
 e_i=\{v_{i-1},v_i\},\  1\leq i\leq m.
$
To each $v\in V(X)$ we assign a group $A_v$, called the
\emph{vertex group} at $v$. To each $e=\{v,w\}\in E(X)$
we assign a group $E_e$, called the \emph{edge group}
at $e$, together with two embeddings
\[
 \iota_{e,v}:E_e\hookrightarrow A_v
 \quad\text{and}\quad
 \iota_{e,w}:E_e\hookrightarrow A_w.
\]
We refer to $X$ equipped with these groups and embeddings as a \emph{path of groups}.

We associate a group $\Gamma$ with $X$ by successively
amalgamating the vertex groups along the edge groups.
More precisely, let
\[
 G_0=A_{v_0}
 \quad\text{and}\quad
 G_i=G_{i-1}*_{E_{e_i}}A_{v_i},
 \qquad 1\leq i\leq m,
\]
where the embedding of $E_{e_i}$ into $G_{i-1}$
is given by the composition
\[
 E_{e_i}\hookrightarrow A_{v_{i-1}}
 \hookrightarrow G_{i-1}.
\]
Here the second embedding is well defined by
Theorem~\ref{thm:normal-form}(1).
We then set $\Gamma=G_m$. For instance, if $X$ consists
of three successive vertices $u,v,w$, then
\[
 \Gamma=(A_u*_{E_{uv}}A_v)*_{E_{vw}}A_w.
\]

Note that $\Gamma$ is independent, up to canonical
isomorphism, of the order in which the amalgamations are
performed. Indeed, $\Gamma$ is obtained from the free
product of all vertex groups by imposing the relations
\[
 \iota_{e,v}(g)=\iota_{e,w}(g)
 \qquad\text{for all }e=\{v,w\}\in E(X)
 \text{ and }g\in E_e.
\]

The following consequence of
Proposition~\ref{thm:universal-amalgam} will be used repeatedly
in Section~\ref{subsec:induction}. 

\begin{corollary}[Universal property for paths of groups]
\label{cor:universal-path}
Let $X$ be a finite path of groups with vertex groups
$(A_v)_{v\in V(X)}$, edge groups $(E_e)_{e\in E(X)}$
and associated group $\Gamma$.
Let $L$ be a group and, for each $v\in V(X)$, let
$f_v:A_v\to L$ be a homomorphism. Suppose that
\begin{equation}\label{eq:path-compatibility}
 f_v\circ\iota_{e,v}=f_w\circ\iota_{e,w}
 \qquad\text{for every }e=\{v,w\}\in E(X).
\end{equation}
Then there exists a unique homomorphism
$f:\Gamma\to L$ satisfying
$
 f|_{A_v}=f_v
 \ \text{for all }v\in V(X).
$
Moreover,
\begin{equation}\label{eq:path-image}
 f(\Gamma)=
 \left\langle\bigcup_{v\in V(X)}f_v(A_v)\right\rangle.
\end{equation}
In particular, $f$ is surjective if and only if the
subgroups $f_v(A_v)$, $v\in V(X)$, generate $L$.
\end{corollary}

\begin{proof}
Let $f^{(0)}=f_{v_0}$. Suppose that for some
$1\leq i\leq m$ we have constructed a homomorphism
$f^{(i-1)}:G_{i-1}\to L$ satisfying
\[
 f^{(i-1)}|_{A_{v_j}}=f_{v_j},
 \qquad 0\leq j\leq i-1.
\]
By \eqref{eq:path-compatibility},
$f^{(i-1)}$ and $f_{v_i}$ agree on the two copies of
$E_{e_i}$. Hence, applying Proposition~\ref{thm:universal-amalgam},
we obtain a unique homomorphism
\[
 f^{(i)}:G_i
 \longrightarrow L
\]
extending both $f^{(i-1)}$ and $f_{v_i}$.
Proceeding inductively, we obtain the desired homomorphism
$f=f^{(m)}$.
Since $\Gamma$ is generated by the vertex groups
$(A_v)_{v\in V(X)}$, the uniqueness of $f$ and
\eqref{eq:path-image} follow immediately.
\end{proof}

\smallskip
\noindent\textbf{Group actions on trees.}
Having constructed the group $\Gamma$ from a path of
groups $X$, we next describe the tree structure associated
with this construction. A basic result of Bass--Serre
theory states that $\Gamma$ acts on a tree $T$ whose
quotient graph is isomorphic to $X$. We first recall
the relevant terminology.
Let $\Lambda$ be a group acting on a tree $T$ by graph
automorphisms, that is, suppose that we are given a
group homomorphism
$
 \Lambda\longrightarrow\operatorname{Aut}(T).
$
For each $t\in V(T)$ and $f\in E(T)$,  their
respective \emph{orbits} are defined by
\[
 \Lambda t=\{\gamma t:\gamma\in\Lambda\}
 \quad\text{and}\quad
 \Lambda f=\{\gamma f:\gamma\in\Lambda\},
\]
and their respective \emph{stabilizers} by
\[
 \operatorname{Stab}_{\Lambda}(t)
 =\{\gamma\in\Lambda:\gamma t=t\}
 \quad\text{and}\quad
 \operatorname{Stab}_{\Lambda}(f)
 =\{\gamma\in\Lambda:\gamma f=f\}.
\]
The action is said to be \emph{without inversions} if,
for every $f=\{t_1,t_2\}\in E(T)$ and $\gamma\in\Lambda$,
\[
 \gamma f=f
 \quad\Longrightarrow\quad
 \gamma t_1=t_1\ \text{ and }\ \gamma t_2=t_2.
\]
In this case,
\[
 \operatorname{Stab}_{\Lambda}(f)
 =\operatorname{Stab}_{\Lambda}(t_1)
 \cap\operatorname{Stab}_{\Lambda}(t_2).
\]
The \emph{quotient graph} $Y:=\Lambda\backslash T$ is defined by
\[
 V(Y)=\{\Lambda t:t\in V(T)\}
 \quad\text{and}\quad
 E(Y)=\{\Lambda f:f\in E(T)\},
\]
where, for each edge $f=\{t_1,t_2\}\in E(T)$,
the edge $\Lambda f$ joins $\Lambda t_1$ and
$\Lambda t_2$.
This is well defined since
$
 \gamma f=\{\gamma t_1,\gamma t_2\}
 \ \text{for every }\gamma\in\Lambda.
$
The natural projection $\pi:T\to Y$ is given by
\[
 \pi(t)=\Lambda t,\qquad \pi(f)=\Lambda f.
\]

In general, $Y$ may contain loops and multiple edges.
Indeed, the edge $\Lambda f$ is a loop whenever
$\Lambda t_1=\Lambda t_2$, and distinct edge orbits
may have the same pair of endpoint orbits.

\smallskip
\noindent\textbf{Bass--Serre trees.}
We now give an explicit description of the tree $T$
and the action of $\Gamma$ on $T$ in terms of the
vertex and edge groups of $X$.
For any subgroup $A\leq\Gamma$, we write
\[
 \Gamma/A=\{gA:g\in\Gamma\}
\]
for the set of left cosets of $A$ in $\Gamma$.

\begin{theorem}[Bass--Serre theory for a path of groups]
\label{thm:bass-serre}
Let $X$ be a finite path with vertex groups
$(A_v)_{v\in V(X)}$ and edge groups $(E_e)_{e\in E(X)}$,
and let $\Gamma$ be the associated group constructed above.
Then the following statements hold.

\begin{enumerate}
\item For each $v\in V(X)$, the natural homomorphism
$A_v\to\Gamma$ is injective. Identifying the vertex and
edge groups with their images in $\Gamma$, we have
\begin{equation}\label{eq:vertex-intersection}
 A_v\cap A_w=E_e
 \qquad\text{for any }e=\{v,w\}\in E(X).
\end{equation}

\item Let $T$ be the graph with vertex and edge sets
given by
\begin{equation}\label{eq:bass-serre-tree}
 V(T)=\bigsqcup_{v\in V(X)}\Gamma/A_v
 \quad\text{and}\quad
 E(T)=\bigsqcup_{e\in E(X)}\Gamma/E_e,
\end{equation}
where for any $g\in\Gamma$ and $e=\{v,w\}\in E(X)$,
the edge $gE_e$ joins the vertices $gA_v$ and $gA_w$.
Then $T$ is a tree, called the \emph{Bass--Serre tree}
associated with $X$.

\item Left multiplication defines an action of
$\Gamma$ on $T$ without inversions. The quotient graph
$\Gamma\backslash T$ is canonically isomorphic to $X$
via the maps
\[
 \Gamma(gA_v)\longmapsto v
 \quad\text{and}\quad
 \Gamma(gE_e)\longmapsto e.
\]

\item For every $g\in\Gamma$, $v\in V(X)$ and
$e\in E(X)$, we have
\begin{equation*}\label{eq:bass-serre-stabilizers}
 \operatorname{Stab}_{\Gamma}(gA_v)=gA_vg^{-1}
 \quad\text{and}\quad
 \operatorname{Stab}_{\Gamma}(gE_e)=gE_eg^{-1}.
\end{equation*}
\end{enumerate}
\end{theorem}

\begin{proof}
Assertion (1) follows by applying
Theorem~\ref{thm:normal-form} successively along $X$.

For (2), note first that the endpoints of $gE_e$ are
well defined. Indeed, if $gE_e=g'E_e$ for some
$e=\{v,w\}\in E(X)$, then by \eqref{eq:vertex-intersection},
$
 g^{-1}g'\in E_e=A_v\cap A_w,
$
which implies that
\[
 gA_v=g'A_v
 \quad\text{and}\quad
 gA_w=g'A_w.
\]
The fact that $T$ is a tree follows from
Serre~\cite[Part~I, \S4.5, Theorem~9 and its proof]{serre}.

To prove (3), observe that for any $h,g\in\Gamma$
and $e=\{v,w\}\in E(X)$, left multiplication by $h$
maps the edge $gE_e$ and its endpoints $gA_v$ and
$gA_w$ to
$
 hgE_e,\  hgA_v\ \text{and}\  hgA_w,
$
respectively. Thus left multiplication defines an
action of $\Gamma$ on $T$. Since this action preserves
each set $\Gamma/A_v$ and the two endpoints of any
edge belong to distinct such sets, the action is
without inversions.
Moreover, for every $v\in V(X)$ and $e\in E(X)$,
\[
 \Gamma\cdot A_v=\Gamma/A_v
 \quad\text{and}\quad
 \Gamma\cdot E_e=\Gamma/E_e.
\]
It follows from \eqref{eq:bass-serre-tree} that
$\Gamma\backslash T$ is canonically isomorphic to $X$.

Finally, for any $g,h\in\Gamma$ and $v\in V(X)$, we have
\begin{align*}
 h\in\operatorname{Stab}_{\Gamma}(gA_v)
 \Longleftrightarrow\quad hgA_v=gA_v
 \Longleftrightarrow\quad g^{-1}hg\in A_v
 \Longleftrightarrow\quad h\in gA_vg^{-1}.
\end{align*}
The same argument applies to $gE_e$, which proves (4).
\end{proof}

To illustrate Theorem~\ref{thm:bass-serre}, we return to
the two cyclic groups of order four and now identify their
subgroups of order two.

\begin{figure}[htbp]
\centering
\begin{tikzpicture}[x=2.42cm,y=1cm,font=\normalfont\small,thick]
\definecolor{bagA}{RGB}{0,91,168}
\definecolor{bagB}{RGB}{194,69,10}
\definecolor{shared}{RGB}{0,111,94}
\tikzset{site/.style={circle,inner sep=2.1pt,fill=#1}}
\draw (.5,2.28)--(4.5,2.28);
\foreach \i/\col/\coset in {.5/bagB/B,1.5/bagA/A,2.5/bagB/aB,
                              3.5/bagA/abA,4.5/bagB/abaB}
  \node[site=\col,inner sep=2.7pt,label={[\col]below:$\coset$}]
    at (\i,2.28) {};
\foreach \i/\coset in {1/C,2/aC,3/abC,4/abaC}{
  \node[shared,above] at (\i,2.28) {$\coset$};
  \fill[shared!13,rounded corners=3pt] (\i-.11,-.83) rectangle (\i+.11,.83);
}
\foreach \i/\col in {0/bagB,1/bagA,2/bagB,3/bagA,4/bagB}{
  \draw[\col] (\i,.6)--(\i+1,.6)--(\i,-.6)--(\i+1,-.6);
  \draw[\col,preaction={draw=white,line width=3pt}] (\i,.6)--(\i+1,-.6);
}
\foreach \i/\col in {0/black,1/shared,2/shared,3/shared,4/shared,5/black}
  \foreach \y in {-.6,.6} \node[site=\col] at (\i,\y) {};
\node[above=2pt] at (0,.6) {$x$};
\node[above=2pt] at (5,.6) {$y$};
\end{tikzpicture}
\caption{A segment of the Bass--Serre tree of $C_4*_{C_2}C_4$
(top) and the corresponding four-cycles in the Cayley graph
(bottom). Here blue and orange indicate cosets of $A$ and $B$,
respectively. Each shaded pair represents the coset of $C$
labeling the edge directly above it. Every path from $x$ to $y$
meets all four shaded pairs.}
\label{fig-bass-serre}
\end{figure}
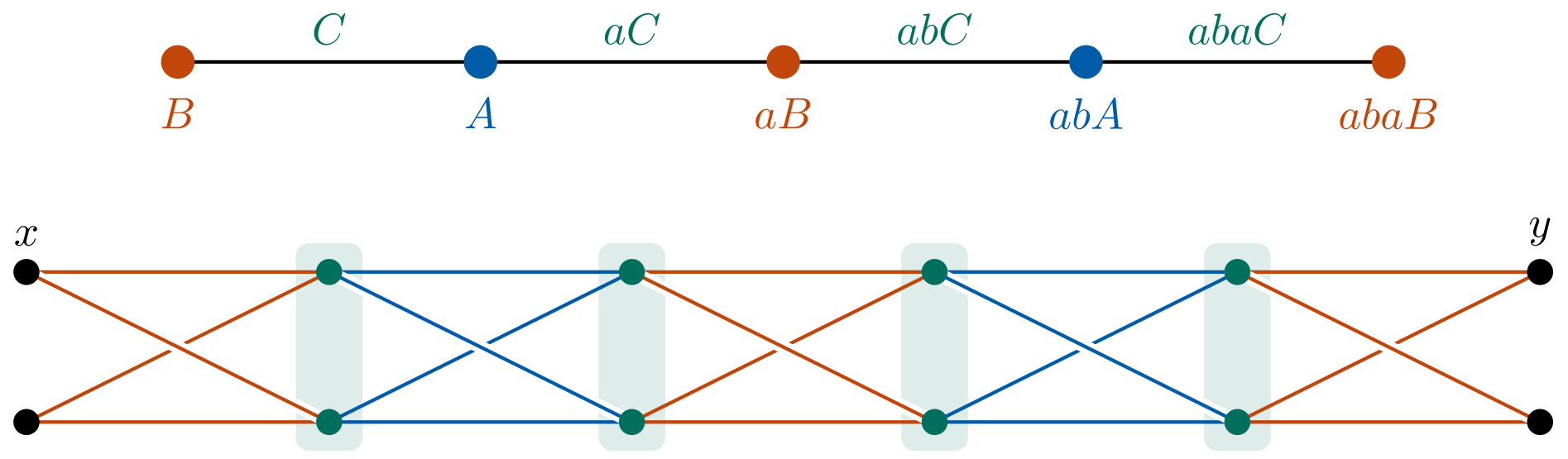

\begin{example}\label{ex:amalgam-c4}
Let $X$ consist of a single edge with vertex groups
$A=\langle a\rangle\cong C_4$ and $B=\langle b\rangle\cong C_4$
and edge group $C=\langle c\rangle\cong C_2$.
Under the embeddings $c\mapsto a^2$ and $c\mapsto b^2$,
we obtain
\[
 \Gamma=A*_C B
 =\langle a,b\mid a^4=b^4=\id,\ a^2=b^2\rangle.
\]
By Theorem~\ref{thm:bass-serre}, $A\cap B=C=\{\id,a^2\}$,
and the associated tree $T$ satisfies
\[
 V(T)=\Gamma/A\sqcup\Gamma/B,
 \qquad E(T)=\Gamma/C.
\]
For any $g\in\Gamma$, the edges incident to $gA$ are $gC$
and $gaC$, since $A=C\sqcup aC$. Similarly, the edges
incident to $gB$ are $gC$ and $gbC$. Thus every vertex of
$T$ has degree two, so $T$ is a doubly infinite path.
Let $S=\{a^{\pm1},b^{\pm1}\}$. In
$\operatorname{Cay}(\Gamma,S)$, the two endpoints
$gA$ and $gB$ of the edge $gC$ of $T$ correspond
to two four-cycles whose intersection is
\[
 gA\cap gB=gC=\{g,ga^2\}.
\]
Every Cayley edge belongs to a four-cycle of the form
$gA$ or $gB$. Moreover, each $x\in\Gamma$ belongs to
exactly two such cycles, namely $xA$ and $xB$, which
correspond to the endpoints of the edge $xC$ of $T$.
Thus nonadjacent vertices of $T$ correspond to
disjoint cycles.
Consequently, every path in the Cayley graph joining
$gA\setminus gC$ to $gB\setminus gC$ must intersect
$gC$. See Figure~\ref{fig-bass-serre} for an illustration.
\end{example}

\smallskip
\noindent\textbf{Bags and their basic properties.}
In the preceding example, each vertex of the Bass--Serre
tree corresponds to a four-cycle in the Cayley graph,
and each edge corresponds to the intersection of two
such cycles. We now describe this correspondence in
the general setting.

Let $\Gamma$ and $T$ be as in Theorem~\ref{thm:bass-serre}.
Suppose that $\Gamma$ admits a finite symmetric generating
set $S$ satisfying
\begin{equation}\label{eq:generating-vertex}
 S\subseteq\bigcup_{v\in V(X)}A_v.
\end{equation}
We refer to the vertices of $\operatorname{Cay}(\Gamma,S)$
as \emph{sites} to distinguish them from the vertices of
$X$ and $T$.
For $g\in\Gamma$, we call $v$ and $e$ the \emph{types}
of the vertex $gA_v$ and the edge $gE_e$ of $T$,
respectively. For each $t=gA_v\in V(T)$, we define the
\emph{bag} at $t$ by
\begin{equation}\label{eq:bag}
 B_t=gA_v\subseteq\Gamma.
\end{equation}
Recall that the unions in \eqref{eq:bass-serre-tree}
are disjoint unions. Thus $t$ is the pair $(v,gA_v)$,
whereas $B_t$ is the underlying coset viewed as a set
of sites. In particular, distinct vertices of $T$ may
correspond to the same bag.
Since $|B_t|=|A_v|$ for every vertex $t$ of type $v$,
if all vertex groups are finite, then
\[
 \sup_{t\in V(T)}|B_t|
 =\max_{v\in V(X)}|A_v|<\infty.
\]

The following table summarizes the relationship between
the three graphs. Here $g,x\in\Gamma$, $s\in S$ and
$e=\{v,w\}\in E(X)$.

\begin{center}
\small
\renewcommand{\arraystretch}{1.2}
\begin{tabular}{@{}lll@{}}
\hline
Graph & Vertex & Edge and its endpoints \\
\hline
Underlying path $X$ & $v$ & $e$ joins $v$ and $w$ \\
Bass--Serre tree $T$ & $t=gA_v$ & $gE_e$ joins $gA_v$ and $gA_w$ \\
Cayley graph $\operatorname{Cay}(\Gamma,S)$ & Site $x$ & $\{x,xs\}$ joins $x$ and $xs$ \\
\hline
\end{tabular}
\end{center}

We first establish two basic properties of the bags.

\begin{lemma}[Basic properties of the bags]
\label{lem:bag-properties}
Let $\Gamma$, $T$ and $S$ be as above.
\begin{enumerate}
\item[(1)] \emph{Connectedness.}
For any $x\in\Gamma$, let
$
 T_x=T\big[\{t\in V(T):x\in B_t\}\big].
$
Then $T_x$ is a subtree of $T$ isomorphic to $X$, with
\begin{equation*}
 V(T_x)=\{xA_v:v\in V(X)\}
 \quad\text{and}\quad
 E(T_x)=\{xE_e:e\in E(X)\}.
\end{equation*}

\item[(2)] \emph{Edge containment.}
For any $\{x,y\}\in E(\operatorname{Cay}(\Gamma,S))$,
there exists $t\in V(T)$ such that
$
 \{x,y\}\subseteq B_t.
$
\end{enumerate}
\end{lemma}

\begin{proof}
For (1), fix $x\in\Gamma$. For any $v\in V(X)$ and
$g\in\Gamma$, we have
\[
 x\in gA_v\quad\Longleftrightarrow\quad gA_v=xA_v.
\]
Thus, for each $v\in V(X)$, there is exactly one vertex
of type $v$ in $T_x$, namely $xA_v$. Consequently,
\[
 V(T_x)=\{xA_v:v\in V(X)\}.
\]
Moreover, for each $e=\{v,w\}\in E(X)$, by
Theorem~\ref{thm:bass-serre}(2), the edge $xE_e$ of $T$
joins $xA_v$ and $xA_w$. Hence the maps
$
 v\mapsto xA_v
 \ \text{and}\
 e\mapsto xE_e
$
define an isomorphism from $X$ onto a connected subgraph
of $T$ with vertex set $V(T_x)$. Since $T$ is a tree,
this subgraph coincides with $T_x$, proving
(1).

To prove (2),  let $\{x,y\}\in E(\operatorname{Cay}(\Gamma,S))$.
Then $y=xs$ for some $s\in S$. By
\eqref{eq:generating-vertex}, there exists $v\in V(X)$
such that $s\in A_v$. Taking $t=xA_v$, we obtain
\[
 \{x,y\}=\{x,xs\}\subseteq xA_v=B_t.
\]
This completes the proof.
\end{proof}

We next use the connectedness of $T_x$ and the edge
containment property to transfer separation in $T$
to separation in $\operatorname{Cay}(\Gamma,S)$.

\begin{lemma}[Separating sets in the Cayley graph]
\label{lem:bag-separator}
Let $f=gE_e\in E(T)$, where $e=\{v,w\}\in E(X)$.
Denote by $T_1$ and $T_2$ the two connected components
of $T\setminus\{f\}$ containing $gA_v$ and $gA_w$,
respectively. For $i=1,2$, let
\[
 U_i=\bigcup_{t\in V(T_i)}B_t.
\]
Then
\begin{equation}\label{eq:bag-separator}
 U_1\cup U_2=\Gamma
 \quad\text{and}\quad
 U_1\cap U_2=gA_v\cap gA_w=gE_e.
\end{equation}
Moreover, every path in $\operatorname{Cay}(\Gamma,S)$
joining $U_1\setminus U_2$ to $U_2\setminus U_1$
intersects $gE_e$.
\end{lemma}

\begin{proof}
Since the bags cover $\Gamma$ and
$V(T)=V(T_1)\sqcup V(T_2)$, we have
$U_1\cup U_2=\Gamma$.
To prove the second assertion in \eqref{eq:bag-separator},
fix $x\in\Gamma$ and recall that
\[
 V(T_x)=\{t\in V(T):x\in B_t\}.
\]
By Lemma~\ref{lem:bag-properties}(1), $T_x$ is a connected
subtree of $T$. Since $f$ is the unique edge of $T$ joining
$T_1$ and $T_2$, we have
\begin{align*}
 x\in U_1\cap U_2
 &\quad\Longleftrightarrow\quad
 V(T_x)\cap V(T_i)\ne\varnothing
 \quad\text{for }i=1,2\\
 &\quad\Longleftrightarrow\quad f\in E(T_x)\\
 &\quad\Longleftrightarrow\quad
 x\in gA_v\cap gA_w.
\end{align*}
It follows from Theorem~\ref{thm:bass-serre}(1) that
\[
 U_1\cap U_2
 =gA_v\cap gA_w
 =g(A_v\cap A_w)
 =gE_e.
\]

Finally, by Lemma~\ref{lem:bag-properties}(2), for every
edge $\{x,y\}$ of $\operatorname{Cay}(\Gamma,S)$,
there exists $t\in V(T)$ such that
$
 \{x,y\}\subseteq B_t\subseteq U_i
 \ \text{for some }i\in\{1,2\}.
$
Hence no edge of $\operatorname{Cay}(\Gamma,S)$ joins
$U_1\setminus U_2$ to $U_2\setminus U_1$.
Consequently, every path joining these two sets intersects
$U_1\cap U_2=gE_e$.
\end{proof}

In view of Lemma~\ref{lem:bag-separator}, for each edge
$f=gE_e$ of $T$, we write
\begin{equation}\label{eq:separator-coset}
 C_f=gE_e
\end{equation}
and call $C_f$ the \emph{separating set} associated
with $f$. In particular, if $E_e$ is finite, then
$
 |C_f|=|E_e|.
$

\smallskip
\noindent\textbf{Reduced paths of groups.}
In Lemma~\ref{lem:bag-separator}, either of the sets
$U_1\setminus U_2$ and $U_2\setminus U_1$ may be empty.
To ensure that both sets are nonempty, we say that a
path of groups is \emph{reduced} if, for every
$e=\{v,w\}\in E(X)$,
\[
 E_e\subsetneq A_v
 \quad\text{and}\quad
 E_e\subsetneq A_w.
\]

Suppose that $X$ is reduced. For any edge $f=gE_e$ of $T$,
where $e=\{v,w\}$, let $U_1$ and $U_2$ be as in
Lemma~\ref{lem:bag-separator}. By \eqref{eq:bag-separator},
\[
 \varnothing\ne gA_v\setminus gE_e
 \subseteq U_1\setminus U_2
 \quad\text{and}\quad
 \varnothing\ne gA_w\setminus gE_e
 \subseteq U_2\setminus U_1.
\]
Consequently, removing $C_f=gE_e$ disconnects
$\operatorname{Cay}(\Gamma,S)$.

We next show that any finite path of groups can be reduced
by successively collapsing edges without changing the
associated group or its Cayley graph.
Suppose that $X$ is not reduced. Then there exists an edge
$e=\{v,w\}\in E(X)$ such that, after interchanging $v$
and $w$ if necessary,
$
 E_e=A_v\subseteq A_w.
$
We describe the effect of collapsing $e$ on the three
graphs introduced above and on the associated bags.

\begin{enumerate}
\item \emph{Underlying path.}
Let $X'$ be the path obtained from $X$ by contracting
$e$, and denote the corresponding map by
$q_X:X\to X'$. At the vertex
\[
 v':=q_X(v)=q_X(w),
\]
we set $A'_{v'}=A_w$.
If $v$ is an interior vertex of $X$, let $d=\{u,v\}$
be the other edge incident to $v$. In $X'$, the edge
$q_X(d)$ joins $q_X(u)$ to $v'$. We retain its edge
group $E_d$ and define its embedding into $A'_{v'}$
by the composition
\[
 E_d\hookrightarrow A_v=E_e
 \hookrightarrow A_w=A'_{v'}.
\]
All other vertex groups, edge groups and embeddings
remain unchanged.

\item \emph{Associated group and Cayley graph.}
Let $\Gamma'$ be the group associated with $X'$.
Since $E_e=A_v$, we have
\[
 A_v*_{E_e}A_w\cong A_w.
\]
Indeed, for any group $L$, a homomorphism from $A_w$
to $L$ uniquely determines a compatible homomorphism
from $A_v$ to $L$ by restriction.
It follows from Corollary~\ref{cor:universal-path}
that $\Gamma'$ is canonically isomorphic to $\Gamma$.
Under this identification, since $A_v\subseteq A_w$,
we have
\[
 S\subseteq\bigcup_{z\in V(X)}A_z
 =\bigcup_{z'\in V(X')}A'_{z'}.
\]
In particular, \eqref{eq:generating-vertex} continues
to hold, and the Cayley graph
$\operatorname{Cay}(\Gamma,S)$ remains unchanged.

\item \emph{Bass--Serre tree.}
Let $T'$ be the Bass--Serre tree associated with $X'$.
The contraction $q_X$ induces a map $q_T:T\to T'$
given on vertices by
\[
 q_T(gA_z)=
 \begin{cases}
  gA_w, & z\in\{v,w\},\\
  gA_z, & z\notin\{v,w\}.
 \end{cases}
\]
Here the vertex on the right-hand side has type
$q_X(z)$ in $T'$.
For each $g\in\Gamma$, the edge $gE_e$ is contracted
to the vertex $gA_w$, since
\[
 q_T(gA_v)=q_T(gA_w)=gA_w.
\]
Every edge $gE_d$ of type $d\ne e$ is mapped to the
edge $gE_d$ of type $q_X(d)$ in $T'$.
Moreover, since $E_e=A_v$, the only edge of type $e$
incident to $gA_v$ is $gE_e$. Thus $T'$ is obtained
from $T$ by contracting all edges of type $e$.

\item \emph{Bags.}
For each $t'\in V(T')$, denote by $B'_{t'}$ the
corresponding bag in $\operatorname{Cay}(\Gamma,S)$.
We claim that
\begin{equation}\label{eq:collapse-bags}
 B'_{t'}=\bigcup_{t\in q_T^{-1}(t')}B_t.
\end{equation}
Indeed, if $t'$ is of type $v'$, say $t'=gA_w$, then
\[
 q_T^{-1}(t')
 =\{gA_w\}\cup\{ghA_v:h\in A_w\}.
\]
Since $A_v\subseteq A_w$, we have
$ghA_v\subseteq gA_w$ for every $h\in A_w$. Hence
\[
 \bigcup_{t\in q_T^{-1}(t')}B_t
 =gA_w\cup\bigcup_{h\in A_w}ghA_v
 =gA_w
 =B'_{t'}.
\]
If $t'$ is of any other type, then
$q_T^{-1}(t')=\{t\}$ for some $t\in V(T)$ and
$B'_{t'}=B_t$. This proves \eqref{eq:collapse-bags}.

\item \emph{Separating sets.}
For each edge $f'\in E(T')$, denote by $C'_{f'}$
the corresponding separating set. If $f=gE_d$ is
an edge of $T$ of type $d\ne e$, then the edge group
$E_d$ remains unchanged under the collapse. Hence we have
\begin{equation*}\label{eq:collapse-separators}
 C'_{q_T(f)}=gE_d=C_f.
\end{equation*}
Thus every edge that survives the collapse retains its separating set.
\end{enumerate}

Since each collapse reduces the number of edges of
$X$ by one, after at most $|E(X)|$ such steps, we can obtain
a reduced path of groups with the same associated group
$\Gamma$ and the same Cayley graph
$\operatorname{Cay}(\Gamma,S)$.

In the next subsection, we will apply the above results
to construct a sequence of groups $\Gamma_n$ associated
with reduced paths of groups whose vertex groups are
finite and whose edge groups all have order $2^n$.
Consequently, the corresponding bags are uniformly
bounded in size for each fixed $n$, and every separating
set $C_f$ satisfies
$
 |C_f|=2^n.
$

\subsection{Inductive construction of the quotients}\label{subsec:induction}

We now return to the sequence of quotients introduced
at the beginning of Section~\ref{sec:groups}. Recall that
$\Gamma_0=C_4*C_4$ is associated with a path $X_0$
consisting of a single edge, with vertex groups
$\langle a\rangle$ and $\langle b\rangle$ and trivial
edge group. By Theorem~\ref{thm:bass-serre}(2), we can see that the associated Bass--Serre tree $T_0$ satisfies
\[
 V(T_0)=\Gamma_0/\langle a\rangle
 \sqcup\Gamma_0/\langle b\rangle
 \quad\text{and}\quad
 E(T_0)=\Gamma_0/\{\id\}.
\]
In particular, each site $x\in\Gamma_0$ corresponds to
the edge $x\{\id\}=\{x\}$ of $T_0$ joining the vertices
$x\langle a\rangle$ and $x\langle b\rangle$. The corresponding
bags are precisely the vertex sets of the two four-cycles
through $x$ described at the beginning of
Section~\ref{sec:groups}. Since each bag contains four
sites, one for each incident edge, $T_0$ is the infinite
$4$-regular tree.

Starting from $\Gamma_0$, we construct inductively a
sequence of surjective homomorphisms as mentioned in \eqref{eq-induct}.
The construction has two main
features. First, for every $n\geq0$,
\[
 |E_e|=2^n
 \qquad\text{for all }e\in E(X_n).
\]
Thus, by Lemma~\ref{lem:bag-separator}, the size of the
separating sets doubles at each step. Second, for every
$v\in V(X_n)$, there exists $w\in V(X_{n+1})$ such that
\[
 \ker\pi_n\cap A_v=\{\id\}
 \quad\text{and}\quad
 \pi_n(A_v)\subseteq A_w.
\]
Iterating this property ensures that every vertex group
of $X_n$ embeds in the direct limit $\Gamma_\infty$.

Throughout the construction, whenever a homomorphism is
injective on a subgroup, we identify the subgroup and
its elements with their images. In particular, once the
injectivity of $\pi_n$ on $A_v$ has been established,
we write $A_v$ for $\pi_n(A_v)$ as well. As before,
$a$ and $b$ denote the images in $\Gamma_n$ of the
original generators of $\Gamma_0$.

For a group $G$ and $g\in G$, we denote by
$\operatorname{ord}(g)$ the \emph{order} of $g$,
that is,
\[
 \operatorname{ord}(g):=|\langle g\rangle|
 =\inf\left\{k\geq1:g^k=\id\right\},
\]
where the infimum is taken over positive integers
and $\inf\varnothing=\infty$.
An element of order two is called an \emph{involution}.

It is worth noting that all vertex and edge groups in our construction will be
finite $2$-groups. Recall that a finite group $A$ is
called a \emph{$2$-group} if $|A|=2^m$ for some integer $m\geq0$. For any subgroup $E\leq A$, let $[A:E]$
denote the \emph{index} of $E$ in $A$, that is, the
number of left cosets of $E$ in $A$. By Lagrange's theorem~(see e.g. \cite[\S3.2, Theorem~8]{dummit-foote}),
\[
 |A|=[A:E]\,|E|.
\]
Consequently, if $A$ is a finite $2$-group, then both
$|E|$ and $[A:E]$ are powers of two.

\smallskip
\noindent\textbf{Induction hypotheses.}
Fix $n\geq0$ and write
\[
 \Gamma=\Gamma_n,\qquad X=X_n,\qquad
 T=T_n,\qquad r=2^n.
\]
Denote by $\pi_{0,n}:\Gamma_0\to\Gamma_n$ the composite
quotient map given by
\[
 \pi_{0,n}:=\pi_{n-1}\circ\cdots\circ\pi_0
 \quad\text{for }n\geq1,
\]
with $\pi_{0,0}$ the identity map on $\Gamma_0$.
Throughout the construction, we fix the two groups
\[
 P_0:=C_4\times C_4
 \quad\text{and}\quad
 Q:=C_2*C_4
 =\langle\bar a,\bar b\mid
 \bar a^2=\bar b^4=\id\rangle.
\]
Let $\alpha:\Gamma_0\to P_0$ be the natural surjective
homomorphism defined by
\[
 \alpha(a)=(a,\id)
 \quad\text{and}\quad
 \alpha(b)=(\id,b).
\]

We assume that the following three conditions hold
for $\Gamma_n$ and its associated path of groups $X_n$.
Our goal is to construct a quotient $\Gamma_{n+1}$ and
a path of groups $X_{n+1}$ satisfying the same conditions
with $2r$ in place of $r$.

\begingroup
\renewcommand{\theenumi}{IH\arabic{enumi}}
\renewcommand{\labelenumi}{(\theenumi)}
\setlength{\leftmargini}{3.3em}
\begin{enumerate}

\item\label{ih:1}
$\Gamma$ is the group associated with a reduced finite
path of groups $X$ having at least one edge.
Each vertex group $A_v$ is a finite $2$-group, and
\[
 |E_e|=r\quad\text{for every }e\in E(X),
 \qquad
 S\subseteq\bigcup_{v\in V(X)}A_v.
\]

\item\label{ih:2}
There exist a finite $2$-group $P$ and a surjective
homomorphism $\rho:\Gamma\to P$ satisfying the following
conditions.
\begin{enumerate}
\item[(a)] For every $v\in V(X)$, the restriction
$\rho|_{A_v}$ is injective.

\item[(b)] The homomorphism $\alpha$ factors through
$\rho\circ\pi_{0,n}$. More precisely, there exists a
homomorphism $\sigma:P\to P_0$ such that
$
 \alpha=\sigma\circ\rho\circ\pi_{0,n}.
$
Equivalently, the following diagram commutes.
\[
\begin{tikzcd}[row sep=1.8em,column sep=3.5em]
 \Gamma_0 \arrow[r,"\pi_{0,n}"] \arrow[d,"\alpha"'] &
 \Gamma_n \arrow[d,"\rho"] \\
 P_0 & P \arrow[l,"\sigma"]
\end{tikzcd}
\]
\end{enumerate}

\item\label{ih:3}
There exists a surjective homomorphism $\eta:\Gamma\to Q$
satisfying the following conditions.
\begin{enumerate}
\item[(a)] We have
$
 \eta(a)=\bar a
 \ \text{and}\
 \eta(b)=\bar b.
$

\item[(b)] For every $e=\{v,w\}\in E(X)$, there exists
$
 c_e\in(A_v\cup A_w)\setminus E_e
$
such that
\[
 c_e^2=\id,\qquad
 c_eE_ec_e^{-1}=E_e
 \quad\text{and}\quad
 \eta(c_e)=\id.
\]
\end{enumerate}

\end{enumerate}
\endgroup

We say that an element $g\in\Gamma$ \emph{normalizes}
a subgroup $H\leq\Gamma$ if $gHg^{-1}=H$.
Thus (\ref{ih:3})(b) requires that, for each edge $e$,
one of its endpoint groups contain an involution
outside $E_e$ that normalizes $E_e$ and belongs to
$\ker\eta$.

The three induction hypotheses serve different purposes.
Condition~(\ref{ih:1}) ensures that every separating set
associated with an edge of $T$ has cardinality $r$.
The finite $2$-group $P$ in~(\ref{ih:2}), which may
depend on $n$, will be used to construct the new vertex
groups while preserving the embeddings of the enlarged
edge groups. Condition~(\ref{ih:2})(b) ensures that the
quotient onto $P_0$ is retained throughout the construction.
Finally, the fixed group $Q$ in~(\ref{ih:3}) will be a
nonamenable quotient of $\Gamma_\infty$, and the
involutions in~(\ref{ih:3})(b) will be used to double
the orders of the edge groups in passing from
$\Gamma_n$ to $\Gamma_{n+1}$.

We first verify (\ref{ih:1})--(\ref{ih:3}) for $n=0$.
By the construction of $X_0$, it is clear that (\ref{ih:1}) holds with
$r=1$. Now by taking $P=P_0$ and $\rho=\alpha$, we obtain
(\ref{ih:2}) with $\sigma$ the identity map on $P_0$,
since $\alpha$ maps the two vertex groups isomorphically
onto the respective factors of $P_0$.
Additionally, for (\ref{ih:3}), notice that the assignments
$
 \eta_0(a)=\bar a
 \ \text{and}\
 \eta_0(b)=\bar b
$
define a surjective homomorphism $\eta_0:\Gamma_0\to Q$.
For the unique edge $e$ of $X_0$, take $c_e=a^2$.
Then we can see that $c_e$ is an involution normalizing $E_e=\{\id\}$,
and
\[
 \eta_0(c_e)=\bar a^2=\id.
\]
This completes the verification of the induction
hypotheses for $n=0$.

\smallskip
\noindent\textbf{Admissible parameters.}
Suppose that $\Gamma_n$ and $X_n$ satisfy
(\ref{ih:1})--(\ref{ih:3}). Fix a finite $2$-group
$P_n$ and a surjective homomorphism
$\rho_n:\Gamma_n\to P_n$ satisfying~(\ref{ih:2}). 
The construction of $\Gamma_{n+1}$ from $\Gamma_n$
depends on a positive integer $N_n$. We say that $N_n$
is \emph{admissible} if
\begin{equation}\label{eq:admissible}
 N_n\text{ is a power of two}
 \quad\text{and}\quad
 2|P_n|\mid N_n.
\end{equation}
Since $P_n$ is a finite $2$-group, there exist
arbitrarily large admissible values of $N_n$.

By Lagrange's theorem, \eqref{eq:admissible} implies that
\begin{equation}\label{eq:admissible-power}
 g^{N_n/2}=\id
 \qquad\text{for every }g\in P_n.
\end{equation}
Since $\rho_n$ is injective on each vertex group
of $X_n$ by~(\ref{ih:2})(a), the same identity holds
for every element of each vertex group of $X_n$.

The construction below works for any admissible choice
of $N_n$. In Section~\ref{sec:separate}, we will choose
the parameters $(N_n)_{n\geq0}$ recursively so as to
control the connection probabilities in the successive quotients.

\smallskip
\noindent\textbf{The first quotient.}
Before proceeding to the general induction step, we
illustrate the construction by considering the passage
from $\Gamma_0$ to $\Gamma_1$. In particular, we explain
how to double the order of the edge group and obtain
the involutions required in~(\ref{ih:3})(b) for
$\Gamma_1$.

Fix an admissible $N=N_0$. Since $|P_0|=16$, we have
$N=2^k$ for some integer $k\geq5$.
By Theorem~\ref{thm:normal-form},
\[
 \langle a^2,b^2\rangle
 \cong\langle a^2\rangle*\langle b^2\rangle
 \cong C_2*C_2.
\]
Adding the relation $(a^2b^2)^N=\id$ to this subgroup, we get the dihedral group
\begin{equation}\label{eq:dihedral-presentation}
 D_{2N}:=\langle s_1,s_2\mid
 s_1^2=s_2^2=(s_1s_2)^N=\id\rangle,
\end{equation}
where $s_1$ and $s_2$ are the images of $a^2$ and $b^2$,
respectively. Recall that $D_{2N}$ has order $2N$ and
is generated by the two reflections $s_1$ and $s_2$
(see Humphreys~\cite[\S\S1.1 and 1.9]{humphreys}).

We now subdivide the unique edge of $X_0$ by inserting
a new vertex with vertex group $D_{2N}$. The resulting
path of groups $X_1$ is given by
\[
 \langle a\rangle
 \mathrel{\overset{\langle a^2\rangle}
 {\longleftrightarrow}}
 D_{2N}
 \mathrel{\overset{\langle b^2\rangle}
 {\longleftrightarrow}}
 \langle b\rangle,
\]
where we identify $a^2$ with $s_1$ and $b^2$ with $s_2$.
Thus the group associated with $X_1$ is
\begin{align*}
 \Gamma_1
 &=\langle a\rangle*_{\langle a^2\rangle}
 D_{2N}*_{\langle b^2\rangle}\langle b\rangle
 \cong\langle a,b\mid
 a^4=b^4=(a^2b^2)^N=\id\rangle.
\end{align*}
In particular, the assignments $a\mapsto a$ and
$b\mapsto b$ define a surjective homomorphism
$\pi_0:\Gamma_0\to\Gamma_1$.
Both edge groups of $X_1$ have order two, whereas the
unique edge group of $X_0$ is trivial.

It remains to explain how to obtain the involutions
in~(\ref{ih:3})(b). Since
\[
 \eta_0\bigl((a^2b^2)^N\bigr)
 =(\bar a^2\bar b^2)^N
 =\bar b^{2N}=\id,
\]
the homomorphism $\eta_0$ factors through $\pi_0$.
Thus there exists a surjective homomorphism
$\eta_1:\Gamma_1\to Q$ satisfying
$
 \eta_1\circ\pi_0=\eta_0.
$

Consider the \emph{half-turn} in $D_{2N}$, given by
\[
 z:=(s_1s_2)^{N/2}=(a^2b^2)^{N/2}.
\]
Geometrically, $z$ is the rotation of a regular $N$-gon
through angle $\pi$. Since $s_1s_2$ has order $N$,
$z$ is the unique involution in the rotation subgroup
$\langle s_1s_2\rangle$. In particular,
$
 z\notin\langle s_1\rangle\cup\langle s_2\rangle.
$
Moreover, since $s_i(s_1s_2)s_i^{-1}=(s_1s_2)^{-1}$
for $i=1,2$, we have
\[
 s_izs_i^{-1}
 =(s_1s_2)^{-N/2}
 =(s_1s_2)^{N/2}=z.
\]
Thus $z$ is a central involution in $D_{2N}$.
Finally, since $4\mid N$,
\[
 \eta_1(z)
 =(\bar a^2\bar b^2)^{N/2}
 =\bar b^N=\id.
\]
Consequently, the same involution $z$ satisfies
(\ref{ih:3})(b) for both edges of $X_1$. 

The preceding construction illustrates the two main
ingredients of the induction step, one is enlarging the edge
groups and the second is producing a central involution in the new vertex group. 
In the following, we aim to extend this construction to an arbitrary
$n\geq0$ and verify~(\ref{ih:1})--(\ref{ih:3}) for
$\Gamma_{n+1}$.

\smallskip
\noindent\textbf{The general induction step.} 
Fix $n\geq0$ and suppose that $\Gamma_n$ and $X_n$
satisfy~(\ref{ih:1})--(\ref{ih:3}).
Throughout the induction step, we write
\[
 \Gamma=\Gamma_n,\quad X=X_n,\quad T=T_n,\quad
 P=P_n,\quad \rho=\rho_n,\quad \eta=\eta_n.
\]
Let $r=2^n$ and fix an admissible $N=N_n$.
Our goal is to construct a surjective homomorphism
$\pi:\Gamma\to\Gamma^+$ such that $\Gamma^+$ satisfies
(\ref{ih:1})--(\ref{ih:3}) with $2r$ in place of $r$.

Recall that in the construction of $\Gamma_1$, we
subdivided the unique edge of $X_0$ by inserting a
vertex with vertex group $D_{2N_0}$. In the general
case, we subdivide each edge $e=\{v,w\}$ of $X$ by
inserting a new vertex $m_e$ between $v$ and $w$.
At the level of groups, we replace
\[
 A_v
 \mathrel{\overset{E_e}{\longleftrightarrow}}
 A_w
 \qquad\text{by}\qquad
 A_v
 \mathrel{\overset{A'_{e,v}}{\longleftrightarrow}}
 H_e
 \mathrel{\overset{A'_{e,w}}{\longleftrightarrow}}
 A_w,
\]
where $H_e$ is a finite $2$-group and
\[
 E_e\leq A'_{e,v}\leq A_v,\qquad
 E_e\leq A'_{e,w}\leq A_w,\qquad
 |A'_{e,v}|=|A'_{e,w}|=2r.
\]

The main difficulty is that, for $n\geq1$, the vertex
groups $A_v$ and $A_w$ already share a nontrivial
subgroup $E_e$ of order $r$. Therefore, we must construct $H_e$ together with embeddings
\[
 A'_{e,v}\hookrightarrow H_e
 \quad\text{and}\quad
 A'_{e,w}\hookrightarrow H_e
\]
that agree on $E_e$. Moreover, identifying the two
enlarged edge groups with their images in $H_e$,
we will ensure that
\[
 A'_{e,v}\cap A'_{e,w}=E_e.
\]

The construction consists of seven steps.
In Steps~1--3, we work with one edge at a time,
constructing the enlarged edge groups, the new vertex
group $H_e$ and a central involution in $H_e$.
In Step~4, we assemble the expanded path of groups
and construct the quotient map $\pi$.
Steps~5 and~6 are devoted to constructing the auxiliary
homomorphisms required in~(\ref{ih:2}) and~(\ref{ih:3}).
Finally, in Step~7, we reduce the expanded path and
verify all three induction hypotheses.

\smallskip
\noindent\textbf{Step 1. Doubling the edge groups.}
Fix an edge $e=\{v,w\}\in E(X)$. Our goal is to
construct subgroups
\[
 E_e\leq A'_{e,v}\leq A_v
 \quad\text{and}\quad
 E_e\leq A'_{e,w}\leq A_w
\]
such that $E_e$ has index two in each of them.

Let $c=c_e$ be the involution in~(\ref{ih:3})(b).
After interchanging $v$ and $w$ if necessary, we may
assume that $c\in A_v$. Since
$
 c\notin E_e,\ c^2=\id
 \ \text{and}\  cE_ec^{-1}=E_e,
$
we have
\[
 A'_{e,v}:=\langle E_e,c\rangle
 =E_e\sqcup cE_e.
\]
In particular, $[A'_{e,v}:E_e]=2$.

To construct $A'_{e,w}$, it suffices to find an element
$d\in A_w$ satisfying
\begin{equation}\label{eq:choice-d}
 d\notin E_e,\qquad d^2\in E_e
 \quad\text{and}\quad dE_ed^{-1}=E_e.
\end{equation}
To this end, consider the \emph{normalizer} of $E_e$
in $A_w$, defined by
\[
 N_{A_w}(E_e)=\{g\in A_w:gE_eg^{-1}=E_e\}.
\]
Since $E_e$ is normal in $N_{A_w}(E_e)$, finding such
an element $d$ amounts to finding an element of order
two in the quotient group $N_{A_w}(E_e)/E_e$.

We first show that
$
 E_e\subsetneq N_{A_w}(E_e).
$
Let $E_e$ act on the set of left cosets $A_w/E_e$
by left multiplication, and denote by $\mathcal F$
the set of fixed points of this action. By the
orbit--stabilizer formula, we can see that the size of each orbit divides $|E_e|=2^n$. Hence every nontrivial orbit has even cardinality. Since $X$ is reduced and $A_w$
is a finite $2$-group, $[A_w:E_e]$ is even. It follows
that
\[
 |\mathcal F|\equiv[A_w:E_e]\equiv0\pmod{2}.
\]
Moreover, $E_e\in\mathcal F$, and hence
$|\mathcal F|\geq2$.

Additionally, for every $u\in A_w$,
\begin{align*}
 uE_e\in\mathcal F
 &\quad\Longleftrightarrow\quad
 huE_e=uE_e\quad\text{for all }h\in E_e\\
 &\quad\Longleftrightarrow\quad
 u^{-1}E_eu\subseteq E_e\\
 &\quad\Longleftrightarrow\quad
 u^{-1}E_eu=E_e\\
 &\quad\Longleftrightarrow\quad
 u\in N_{A_w}(E_e),
\end{align*}
where the third equivalence follows from
$|u^{-1}E_eu|=|E_e|<\infty$. Consequently,
\[
 \mathcal F=N_{A_w}(E_e)/E_e
 \quad\text{and}\quad
 [N_{A_w}(E_e):E_e]=|\mathcal F|\geq2.
\]
Thus $N_{A_w}(E_e)/E_e$ is a nontrivial finite
$2$-group. By Cauchy's theorem
\cite[\S3.2, Theorem~11]{dummit-foote}, there exists
$d=d_e\in N_{A_w}(E_e)$ such that $dE_e$ has order
two in $N_{A_w}(E_e)/E_e$. In particular, $d$
satisfies \eqref{eq:choice-d}. Therefore, we set
\[
 A'_{e,w}=\langle E_e,d\rangle
 =E_e\sqcup dE_e.
\]

In summary, for each $e=\{v,w\}\in E(X)$, we have
constructed two subgroups satisfying
\begin{equation}\label{eq:edge-index}
 [A'_{e,v}:E_e]=[A'_{e,w}:E_e]=2,
 \qquad
 |A'_{e,v}|=|A'_{e,w}|=2r.
\end{equation}
Since every subgroup of index two is normal
(see e.g. \cite[\S3.2, Example~(2), p.~91]{dummit-foote}),
we have
\[
 E_e\trianglelefteq A'_{e,v}
 \quad\text{and}\quad
 E_e\trianglelefteq A'_{e,w}.
\]
In particular, although $d$ need not be an involution
in $A_w$, both $cE_e$ and $dE_e$ are involutions in
their respective quotient groups, and
\begin{equation}\label{eq:edge-quotients}
 A'_{e,v}/E_e\cong A'_{e,w}/E_e\cong C_2.
\end{equation}

\smallskip
\noindent\textbf{Step 2. Constructing the new vertex group $H_e$.}
We first amalgamate $A'_{e,v}$ and $A'_{e,w}$ over
$E_e$ and then construct a finite $2$-group quotient
in which both factors embed. As in the construction
of $\Gamma_1$, this quotient will be obtained by
imposing a relation on the product $cd$. Recall that
the same admissible parameter $N$ is used for every
edge of $X$.

Fix $e=\{v,w\}\in E(X)$ and let $c=c_e$ and $d=d_e$
be as in Step~1. Set
\begin{equation}\label{def-te}
 K_e=A'_{e,v}*_{E_e}A'_{e,w}
 \quad\text{and}\quad t=cd.
\end{equation}
We claim that there are natural embeddings
\begin{equation}\label{eq:Ke-embedding}
 K_e\hookrightarrow A_v*_{E_e}A_w
 \hookrightarrow\Gamma.
\end{equation}
Indeed, by Proposition~\ref{thm:universal-amalgam},
the inclusions $A'_{e,v}\hookrightarrow A_v$ and
$A'_{e,w}\hookrightarrow A_w$ induce a homomorphism
from $K_e$ to $A_v*_{E_e}A_w$. This homomorphism is
injective on $E_e$, and every nonempty reduced word
in $K_e$ remains reduced in $A_v*_{E_e}A_w$.
Thus the first embedding follows from
Theorem~\ref{thm:normal-form}. For the second embedding,
we may start with the edge $e$ and successively
amalgamate the remaining vertex groups along $X$,
applying Theorem~\ref{thm:normal-form}(1) at each step.
We henceforth regard $K_e$ as a subgroup of $\Gamma$.

Recall from Step~1 that $E_e$ is normal in both
$A'_{e,v}$ and $A'_{e,w}$. Since these two subgroups
generate $K_e$, we have $E_e\trianglelefteq K_e$.
By Proposition~\ref{thm:universal-amalgam}, we see that the natural quotient maps on the two factors induce a homomorphism
\[
 K_e/E_e\longrightarrow
 (A'_{e,v}/E_e)*(A'_{e,w}/E_e).
\]
Conversely, the inclusions of the two factors into
$K_e$ induce a homomorphism in the reverse direction.
Since both compositions restrict to the identity on
the respective generating subgroups, the two maps
are inverse to each other. Thus, by
\eqref{eq:edge-quotients}, we have
\begin{equation}\label{eq:Ke-quotient}
 K_e/E_e
 \cong (A'_{e,v}/E_e)*(A'_{e,w}/E_e)
 \cong C_2*C_2,
\end{equation}
where the second isomorphism follows from
\eqref{eq:edge-quotients}.
The two factors in \eqref{eq:Ke-quotient} are generated
by the involutions $cE_e$ and $dE_e$, respectively.
These play the same role as $a^2$ and $b^2$ in the
construction of $\Gamma_1$. Imposing the additional
relation
$
 (tE_e)^N=\id
$
on $K_e/E_e$ gives the dihedral group $D_{2N}$ defined
in \eqref{eq:dihedral-presentation}. Composing the two
quotient maps
\[
 K_e\longrightarrow K_e/E_e
 \longrightarrow D_{2N},
\]
we obtain a surjective homomorphism
$\delta_e:K_e\to D_{2N}$ satisfying
\begin{equation}\label{eq:delta-e}
 \delta_e(h)=\id\quad(h\in E_e),\qquad
 \delta_e(c)=s_1,\qquad \delta_e(d)=s_2.
\end{equation}

However, since $E_e\subseteq\ker\delta_e$, the map
$\delta_e$ fails to be injective on either factor of
$K_e$ whenever $E_e$ is nontrivial. To overcome this
difficulty, we use the finite quotient
$\rho:\Gamma\to P$ in~(\ref{ih:2}).
By \eqref{eq:Ke-embedding}, we may define
\[
 \rho_e:=\rho|_{K_e}:K_e\longrightarrow P.
\]
Since $A'_{e,v}\leq A_v$ and $A'_{e,w}\leq A_w$,
(\ref{ih:2})(a) implies that
\[
 \ker\rho_e\cap A'_{e,v}
 =\ker\rho_e\cap A'_{e,w}
 =\{\id\}.
\]

Combining the two homomorphisms, we define
\begin{equation}\label{eq:joint-image}
 \varphi_e=(\rho_e,\delta_e),\quad
 H_e=\varphi_e(K_e)
 =\{(\rho_e(x),\delta_e(x)):x\in K_e\}
 \leq P\times D_{2N}.
\end{equation}
Since $P$ and $D_{2N}$ are finite $2$-groups, so is
$H_e$. Moreover, the first coordinate of $\varphi_e$
is injective on each factor of $K_e$. Hence the
restrictions
\[
 \varphi_e|_{A'_{e,v}}:A'_{e,v}\hookrightarrow H_e
 \quad\text{and}\quad
 \varphi_e|_{A'_{e,w}}:A'_{e,w}\hookrightarrow H_e
\]
are embeddings that agree on $E_e$, since
\[
 \varphi_e(h)=(\rho(h),\id)
 \qquad\text{for every }h\in E_e.
\]
We identify $A'_{e,v}$ and $A'_{e,w}$ with their
respective images in $H_e$ and regard $\varphi_e$
as a surjective homomorphism from $K_e$ onto $H_e$.

These embeddings will serve as the edge maps at the new vertex
$m_e$ in Step~4. For each $u\in\{v,w\}$, we will amalgamate
$A_u$ and $H_e$ over $A'_{e,u}$. By Theorem~\ref{thm:bass-serre}(1),
their images in the resulting group $\Gamma^+$ will then
intersect precisely in the common image of $A'_{e,u}$
(see \eqref{eq:expanded-intersections} below).

\smallskip
\noindent\textbf{Step 3. The local kernel and the central involution.}
We next determine $\ker\varphi_e$ and $|H_e|$, and
show that the two enlarged edge groups intersect
precisely in $E_e$ inside $H_e$. We then construct a
central involution in $H_e$ analogous to the half-turn
in the construction of $\Gamma_1$.

Recall from \eqref{eq:joint-image} that
$\varphi_e=(\rho_e,\delta_e)$. Denote by
$\operatorname{pr}_1$ and $\operatorname{pr}_2$ the
restrictions to $H_e$ of the two coordinate projections
of $P\times D_{2N}$. Thus the following diagram commutes.
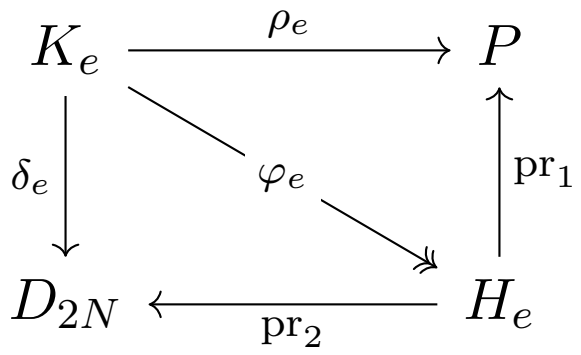
\[
\begin{tikzcd}[row sep=2.8em,column sep=5em]
 K_e \arrow[r,"\rho_e"] \arrow[d,"\delta_e"']
     \arrow[dr,two heads,"\varphi_e" description] &
 P \\
 D_{2N} & H_e \arrow[u,"\operatorname{pr}_1"']
              \arrow[l,"\operatorname{pr}_2"]
\end{tikzcd}
\]
In particular,
\begin{equation}\label{eq:joint-kernel}
 \ker\varphi_e=\ker\rho_e\cap\ker\delta_e.
\end{equation}

We first determine $\ker\delta_e$. Recall that $t=cd$.
By \eqref{eq:Ke-quotient} and
Theorem~\ref{thm:normal-form}, every element of
$K_e/E_e$ can be written uniquely in one of the forms
\[
 (tE_e)^k
 \quad\text{or}\quad
 (cE_e)(tE_e)^k,\qquad k\in\mathbb Z.
\]
Since $(tE_e)^k$ is a nonempty reduced word for every $k\geq1$, the element $tE_e$ has infinite order, and hence so does $t$.
Under the quotient map
$K_e/E_e\to D_{2N}$, the first form maps to the
rotation $(s_1s_2)^k$, while the second maps to the
reflection $s_1(s_1s_2)^k$. Since $s_1s_2$ has order
$N$, it follows that
\begin{equation}\label{eq:delta-kernel}
 \ker\delta_e
 =\left\{ut^{Nk}:u\in E_e,\ k\in\mathbb Z\right\}.
\end{equation}

In addition, since $\rho_e(t)\in P$, it follows
from \eqref{eq:admissible-power} that
$\rho_e(t)^{N/2}=\id$. Thus, for every $u\in E_e$
and $k\in\mathbb Z$,
\[
 \rho_e(ut^{Nk})
 =\rho(u)\rho_e(t)^{Nk}
 =\rho(u).
\]
Since $\rho$ is injective on $E_e$ by~(\ref{ih:2})(a),
combining \eqref{eq:joint-kernel} and
\eqref{eq:delta-kernel}, we get that
\begin{equation}\label{eq:H-kernel}
 \ker\varphi_e=\langle t^N\rangle
 \quad\text{and}\quad
 H_e\cong K_e/\langle t^N\rangle.
\end{equation}
In particular, $H_e$ is obtained from $K_e$ by imposing
the single additional relation $t^N=\id$.

We next compute $|H_e|$. Since
$\operatorname{pr}_2\circ\varphi_e=\delta_e$ and
$\varphi_e$ is surjective, we have
\begin{align*}
 \ker\operatorname{pr}_2
 =\varphi_e(\ker\delta_e)
 =\left\{\varphi_e(ut^{Nk}):u\in E_e,\ k\in\mathbb Z\right\}
 =\{(\rho(u),\id):u\in E_e\}
 =\varphi_e(E_e).
\end{align*}
Identifying $E_e$ with its image in $H_e$, we obtain
$\ker\operatorname{pr}_2=E_e$. Since $\delta_e$ is
surjective, so is $\operatorname{pr}_2$. Consequently,
\begin{equation}\label{eq:He-order}
 H_e/E_e\cong D_{2N}
 \quad\text{and}\quad
 |H_e|=|E_e|\,|D_{2N}|=2Nr.
\end{equation}

Moreover, by \eqref{eq:delta-e},
\[
 \operatorname{pr}_2(A'_{e,v})=\langle s_1\rangle
 \quad\text{and}\quad
 \operatorname{pr}_2(A'_{e,w})=\langle s_2\rangle.
\]
Since $\langle s_1\rangle\cap\langle s_2\rangle
=\{\id\}$, we have
$
 E_e\subseteq A'_{e,v}\cap A'_{e,w}
 \subseteq\ker\operatorname{pr}_2=E_e.
$
Hence
\begin{equation}\label{eq:enlarged-intersection}
 A'_{e,v}\cap A'_{e,w}=E_e.
\end{equation}

Finally, we construct a central involution in $H_e$
by lifting the half-turn in $D_{2N}$. Write
\[
 \widehat t:=\varphi_e(t)
 =(\rho_e(t),s_1s_2)\in H_e.
\]
Since $t$ has infinite order, by \eqref{eq:H-kernel},
for every $k\in\mathbb Z$,
\[
 \widehat t^{\,k}=\id
 \quad\Longleftrightarrow\quad
 t^k\in\langle t^N\rangle
 \quad\Longleftrightarrow\quad
 N\mid k.
\]
Thus $\widehat t$ has order $N$. Moreover, by
\eqref{eq:admissible-power},
\[
 z_e:=\widehat t^{\,N/2}
 =\bigl(\id,(s_1s_2)^{N/2}\bigr).
\]
Recall that the half-turn $(s_1s_2)^{N/2}$ is a central
involution in $D_{2N}$. Since the first coordinate of
$z_e$ is trivial, $z_e$ is a central involution in
$H_e$. Furthermore,
\[
 \operatorname{pr}_2(z_e)=(s_1s_2)^{N/2}
 \notin\langle s_1\rangle\cup\langle s_2\rangle,
\]
and hence $z_e$ belongs to neither enlarged edge group.

In summary, denoting by $Z(H_e)$ the center of $H_e$,
we have
\begin{equation}\label{eq:central}
 \begin{gathered}
 \operatorname{ord}(t)=\infty,\qquad
 \operatorname{ord}(\widehat t)=N,\\
 z_e=\widehat t^{\,N/2}\in Z(H_e),\qquad
 \operatorname{ord}(z_e)=2,\qquad
 z_e\notin A'_{e,v}\cup A'_{e,w}.
 \end{gathered}
\end{equation}

\smallskip
\noindent\textbf{Step 4. Constructing the quotient $\Gamma^+$.}
Having constructed $H_e$ for each $e\in E(X)$, we now
assemble the local constructions into a new path of
groups $X^+$. More precisely, we subdivide each edge
$e=\{v,w\}$ of $X$ by inserting a new vertex $m_e$
with vertex group $H_e$, as follows:
\begin{equation}\label{eq:expanded}
 A_v
 \mathrel{\overset{A'_{e,v}}{\longleftrightarrow}}
 H_e
 \mathrel{\overset{A'_{e,w}}{\longleftrightarrow}}
 A_w.
\end{equation}
The embeddings of $A'_{e,v}$ and $A'_{e,w}$ into
$A_v$ and $A_w$, respectively, are the natural
inclusions, while their embeddings into $H_e$ are
the restrictions of $\varphi_e$ constructed in Step~2.

Denote by $\Gamma^+$ the group associated with $X^+$
and by $T^+$ its Bass--Serre tree. By
Theorem~\ref{thm:bass-serre}(1), we have the natural
embeddings
\[
 j_v:A_v\hookrightarrow\Gamma^+
 \quad\text{and}\quad
 j_{H_e}:H_e\hookrightarrow\Gamma^+
\]
for every $v\in V(X)$ and $e\in E(X)$.

Fix $e=\{v,w\}\in E(X)$ and $u\in\{v,w\}$. The amalgamation
along the edge $\{u,m_e\}$ of $X^+$ identifies $j_u(h)$ with
$j_{H_e}(\varphi_e(h))$ for every $h\in A'_{e,u}$. By
Theorem~\ref{thm:bass-serre}(1) applied to this edge, these are
all the elements common to the two vertex groups in $\Gamma^+$.
Thus
\begin{equation}\label{eq:expanded-intersections}
 j_{H_e}(H_e)\cap j_u(A_u)
 =j_u(A'_{e,u})
 =j_{H_e}\bigl(\varphi_e(A'_{e,u})\bigr),
 \qquad u\in\{v,w\}.
\end{equation}

We now construct a homomorphism $\pi:\Gamma\to\Gamma^+$.
For every $e=\{v,w\}\in E(X)$ and $h\in E_e$, the
amalgamations in \eqref{eq:expanded} give
\[
 j_v(h)
 =j_{H_e}(\varphi_e(h))
 =j_{H_e}\bigl((\rho(h),\id)\bigr)
 =j_w(h).
\]
Thus the homomorphisms $(j_v)_{v\in V(X)}$ satisfy \eqref{eq:path-compatibility}.
By Corollary~\ref{cor:universal-path}, there exists a
unique homomorphism $\pi:\Gamma\to\Gamma^+$ such that
\[
 \pi|_{A_v}=j_v
 \qquad\text{for every }v\in V(X).
\]

We next relate the homomorphism $\pi$ to the local
quotient maps $\varphi_e$. For each $e\in E(X)$,
we claim that the following diagram commutes.
\begin{equation}\label{eq:local-quotient}
\begin{tikzcd}[row sep=2em,column sep=3.5em]
 K_e \arrow[r,two heads,"\varphi_e"]
     \arrow[d,hook] &
 H_e \arrow[d,hook,"j_{H_e}"] \\
 \Gamma \arrow[r,"\pi"'] & \Gamma^+
\end{tikzcd}
\qquad
 \pi|_{K_e}=j_{H_e}\circ\varphi_e.
\end{equation}
Indeed, for every $x\in A'_{e,v}$, by
\eqref{eq:expanded}, we have
$
 \pi(x)=j_v(x)=j_{H_e}(\varphi_e(x)).
$
The same identity holds for every $x\in A'_{e,w}$.
Since
$
 K_e=\langle A'_{e,v},A'_{e,w}\rangle,
$
the two homomorphisms agree on $K_e$, proving
\eqref{eq:local-quotient}.

Since $\varphi_e$ is surjective, it follows from
\eqref{eq:local-quotient} that
\[
 j_{H_e}(H_e)
 =j_{H_e}(\varphi_e(K_e))
 =\pi(K_e)\subseteq\pi(\Gamma).
\]
Moreover, $j_v(A_v)=\pi(A_v)\subseteq\pi(\Gamma)$
for every $v\in V(X)$. Thus $\pi(\Gamma)$ contains
all the vertex groups of $X^+$, which generate
$\Gamma^+$. Hence $\pi$ is surjective.

Finally, since $\pi|_{A_v}=j_v$ and $j_v$ is injective
for every $v\in V(X)$, we conclude that
\begin{equation}\label{eq:quotient-vertex}
 \pi(\Gamma)=\Gamma^+
 \quad\text{and}\quad
 \ker\pi\cap A_v=\{\id\}
 \qquad\text{for every }v\in V(X).
\end{equation}

In what follows, we identify the vertex groups $A_v$
and $H_e$ with their images in $\Gamma^+$ under $j_v$
and $j_{H_e}$, respectively. With this convention,
\eqref{eq:local-quotient} takes the simpler form
\[
 \pi|_{K_e}=\varphi_e
 \qquad\text{for every }e\in E(X).
\]

\smallskip
\noindent\textbf{Step 5. Factoring the auxiliary homomorphisms.}
Our next goal is to show that both $\rho$ and $\eta$
factor through the quotient map $\pi$. To this end,
we first establish a general criterion for a homomorphism
from $\Gamma$ to factor through $\pi$.

For each $e\in E(X)$, write $t_e=c_ed_e$ and
$\widehat t_e=\varphi_e(t_e)$. Recall from
\eqref{eq:H-kernel} and \eqref{eq:local-quotient} that
$
 \pi|_{K_e}=\varphi_e
 \ \text{and}\ 
 \ker\varphi_e=\langle t_e^N\rangle.
$ 
In particular,
\[
 \pi(t_e)=\widehat t_e
 \quad\text{and}\quad
 \pi(t_e^N)=\id.
\]

Let $L$ be a group and let $f:\Gamma\to L$ be a
homomorphism. We claim that
\begin{equation}\label{eq:factor-criterion}
 f\text{ factors through }\pi
 \quad\Longleftrightarrow\quad
 f(t_e^N)=\id\quad\text{for every }e\in E(X).
\end{equation}
Here $f$ factors through $\pi$ if there exists a
homomorphism $f^+:\Gamma^+\to L$ such that
$f=f^+\circ\pi$, as illustrated in the following
commutative diagram.
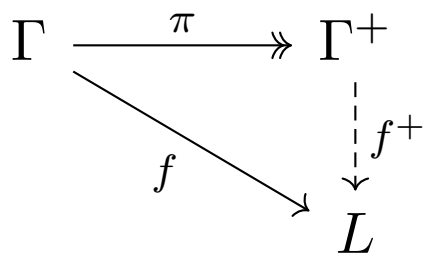
\[
\begin{tikzcd}[column sep=3.8em,row sep=1.9em]
 \Gamma \arrow[r,two heads,"\pi"] \arrow[dr,"f"'] &
 \Gamma^+ \arrow[d,dashed,"f^+"] \\
 & L
\end{tikzcd}
\]

The forward implication follows immediately from
$\pi(t_e^N)=\id$. Conversely, suppose that
$f(t_e^N)=\id$ for every $e\in E(X)$. We construct
$f^+$ by specifying its restrictions to the vertex
groups of $X^+$.
To do this, for each old vertex group $A_v$, let
$
 f_v=f|_{A_v}.
$ 
For each new vertex group $H_e$, since
$
 \ker\varphi_e=\langle t_e^N\rangle
 \subseteq\ker(f|_{K_e}),
$
there exists a unique homomorphism $f_e:H_e\to L$
such that
$
 f_e\circ\varphi_e=f|_{K_e}.
$ 
In particular, for every $e=\{v,w\}\in E(X)$,
\[
 \begin{aligned}
 f_e(\varphi_e(x))&=f(x)=f_v(x)
 &&\text{for every }x\in A'_{e,v},\\
 f_e(\varphi_e(x))&=f(x)=f_w(x)
 &&\text{for every }x\in A'_{e,w}.
 \end{aligned}
\]
Thus the homomorphisms $(f_v)_{v\in V(X)}$ and
$(f_e)_{e\in E(X)}$ satisfy the compatibility condition
\eqref{eq:path-compatibility} on the expanded path
$X^+$. By Corollary~\ref{cor:universal-path}, they
extend uniquely to a homomorphism
$f^+:\Gamma^+\to L$.
Then for every $v\in V(X)$ and $x\in A_v$, we have
$
 f^+(\pi(x))=f_v(x)=f(x).
$
Since the old vertex groups generate $\Gamma$, it
follows that $f^+\circ\pi=f$, proving
\eqref{eq:factor-criterion}.

As a consequence, we obtain an explicit description
of $\ker\pi$. Let
\[
 R=\big\langle\!\big\langle
 t_e^N:e\in E(X)
 \big\rangle\!\big\rangle_{\Gamma}
\]
be the \emph{normal closure} of
$\{t_e^N:e\in E(X)\}$ in $\Gamma$, that is, the
smallest normal subgroup of $\Gamma$ containing
all these elements. 
Since $\pi(t_e^N)=\id$, we have $R\subseteq\ker\pi$.
Conversely, the natural quotient map
$q:\Gamma\to\Gamma/R$ satisfies $q(t_e^N)=\id$
for every $e\in E(X)$. By \eqref{eq:factor-criterion},
$q$ factors through $\pi$, and hence
$\ker\pi\subseteq\ker q=R$. Therefore, we have 
\begin{equation*}\label{eq:global-kernel}
 \ker\pi=R
 \quad\text{and}\quad
 \Gamma^+\cong\Gamma/R.
\end{equation*}

We now apply \eqref{eq:factor-criterion} to the
homomorphisms $\rho:\Gamma\to P$ and $\eta:\Gamma\to Q$.
To this end, it suffices to show that
\[
 \rho(t_e^N)=\eta(t_e^N)=\id
 \qquad\text{for every }e\in E(X).
\]
In fact, we prove the stronger assertion that
\begin{equation}\label{eq:halfturn-kernel}
 \rho(t_e^{N/2})=\eta(t_e^{N/2})=\id
 \qquad\text{for every }e\in E(X).
\end{equation}

Fix $e=\{v,w\}\in E(X)$ and recall from \eqref{def-te} that
$t_e=c_ed_e$, where $c_e\in A_v$, $d_e\in A_w$ and
$\eta(c_e)=\id$. Since $\rho(t_e)\in P$ and $d_e\in A_w$,
it follows from \eqref{eq:admissible-power} and
(\ref{ih:2})(a) that
\[
 \rho(t_e)^{N/2}=\id
 \quad\text{and}\quad
 d_e^{N/2}=\id.
\]
Consequently,
\[
 \eta(t_e^{N/2})
 =(\eta(c_e)\eta(d_e))^{N/2}
 =\eta(d_e)^{N/2}
 =\eta(d_e^{N/2})
 =\id,
\]
proving \eqref{eq:halfturn-kernel}.

In addition, by \eqref{eq:factor-criterion}, there exist unique homomorphisms
$
 \rho_0^+:\Gamma^+\to P
 \ \text{and}\ 
 \eta^+:\Gamma^+\to Q
$ 
such that the following diagrams commute: 
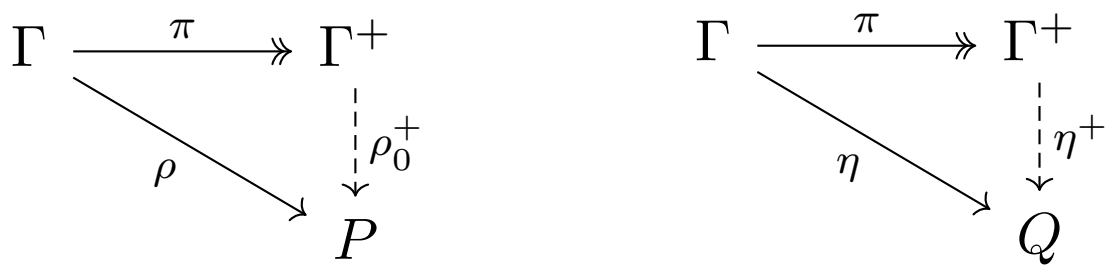
\[
\begin{tikzcd}[column sep=3.8em,row sep=1.9em]
 \Gamma \arrow[r,two heads,"\pi"]
         \arrow[dr,"\rho"'] &
 \Gamma^+ \arrow[d,dashed,"\rho_0^+"] \\
 & P
\end{tikzcd}
\qquad\qquad
\begin{tikzcd}[column sep=3.8em,row sep=1.9em]
 \Gamma \arrow[r,two heads,"\pi"]
         \arrow[dr,"\eta"'] &
 \Gamma^+ \arrow[d,dashed,"\eta^+"] \\
 & Q
\end{tikzcd}
\]
Since $\rho$ and
$\eta$ are surjective, both homomorphisms are surjective. 
Moreover, by
\eqref{eq:central} and \eqref{eq:local-quotient}, one has 
\[
 z_e=\widehat t_e^{\,N/2}
 =\varphi_e(t_e^{N/2})
 =\pi(t_e^{N/2}).
\]
Combining this with \eqref{eq:halfturn-kernel}, we obtain
\[
 \rho_0^+(z_e)=\eta^+(z_e)=\id
 \qquad\text{for every }e\in E(X).
\]

Finally, since $\rho_0^+\circ\pi=\rho$ and $\rho$ is
injective on each $A_v$ by~(\ref{ih:2})(a), we have
\[
 \ker\rho_0^+\cap\pi(A_v)=\{\id\}
 \qquad\text{for every }v\in V(X).
\]
By \eqref{eq:expanded}, every edge group of $X^+$ is
contained in the image of an old vertex group under
$\pi$. Hence $\rho_0^+$ is injective on every edge
group of $X^+$.

In summary, we now have
\begin{equation}\label{eq:factored-maps}
 \begin{gathered}
 \rho_0^+\circ\pi=\rho,\qquad
 \eta^+\circ\pi=\eta,\\
 \rho_0^+(z_e)=\eta^+(z_e)=\id
 \qquad\text{for every }e\in E(X),\\
 \ker\rho_0^+\cap A'=\{\id\}
 \qquad\text{for every edge group }A'\text{ of }X^+.
 \end{gathered}
\end{equation}

\smallskip
\noindent\textbf{Step 6. Constructing a finite quotient
preserving the vertex groups.}
Recall from \eqref{eq:central} and \eqref{eq:factored-maps}
that, for every $e\in E(X)$,
\[
 \id\ne z_e\in Z(H_e)\cap\ker\eta^+\cap\ker\rho_0^+.
\]
The central involutions $z_e$ will allow us to verify
(\ref{ih:3})(b) after reducing $X^+$. However, since
\[
 \ker\rho_0^+\cap H_e\ne\{\id\}
 \qquad\text{for every }e\in E(X),
\]
the homomorphism $\rho_0^+$ fails to satisfy
(\ref{ih:2})(a) on the new vertex groups.
Therefore, we seek a finite $2$-group $P^+$ and
surjective homomorphisms
\[
 \rho^+:\Gamma^+\to P^+
 \quad\text{and}\quad
 \lambda:P^+\to P
\]
such that
\begin{equation}\label{eq:finite-quotient}
 \lambda\circ\rho^+=\rho_0^+
 \quad\text{and}\quad
 \ker\rho^+\cap B=\{\id\}
\end{equation}
for every vertex group $B$ of $X^+$.

The key observation is that, by \eqref{eq:factored-maps},
$\rho_0^+$ is injective on every edge group of $X^+$.
As we will see below, this implies that the action of
$ 
 J:=\ker\rho_0^+
$ 
on $T^+$ has trivial edge stabilizers. The following
consequence of Serre's structure theorem will allow us
to decompose $J$ as a free product of a free group and
finitely many finite $2$-groups. We will use this
decomposition to construct $P^+$.

\begin{lemma}[Tree actions with trivial edge stabilizers]
\label{lem:tree-free-product}
Let a group $G$ act on a tree $T$ by graph automorphisms.
Suppose that the quotient graph $Y:=G\backslash T$ is
finite and that
\[
 \operatorname{Stab}_G(f)=\{\id\}
 \qquad\text{for every }f\in E(T).
\]
Then one can choose a representative $t_v\in V(T)$
of each vertex orbit $v\in V(Y)$ such that
\begin{equation}\label{eq:tree-free-product}
 F*\Bigl(\mathop{*}_{v\in V(Y)}
 \operatorname{Stab}_G(t_v)\Bigr)
 \cong G,
\end{equation}
where the isomorphism restricts to the natural inclusion
on each factor $\operatorname{Stab}_G(t_v)$.
Here $F$ is a free group with one generator for each
unoriented edge of $Y$ outside a spanning tree of $Y$.
In particular,
\[
 \operatorname{rank}(F)=|E(Y)|-|V(Y)|+1.
\]
\end{lemma}

For a proof of Lemma~\ref{lem:tree-free-product} based
on Serre's structure theorem, see
Appendix~\ref{app:stabilizers}.

\begin{lemma}[A finite quotient preserving vertex groups]
\label{lem:residual}
There exist a finite $2$-group $P^+$ and surjective
homomorphisms
$
 \rho^+:\Gamma^+\to P^+
 \ \text{and}\ 
 \lambda:P^+\to P
$
satisfying \eqref{eq:finite-quotient}.
\end{lemma}

\begin{proof}
Recall that $J=\ker\rho_0^+$. We first reduce the
problem to finding a normal subgroup
$U_0\trianglelefteq\Gamma^+$ satisfying
\begin{equation}\label{eq:normal-subgroup-goal}
 \begin{gathered}
 U_0\subseteq J,\qquad [J:U_0]=2^\ell
 \quad\text{for some integer }\ell\geq0,\\
 U_0\cap B=\{\id\}
 \quad\text{for every vertex group }B\text{ of }X^+.
 \end{gathered}
\end{equation}
Indeed, given such a subgroup, let
$
 P^+=\Gamma^+/U_0
 \ \text{and}\ 
 \rho^+:\Gamma^+\to P^+
$ 
be the corresponding quotient group and quotient map.
$
 [\Gamma^+:J]=|P|.
$ 
Consequently,
\[
 |P^+|
 =[\Gamma^+:U_0]
 =[\Gamma^+:J][J:U_0]
 =|P|\,2^\ell,
\]
so $P^+$ is a finite $2$-group. Moreover, for every
vertex group $B$ of $X^+$,
\[
 \ker\rho^+\cap B=U_0\cap B=\{\id\}.
\]
Since $U_0\subseteq J=\ker\rho_0^+$, the map
$
 \lambda:P^+\to P,\ 
 gU_0\longmapsto\rho_0^+(g)
$
is a well-defined surjective homomorphism satisfying
$\lambda\circ\rho^+=\rho_0^+$. 
 Thus
\eqref{eq:finite-quotient} follows from
\eqref{eq:normal-subgroup-goal}.

Now let us turn to the construction of $U_0$. We first obtain a free product
decomposition of $J$ by applying
Lemma~\ref{lem:tree-free-product} to its action on $T^+$.
Let $f=gA'$ be an edge of $T^+$, where $A'$ is an
edge group of $X^+$. By
Theorem~\ref{thm:bass-serre}(4), the normality of $J$
in $\Gamma^+$ and \eqref{eq:factored-maps}, we have
\begin{equation*}\label{eq:trivial-edge-stabilizers}
 \operatorname{Stab}_J(f)
 =J\cap gA'g^{-1}
 =g(J\cap A')g^{-1}
 =\{\id\}.
\end{equation*} 

We next show that $J\backslash T^+$ is finite.
Indeed, let $k=[\Gamma^+:J]=|P|$ and choose
$g_1,\ldots,g_k\in\Gamma^+$ such that
\[
 \Gamma^+=\bigsqcup_{i=1}^k Jg_i.
\]
Then for every $t\in V(T^+)\cup E(T^+)$, we have
\[
 \Gamma^+t=\bigcup_{i=1}^k J(g_it).
\]
Thus each $\Gamma^+$-orbit is a union of at most $k$
distinct $J$-orbits. Since
$\Gamma^+\backslash T^+\cong X^+$ is finite by
Theorem~\ref{thm:bass-serre}(3), so is
$J\backslash T^+$.

It now follows from Lemma~\ref{lem:tree-free-product}
that, after omitting the trivial vertex stabilizers,
\begin{equation}\label{eq:J-free-product}
 J\cong F*J_1*\cdots*J_m,
\end{equation}
where $F$ is a free group and
$J_1,\ldots,J_m$ are the nontrivial stabilizers of
the chosen vertex orbit representatives.
Writing these representatives as $h_iB_i$, where
$h_i\in\Gamma^+$ and $B_i$ is a vertex group of $X^+$,
we have
\begin{equation}\label{def-Ji}
 J_i=\operatorname{Stab}_J(h_iB_i)
 =J\cap h_iB_i h_i^{-1},
 \qquad 1\leq i\leq m.
\end{equation}
Since each $B_i$ is a finite $2$-group, so is $J_i$.

We next construct a normal subgroup $U\trianglelefteq J$
such that $J/U$ is a finite $2$-group and
\[
 U\cap\operatorname{Stab}_J(t)=\{\id\}
 \qquad\text{for every }t\in V(T^+).
\]
For $1\leq i\leq m$, let
\[
 \iota_i:J_i\hookrightarrow\prod_{j=1}^m J_j
\]
be the natural embedding into the $i$-th coordinate.
By \eqref{eq:J-free-product} and  Corollary~\ref{cor:universal-path} with trivial
edge groups, there exists a unique homomorphism
\[
 \theta:J\longrightarrow\prod_{i=1}^m J_i
\]
such that
$
 \theta|_{J_i}=\iota_i,\  1\leq i\leq m,
 \ \text{and}\ 
 \theta(F)=\{\id\}.
$
Since the coordinate subgroups generate the direct
product, $\theta$ is surjective. Setting $U:=\ker\theta$,
we obtain
\begin{equation}\label{eq:J-finite-quotient}
 J/U\cong\prod_{i=1}^m J_i
 \quad\text{and}\quad
 U\cap J_i=\{\id\},\qquad 1\leq i\leq m.
\end{equation}
In particular, $J/U$ is a finite $2$-group.

By our choice of $J_1,\ldots,J_m$ in \eqref{def-Ji}, we can see that every nontrivial
vertex stabilizer in $J$ is conjugate in $J$ to
some $J_i$. 
More precisely, if $t=x(h_iB_i)$ for
some $x\in J$, then
\[
 \operatorname{Stab}_J(t)
 =x\operatorname{Stab}_J(h_iB_i)x^{-1}
 =xJ_ix^{-1}.
\]
Since $U\trianglelefteq J$, it follows from
\eqref{eq:J-finite-quotient} that
\[
 U\cap\operatorname{Stab}_J(t)
 =U\cap xJ_ix^{-1}
 =x(U\cap J_i)x^{-1}
 =\{\id\}.
\]
Consequently,
\begin{equation}\label{eq:trivial-vertex-intersection}
 U\cap\operatorname{Stab}_J(t)=\{\id\}
 \qquad\text{for every }t\in V(T^+).
\end{equation}

Although $U$ is normal in $J$, it need not be normal
in $\Gamma^+$. 
Therefore, we consider the
\emph{normal core} of $U$ in $\Gamma^+$.
Let $\mathcal R$ be a set of representatives of the
left cosets of $J$ in $\Gamma^+$ and let
\begin{equation}\label{eq:normal-core}
 U_0=\bigcap_{g\in\Gamma^+}gUg^{-1}
 =\bigcap_{g\in\mathcal R}gUg^{-1}, 
\end{equation}
where the second equality is from the fact that for any $g\in\Gamma^+$, writing $g=hx$ with
$h\in\mathcal R$ and $x\in J$, we have
$
 gUg^{-1}
 =h(xUx^{-1})h^{-1}
 =hUh^{-1},
$ 
since $U\trianglelefteq J$.

We claim that $[J:U_0]$ is a power of two.
Indeed, since $J\trianglelefteq\Gamma^+$ and $U\trianglelefteq J$,
for every $g\in\mathcal R$ we have
\[
 gUg^{-1}\trianglelefteq J
 \quad\text{and}\quad
 J/(gUg^{-1})\cong J/U.
\]
Consider the homomorphism
\[
 \Phi:J\longrightarrow
 \prod_{g\in\mathcal R}J/(gUg^{-1}),
 \qquad
 x\longmapsto\bigl(x(gUg^{-1})\bigr)_{g\in\mathcal R}.
\]
By \eqref{eq:normal-core}, we have 
\[
 \ker\Phi
 =\bigcap_{g\in\mathcal R}gUg^{-1}
 =U_0.
\]
Hence from the first isomorphism theorem we get 
\[
 J/U_0\cong\operatorname{Im}\Phi
 \leq\prod_{g\in\mathcal R}J/(gUg^{-1})
 \cong\prod_{g\in\mathcal R}J/U.
\]
Since $|\mathcal R|=[\Gamma^+:J]<\infty$ and $J/U$
is a finite $2$-group, so is $J/U_0$.
In particular, $[J:U_0]$ is a power of two.

Finally, let $B$ be any vertex group of $X^+$.
Viewing the identity coset $B$ as a vertex of $T^+$,
we have
$
 \operatorname{Stab}_J(B)=J\cap B.
$ 
Since $U_0\subseteq U\subseteq J$, it follows from
\eqref{eq:trivial-vertex-intersection} that
\[
 U_0\cap B
 \subseteq U\cap B
 =U\cap\operatorname{Stab}_J(B)
 =\{\id\}.
\]
Thus $U_0$ satisfies \eqref{eq:normal-subgroup-goal},
and the proof is complete.
\end{proof}

\smallskip
\noindent\textbf{Step 7. Reduction and verification of the
induction hypotheses.}
In Steps~1--6, we have constructed the expanded path of
groups $X^+$, its associated group $\Gamma^+$ and the
surjective homomorphisms
\[
 \pi:\Gamma\to\Gamma^+,\qquad
 \rho^+:\Gamma^+\to P^+,\qquad
 \eta^+:\Gamma^+\to Q.
\]
However, the path $X^+$ need not be reduced.
We now apply the collapse procedure described in
Section~\ref{subsect-trees} and verify that the resulting
path of groups and its associated group satisfy
(\ref{ih:1})--(\ref{ih:3}) with $2r$ in place of $r$.

\smallskip
\noindent\emph{Verification of (\ref{ih:1}).}
By \eqref{eq:edge-index} and \eqref{eq:He-order},
for every $e=\{v,w\}\in E(X)$, we have
\[
 |A'_{e,v}|=|A'_{e,w}|=2r
 \quad\text{and}\quad
 |H_e|=2Nr>2r.
\]
Moreover, since $X$ is reduced and its vertex groups
are finite $2$-groups, we have
\[
 |A_v|\geq2r
 \qquad\text{for every }v\in V(X).
\]
Thus an edge of $X^+$ can be collapsed precisely when
its old endpoint $v$ satisfies $|A_v|=2r$.

For each such vertex $v$, we collapse one of its
incident edges. If $v$ is an interior vertex of $X$,
then the other incident edge  joins two new vertices
and its edge group is a proper subgroup of both
vertex groups. In particular, all the new vertex
groups $H_e$, $e\in E(X)$, are retained.

Denote by $X_{n+1}$ the resulting reduced path of groups
and by $T_{n+1}$ its Bass--Serre tree. Recall from
Section~\ref{subsect-trees} that collapsing edges
does not change the associated group. Hence we set
\[
 \Gamma_{n+1}=\Gamma^+
 \quad\text{and}\quad
 \pi_n=\pi.
\]
Every vertex group of $X_{n+1}$ is a finite $2$-group,
and every remaining edge group has order
$
 2r=2^{n+1}.
$
Furthermore, $X_{n+1}$ has at least one edge.
Otherwise, $\Gamma_{n+1}$ would coincide with a single
finite vertex group, contradicting the existence of
the surjection $\eta^+:\Gamma_{n+1}\to Q$ onto the
infinite group $Q$.

Finally, for every $v\in V(X_n)$, there exists
$w\in V(X_{n+1})$ such that
\begin{equation}\label{eq:vertex-preservation}
 \ker\pi_n\cap A_v=\{\id\}
 \quad\text{and}\quad
 \pi_n(A_v)\subseteq A_w.
\end{equation}
Indeed, the first assertion follows from
\eqref{eq:quotient-vertex}, while the second follows
from the collapse procedure. Consequently, by
(\ref{ih:1}) for $\Gamma_n$,
\[
 S\subseteq\bigcup_{w\in V(X_{n+1})}A_w.
\]
This proves (\ref{ih:1}) for $\Gamma_{n+1}$.

\smallskip
\noindent\emph{Verification of (\ref{ih:2}).}
Let
\[
 P_{n+1}=P^+
 \quad\text{and}\quad
 \rho_{n+1}=\rho^+.
\]
By Lemma~\ref{lem:residual} and
\eqref{eq:finite-quotient}, $\rho^+$ is injective on
every vertex group of $X^+$. Since every vertex group
of $X_{n+1}$ is a vertex group of $X^+$, we obtain
\[
 \ker\rho_{n+1}\cap A_w=\{\id\}
 \qquad\text{for every }w\in V(X_{n+1}),
\]
which proves (\ref{ih:2})(a).

To verify (\ref{ih:2})(b), recall from
\eqref{eq:factored-maps} and \eqref{eq:finite-quotient}
that
$
 \lambda\circ\rho^+\circ\pi
 =\rho_0^+\circ\pi
 =\rho.
$ 
Together with (\ref{ih:2})(b) for $\Gamma_n$, this
gives the following commutative diagram.
\[
\begin{tikzcd}[row sep=2em,column sep=3.4em]
 \Gamma_0 \arrow[r,"\pi_{0,n}"]
          \arrow[d,"\alpha"'] &
 \Gamma_n \arrow[r,"\pi_n"]
          \arrow[d,"\rho_n"] &
 \Gamma_{n+1} \arrow[d,"\rho_{n+1}"] \\
 P_0 & P_n \arrow[l,"\sigma"] &
 P_{n+1} \arrow[l,"\lambda"]
\end{tikzcd}
\]
Following the outer rectangle, we obtain
\begin{align*}
 \alpha
 &=\sigma\circ\lambda\circ\rho_{n+1}
   \circ\pi_n\circ\pi_{0,n}
 =(\sigma\circ\lambda)\circ\rho_{n+1}
   \circ\pi_{0,n+1}.
\end{align*}
Thus (\ref{ih:2})(b) holds for $\Gamma_{n+1}$ with
$\sigma_{n+1}:=\sigma\circ\lambda$.

\smallskip
\noindent\emph{Verification of (\ref{ih:3}).}
Set $\eta_{n+1}=\eta^+$. By \eqref{eq:factored-maps},
\begin{equation*}\label{eq:eta-compatible}
 \eta_{n+1}\circ\pi_n=\eta_n.
\end{equation*}
Since $\eta_n(a)=\bar a$ and $\eta_n(b)=\bar b$,
it follows that
\[
 \eta_{n+1}(a)=\bar a
 \quad\text{and}\quad
 \eta_{n+1}(b)=\bar b.
\]
This proves (\ref{ih:3})(a).

To verify (\ref{ih:3})(b), fix an edge
$f\in E(X_{n+1})$. By the collapse procedure, $f$
arises from one of the two edges in
\eqref{eq:expanded} for some $e=\{v,w\}\in E(X)$.
Moreover, $f$ remains incident to the new vertex
$m_e$ with vertex group $H_e$, and its edge group
satisfies
\[
 E_f=A'_{e,v}
 \quad\text{or}\quad
 E_f=A'_{e,w},
\]
with the original embedding into $H_e$. 
By \eqref{eq:central} and \eqref{eq:factored-maps},
the central involution $z_e\in H_e$ satisfies
\[
 z_e\notin E_f,\qquad
 z_e^2=\id,\qquad
 z_eE_fz_e^{-1}=E_f,\qquad
 \eta_{n+1}(z_e)=\id.
\]
Thus we may take $c_f:=z_e$, proving
(\ref{ih:3})(b). This completes the induction.

\subsection{The geometry before collapse}\label{subsec:geometry}

Fix $n\geq0$ and an admissible $N=N_n$. As in
Section~\ref{subsec:induction}, write
\[
 \Gamma=\Gamma_n,\qquad \Gamma^+=\Gamma_{n+1},\qquad
 X=X_n,\qquad T=T_n,\qquad r=2^n,
\]
and let $\pi=\pi_n:\Gamma\to\Gamma^+$ be the
corresponding quotient map.

Recall that we first subdivide each edge of $X$ to
obtain the expanded path of groups $X^+$, and then collapse certain edges of $X^+$ to obtain the reduced path of groups $X_{n+1}$. 
Although the collapse leaves
the Cayley graph $\operatorname{Cay}(\Gamma^+,S)$
unchanged, some of the original vertex groups may
cease to occur as vertex groups of $X_{n+1}$.
Therefore, to keep track of the images of the original bags,
we work with $X^+$ and its Bass--Serre tree $T^+$ throughout this subsection.

In the following, fix an edge $f=gE_e$ of $T$, where
$e=\{v,w\}\in E(X)$. By Lemma~\ref{lem:bag-separator},
we can see that every path in $\operatorname{Cay}(\Gamma,S)$ joining
$gA_v\setminus C_f$ to $gA_w\setminus C_f$ intersects
the separating set
\[
 C_f=gA_v\cap gA_w=gE_e.
\]
We will show that
\[
 \pi(gA_v)\cap\pi(gA_w)=\pi(C_f).
\]
However, it is worth noting that a path in $\operatorname{Cay}(\Gamma^+,S)$
may join the two image bags while avoiding $\pi(C_f)$.

To describe such detours, we introduce an auxiliary
graph $Y$ obtained from $T^+$ by replacing each new
vertex and its incident edges by a polygon of length
$2N$ through its neighbors. We will show that $\pi$
induces a graph map $\Phi:T\to Y$ that is injective
on every subtree of diameter less than $2N$.
These geometric properties will be used in
Section~\ref{sec:separate} to control the connection
probabilities in successive quotients.

\smallskip
\noindent\textbf{Intersections of image bags.}
For $x\in\Gamma^+$, $v\in V(X)$ and $e\in E(X)$,
we refer to the vertices $xA_v$ and $xH_e$ of $T^+$
as \emph{old vertices} and \emph{new vertices},
respectively. In accordance with \eqref{eq:bag},
the corresponding bags are given by
\[
 B^+_{xA_v}=xA_v
 \quad\text{and}\quad
 B^+_{xH_e}=xH_e.
\]
We refer to these as \emph{old bags} and \emph{new bags},
respectively.

Recall from \eqref{eq:quotient-vertex} that $\pi$ is
injective on each vertex group $A_v$ and hence on
each edge group $E_e$. Identifying these groups with
their images under $\pi$, we have, for every
$g\in\Gamma$,
\begin{equation}\label{eq:image-cosets}
 \pi(gA_v)=\pi(g)A_v
 \quad\text{and}\quad
 \pi(gE_e)=\pi(g)E_e.
\end{equation}
In particular, the image of every bag of $T$ is an
old bag of $T^+$.

For any two subsets $U,W\subseteq\Gamma$, we always have
\[
 \pi(U\cap W)\subseteq\pi(U)\cap\pi(W).
\]
The reverse inclusion need not hold in general.
The following lemma shows that equality holds whenever
$U$ and $W$ are bags corresponding to adjacent vertices
of $T$.

\begin{lemma}[Intersections of image bags]
\label{lem:image-bag-intersection}
For every edge $f=gE_e$ of $T$, where
$e=\{v,w\}\in E(X)$, we have
\begin{equation}\label{eq:image-bag-intersection}
 \pi(gA_v)\cap\pi(gA_w)
 =\pi(gA_v\cap gA_w)
 =\pi(C_f).
\end{equation}
\end{lemma}

\begin{proof}
Fix $f=gE_e$ and write $x=\pi(g)$. By
\eqref{eq:image-cosets} and \eqref{eq:separator-coset},
it suffices to show that
\begin{equation}\label{eq-xAw}
 xA_v\cap xA_w=xE_e.
\end{equation}
Recall from \eqref{eq:expanded} and
Theorem~\ref{thm:bass-serre}(2) that the unique path
in $T^+$ joining $xA_v$ and $xA_w$ is
\[
 xA_v
 \mathrel{\overset{xA'_{e,v}}{\longleftrightarrow}}
 xH_e
 \mathrel{\overset{xA'_{e,w}}{\longleftrightarrow}}
 xA_w.
\]
By applying Lemma~\ref{lem:bag-properties}(1) to $X^+$, one has that 
every site belonging to both endpoint bags also belongs to the intermediate bag. Thus
$
 xA_v\cap xA_w\subseteq xH_e.
$ 
Consequently, by \eqref{eq:expanded-intersections}
and \eqref{eq:enlarged-intersection}, we obtain 
\begin{align*}
 xA_v\cap xA_w
 &=(xA_v\cap xH_e)\cap(xH_e\cap xA_w)
 =xA'_{e,v}\cap xA'_{e,w}
 =x(A'_{e,v}\cap A'_{e,w})
 =xE_e, 
\end{align*}
which is \eqref{eq-xAw}. 
\end{proof}

In particular, since $\pi$ is injective on $E_e$,
we have
\[
 |\pi(gA_v)\cap\pi(gA_w)|=|\pi(C_f)|=|C_f|=r.
\]
We next investigate how paths in
$\operatorname{Cay}(\Gamma^+,S)$ can bypass this
intersection.

\smallskip
\noindent\textbf{An auxiliary graph on the old vertices.}
Recall from~(\ref{ih:1}) that
\[
 S\subseteq\bigcup_{v\in V(X)}A_v.
\]
Thus, for every $x\in\Gamma^+$ and $s\in S$, there
exists $v\in V(X)$ such that
\begin{equation}\label{eq:old-bag-containment}
 \{x,xs\}\subseteq xA_v=B^+_{xA_v}.
\end{equation}
In particular, every edge of
$\operatorname{Cay}(\Gamma^+,S)$ is contained in an
old bag. Therefore, we can trace a path in the Cayley graph by choosing, for each successive edge, an old bag containing that edge.

To describe how to pass from one old bag to another
at a common site, we introduce an auxiliary graph $Y$.
The idea is to retain the vertex and edge groups of
$X$ in the coset description \eqref{eq:bass-serre-tree}
of $T$, replacing $\Gamma$ by its quotient $\Gamma^+$.

\begin{definition}[The auxiliary graph $Y$]
\label{def:auxiliary}
Let $Y$ be the graph with vertex and edge sets
\begin{equation}\label{eq:auxiliary-graph}
 V(Y):=\bigsqcup_{v\in V(X)}\Gamma^+/A_v
 \quad\text{and}\quad
 E(Y):=\bigsqcup_{e\in E(X)}\Gamma^+/E_e.
\end{equation}
For every $e=\{v,w\}\in E(X)$ and $x\in\Gamma^+$,
the edge $f^+=(e,xE_e)$ joins the vertices $xA_v$
and $xA_w$. We call $e$ the \emph{type} of $f^+$
and define its \emph{label} by
\begin{equation}\label{eq:edge-label}
 L(f^+)=xE_e\subseteq\Gamma^+.
\end{equation}
As in \eqref{eq:bass-serre-tree}, edges of different
types are distinct even when their labels coincide
as sets of sites. Whenever the type is clear, we
simply write $f^+=xE_e$.
Moreover, 
for each new vertex $gH_e$ of $T^+$, denote by
$Z_{gH_e}$ the subgraph of $Y$ with edge set
\begin{equation}\label{eq:polygon-edges}
 E(Z_{gH_e}):=\{(e,ghE_e):h\in H_e\}
\end{equation}
and vertex set consisting of the endpoints of these
edges.
\end{definition}

Equivalently, $Z_{gH_e}$ consists of all edges of
type $e$ whose labels are contained in the new bag
$gH_e$, together with their endpoints.

\begin{remark}
\label{rem:edge-subgraph}
Fix an edge $f^+=(e,xE_e)$ of $Y$, where
$e=\{v,w\}\in E(X)$.
\begin{enumerate}
\item\label{rem:representative}
The endpoints of $f^+$ and the new vertex $xH_e$
of $T^+$ are independent of the choice of the
representative of $xE_e$. Indeed, since $E_e\leq A_v\cap A_w\cap H_e$, we have
\[
 x'E_e=xE_e
 \quad\Longrightarrow\quad
 x'A_v=xA_v,\quad x'A_w=xA_w,\quad x'H_e=xH_e.
\]

\item\label{rem:unique-subgraph}
The edge $f^+$ belongs to exactly one of the subgraphs
defined in \eqref{eq:polygon-edges}, namely $Z_{xH_e}$.
Indeed, since $E_e\leq H_e$, for every $g\in\Gamma^+$,
\[
 f^+\in E(Z_{gH_e})
 \quad\Longleftrightarrow\quad
 x\in gH_e
 \quad\Longleftrightarrow\quad
 xH_e=gH_e.
\]
Consequently, we see that 
\begin{equation}\label{eq:polygon-partition}
 E(Y)=\bigsqcup_{e\in E(X)}
       \bigsqcup_{gH_e\in\Gamma^+/H_e}
       E(Z_{gH_e}).
\end{equation}
\end{enumerate}
\end{remark}

We next show that each subgraph $Z_{gH_e}$ is a
cycle of length $2N$ whose vertices are precisely
the neighbors of $gH_e$ in $T^+$. Thus, $Y$ can be
obtained from $T^+$ by replacing each new vertex
and its incident edges by a polygon through its
neighbors (see Figure~\ref{fig:extension} below).

\begin{lemma}[Polygons and bags in $Y$]
\label{lem:polygons}
The auxiliary graph $Y$ has the following properties.
\begin{enumerate}

\item
For every new vertex $gH_e$ of $T^+$, where
$e=\{v,w\}\in E(X)$, the subgraph $Z_{gH_e}$ is a
cycle of length $2N$, called the \emph{polygon} at
$gH_e$. Its vertices are precisely the neighbors of
$gH_e$ in $T^+$, with $N$ vertices of each type $v$
and $w$. Moreover, its edge labels partition the
new bag $gH_e$ into $2N$ sets of $r$ sites each.
More precisely,
\begin{equation}\label{eq:polygon-labels}
 gH_e=\bigsqcup_{f\in E(Z_{gH_e})}L(f),
 \qquad
 |L(f)|=r,\quad f\in E(Z_{gH_e}).
\end{equation}

\item
For every edge $f^+=(e,xE_e)$ of $Y$, where
$e=\{v,w\}\in E(X)$, we have
\begin{equation}\label{eq:label-intersection}
 L(f^+)=B^+_{xA_v}\cap B^+_{xA_w}
 =xA_v\cap xA_w=xE_e.
\end{equation}

\item
For each $x\in\Gamma^+$, let $Y_x$ be the subgraph
of $Y$ with vertex and edge sets
\begin{equation*}\label{eq:site-subgraph}
 V(Y_x):=\{u\in V(Y):x\in B_u^+\},\quad
 E(Y_x):=\{f\in E(Y):x\in L(f)\}.
\end{equation*}
Then the maps
\[
 v\longmapsto xA_v
 \quad\text{and}\quad
 e\longmapsto(e,xE_e)
\]
define a graph isomorphism from $X$ onto $Y_x$.
In particular, any two vertices of $Y$ whose bags
contain $x$ can be joined by a path in $Y$ of length
at most $\operatorname{diam}(X)$ along which every
edge label contains $x$.

\item
Any two distinct polygons of $Y$ have at most one
vertex in common. Moreover, every simple cycle in
$Y$ is a polygon. In particular,
\begin{equation}\label{eq:Y-girth}
 \operatorname{girth}(Y)=2N, 
\end{equation}
where \emph{girth}$(Y)$ denotes the length of its shortest simple cycle. 
\end{enumerate}
\end{lemma}

\begin{proof}
(1) 
Fix a new vertex $gH_e$ of $T^+$, where
$e=\{v,w\}\in E(X)$, and write $Z=Z_{gH_e}$.
By \eqref{eq:polygon-edges}, the edges of $Z$ are
of the form
$
 f_h:=(e,ghE_e),\  h\in H_e.
$
Recall that $f_h$ joins $ghA_v$ to $ghA_w$ and has
label $L(f_h)=ghE_e$.

We first identify the vertices of $Z$ and count them,
then establish \eqref{eq:polygon-labels}, and finally
show that $Z$ is a single cycle.

(a)\emph{ The vertices of $Z$.}
Recall from \eqref{eq:expanded} that the only neighbors
of $m_e$ in $X^+$ are $v$ and $w$. By
Theorem~\ref{thm:bass-serre}(2), every edge of $T^+$
incident to $gH_e$ belongs to a path of the form
\[
 ghA_v
 \mathrel{\overset{ghA'_{e,v}}{\longleftrightarrow}}
 gH_e
 \mathrel{\overset{ghA'_{e,w}}{\longleftrightarrow}}
 ghA_w,
 \qquad h\in H_e.
\]
Indeed, the representatives of the coset $gH_e$ are
precisely the elements $gh$, $h\in H_e$.
Consequently, the neighbors of $gH_e$ in $T^+$ are
exactly the endpoints of the edges $f_h$, $h\in H_e$.
In particular,
\begin{equation*}\label{eq:polygon-vertices}
 V(Z)=\{ghA_v:h\in H_e\}
 \sqcup\{ghA_w:h\in H_e\}.
\end{equation*} 
To count the distinct vertices of each type, fix
$u\in\{v,w\}$. By \eqref{eq:expanded-intersections},
we have $H_e\cap A_u=A'_{e,u}$. Thus, for every
$h,h'\in H_e$,
\begin{equation}\label{eq:polygon-neighbor}
 ghA_u=gh'A_u
 \ \Longleftrightarrow\ 
 h^{-1}h'\in H_e\cap A_u
 \ \Longleftrightarrow\ 
 h^{-1}h'\in A'_{e,u}
 \ \Longleftrightarrow\ 
 hA'_{e,u}=h'A'_{e,u}.
\end{equation}
It follows from \eqref{eq:edge-index} and
\eqref{eq:He-order} that the number of vertices of
type $u$ in $Z$ is
\[
 [H_e:A'_{e,u}]
 =\frac{|H_e|}{|A'_{e,u}|}
 =\frac{2Nr}{2r}=N.
\]
Since $v$ and $w$ are distinct types, we conclude
that $|V(Z)|=2N$.

(b) \emph{The edge labels of $Z$.}
Since all edges of $Z$ have type $e$, for any
$h,h'\in H_e$ we have
\[
 f_h=f_{h'}
 \ \Longleftrightarrow\ 
 ghE_e=gh'E_e
 \ \Longleftrightarrow\ 
 hE_e=h'E_e.
\]
Hence the edges of $Z$ are in one-to-one correspondence
with the left cosets of $E_e$ in $H_e$. In particular,
by \eqref{eq:He-order}, we see that 
\[
 |E(Z)|=[H_e:E_e]
 =\frac{|H_e|}{|E_e|}
 =\frac{2Nr}{r}=2N.
\]

Now let $\mathcal R_e$ be a set of representatives of the
left cosets of $E_e$ in $H_e$. Since
\[
 H_e=\bigsqcup_{h\in\mathcal R_e}hE_e,
\]
we obtain
\[
 gH_e
 =\bigsqcup_{h\in\mathcal R_e}ghE_e
 =\bigsqcup_{f\in E(Z)}L(f).
\]
Moreover, $|L(f_h)|=|ghE_e|=|E_e|=r$ for every
$h\in H_e$. This proves \eqref{eq:polygon-labels}.

(c) \emph{The graph $Z$ is a cycle.}
We first show that every vertex of $Z$ has degree two.
Fix $h\in H_e$ and $u\in\{v,w\}$. By
\eqref{eq:polygon-neighbor}, the edges of $Z$ incident
to $ghA_u$ are precisely
$ 
 \{f_{hk}:k\in A'_{e,u}\}.
$ 
Since $f_{hk}=f_{hk'}$ if and only if $kE_e=k'E_e$,
it follows from \eqref{eq:edge-index} that
\begin{equation*}\label{eq:polygon-degree}
 \deg_Z(ghA_u)=[A'_{e,u}:E_e]=2.
\end{equation*} 
Moreover, if $f_h$ and $f_{h'}$ have both endpoints
in common, then \eqref{eq:polygon-neighbor} and
\eqref{eq:enlarged-intersection} imply that
\[
 h^{-1}h'\in A'_{e,v}\cap A'_{e,w}=E_e.
\]
Hence $f_h=f_{h'}$, so $Z$ has no parallel edges.
Since every edge joins vertices of distinct types,
$Z$ has no loops either.

It remains to show that $Z$ is connected. Recall from
Step~2 in Section~\ref{subsec:induction} that
\[
 H_e=\varphi_e(K_e)
 =\langle A'_{e,v},A'_{e,w}\rangle.
\]
Thus, for every $h\in H_e$, we can write
\[
 h=k_1\cdots k_m,\qquad
 k_i\in A'_{e,v}\cup A'_{e,w}.
\]
By the preceding description of the incident edges,
$f_x$ and $f_{xk}$ have a common endpoint whenever
$x\in H_e$ and $k\in A'_{e,v}\cup A'_{e,w}$.
Consequently, in the sequence
\[
 f_{\id},\quad f_{k_1},\quad f_{k_1k_2},\quad
 \ldots,\quad f_{k_1\cdots k_m}=f_h,
\]
any two consecutive edges have a common endpoint.
Hence every edge of $Z$ belongs to the connected
component containing $f_{\id}$.
Therefore, we have shown that $Z$ is a finite connected
$2$-regular simple graph. 
Since $|V(Z)|=2N$, it is
a cycle of length $2N$, proving~Lemma \ref{lem:polygons}(1).

(2) Fix an edge $f^+=(e,xE_e)$ of $Y$, where
$e=\{v,w\}\in E(X)$. Since $\pi$ is surjective,
there exists $g\in\Gamma$ such that $\pi(g)=x$.
By \eqref{eq:image-cosets} and
Lemma~\ref{lem:image-bag-intersection}, we have
\begin{align*}
 B^+_{xA_v}\cap B^+_{xA_w}
 =\pi(gA_v)\cap\pi(gA_w)
 =\pi(gE_e)
 =xE_e=L(f^+),
\end{align*}
which is Lemma \ref{lem:polygons} (2). 

\smallskip
(3) 
Fix $x\in\Gamma^+$. By~(2), we can see that 
both endpoints of every edge in $E(Y_x)$ belong to
$V(Y_x)$. Thus $Y_x$ is a well-defined subgraph of $Y$.

Now for every $g\in\Gamma^+$ and $v\in V(X)$, we have
\[
 x\in gA_v
 \quad\Longleftrightarrow\quad
 gA_v=xA_v.
\]
Hence $xA_v$ is the unique vertex of type $v$ in $Y_x$.
Similarly, for every $e\in E(X)$,
\[
 x\in L((e,gE_e))
 \quad\Longleftrightarrow\quad
 gE_e=xE_e.
\]
Thus $(e,xE_e)$ is the unique edge of type $e$ in $Y_x$.
Consequently,
\begin{equation*}\label{eq:site-subgraph-cosets}
 V(Y_x)=\{xA_v:v\in V(X)\},\quad 
 E(Y_x)=\{(e,xE_e):e\in E(X)\}.
\end{equation*}
From this, we see that for every $e=\{v,w\}\in E(X)$, the edge $(e,xE_e)$
joins $xA_v$ and $xA_w$ by
Definition~\ref{def:auxiliary}. Hence the maps
$
 v\mapsto xA_v
 \ \text{and}\ 
 e\mapsto(e,xE_e)
$ 
are bijective and preserve incidence. This proves
that $Y_x\cong X$. 
In particular, $Y_x$ is connected and
$\operatorname{diam}(Y_x)=\operatorname{diam}(X)$.
The last assertion now follows from the definition
of $Y_x$.

(4) Let $Z_{t_1}$ and $Z_{t_2}$ be two distinct
polygons of $Y$. By part~(1), for $i=1,2$, we have 
\[
 V(Z_{t_i})=\{u\in V(T^+):u\sim_{T^+}t_i\}.
\]
If $Z_{t_1}$ and $Z_{t_2}$ had two distinct
vertices $u$ and $v$ in common, then
$
 u,t_1,v,t_2,u
$ 
would form a cycle of length four in $T^+$.
This contradicts with the fact that $T^+$ is a tree.
Hence
\begin{equation*}\label{eq:polygon-intersection}
 |V(Z_{t_1})\cap V(Z_{t_2})|\leq1.
\end{equation*}

It follows that $Y$ is a simple graph.
Indeed, since every edge of $Y$ belongs to
a simple cycle by \eqref{eq:polygon-partition}
and part~(1), $Y$ has no loops. Moreover, by
\eqref{eq:polygon-intersection}, any two distinct
vertices of $Y$ belong to at most one common
polygon. Since each polygon is a simple cycle,
there is at most one edge joining these vertices.

We next show that every simple cycle in $Y$
is a polygon. Let $C$ be a simple cycle in $Y$
and fix an edge $f\in E(C)$. By
\eqref{eq:polygon-partition}, there exists a
unique polygon $Z_t$ such that $f\in E(Z_t)$.
Suppose that $E(C)\not\subseteq E(Z_t)$.
Following $C$ from a vertex at which it leaves
$Z_t$ until its first return to $Z_t$, we obtain
a path $(u_0,u_1,\ldots,u_m)$ such that
$
 u_0,u_m\in V(Z_t),\  u_0\ne u_m,
$
and
\[
 f_i:=\{u_{i-1},u_i\}\notin E(Z_t),
 \qquad 1\leq i\leq m.
\]

For each $1\leq i\leq m$, let $Z_{t_i}$ be the unique
polygon containing $f_i$. Since $f_i\notin E(Z_t)$,
we have $t_i\ne t$. 
Moreover, by~(1), both
$u_{i-1}$ and $u_i$ are neighbors of $t_i$ in $T^+$.
Replacing each edge $f_i$ by the path
$
 u_{i-1},\ t_i,\ u_i
$ 
in $T^+$, we obtain a walk
$
 u_0,\ t_1,\ u_1,\ t_2,\ \ldots,\ t_m,\ u_m
$ 
in $T^+$ that avoids $t$.

Additionally, since $u_0$ and $u_m$ are distinct
vertices of $Z_t$, they are distinct neighbors of $t$ in $T^+$. Therefore, the unique simple path in $T^+$ joining them is 
$
 u_0,\ t,\ u_m.
$ 
Thus every walk in $T^+$ from $u_0$ to $u_m$ must
visit $t$. This leads a contradiction. 
Consequently, $C$ is contained in $Z_t$. Since $Z_t$
is itself a cycle, we have $C=Z_t$. By
(1), every polygon has length
$2N$, and hence
$
 \operatorname{girth}(Y)=2N.  
$ 
\end{proof}

\smallskip
\noindent\textbf{Detours around the images of separating sets.}
We now return to the separating set $C_f$ associated
with an edge $f=gE_e$ of $T$, where
$e=\{v,w\}\in E(X)$. Recall that the two image bags
$\pi(gA_v)$ and $\pi(gA_w)$ correspond to the endpoints
of the edge
$ 
 f^+=(e,\pi(g)E_e)
$ 
of $Y$, whose label is $L(f^+)=\pi(C_f)$.

By \eqref{eq:polygon-partition} and
Lemma~\ref{lem:polygons}(1),
$f^+$ belongs to a unique polygon $Z$ of length $2N$. 
Removing $f^+$ from $Z$, we can get a path of length $2N-1$ joining its two endpoints. 
The following result shows
that any path in $\operatorname{Cay}(\Gamma^+,S)$
joining the two image bags while avoiding $\pi(C_f)$ must visit at least one site in each of the remaining $2N-1$ edge labels of $Z$.

\begin{corollary}[Detours around an edge label]
\label{cor:polygon-detour}
Let $f^+=\{u,v\}$ be an edge of $Y$ and let $Z$ be
the unique polygon containing $f^+$. Suppose that
$\gamma$ is a path in $\operatorname{Cay}(\Gamma^+,S)$
joining $B_u^+$ to $B_v^+$ such that
$
 V(\gamma)\cap L(f^+)=\varnothing.
$ 
Then
\begin{equation}\label{eq:detour-labels}
 V(\gamma)\cap L(f)\ne\varnothing
 \qquad\text{for every }f\in E(Z)\setminus\{f^+\}.
\end{equation}
In particular, writing $Z=Z_{gH_e}$, we have
$
 |V(\gamma)\cap gH_e|\geq 2N-1.
$
\end{corollary}

\begin{proof}
For convenience, write $\gamma=(x_0,x_1,\ldots,x_m)$, where
$x_0\in B_u^+$ and $x_m\in B_v^+$.
We first construct a walk in $Y$ from $u$ to $v$
such that the label of every edge of the walk
intersects $V(\gamma)$.

By \eqref{eq:old-bag-containment}, for each
$1\leq i\leq m$, there exists $u_i\in V(Y)$ such that
$
 \{x_{i-1},x_i\}\subseteq B_{u_i}^+.
$
Let $u_0=u$ and $u_{m+1}=v$. Then
\[
 x_i\in B_{u_i}^+\cap B_{u_{i+1}}^+
 \qquad\text{for every }0\leq i\leq m.
\]
By Lemma~\ref{lem:polygons}(3), for each
$0\leq i\leq m$, there exists a path $\xi_i$ in
$Y_{x_i}$ joining $u_i$ to $u_{i+1}$. In particular,
$
 x_i\in L(f)
 \ \text{for every }f\in E(\xi_i).
$
By concatenating $\xi_0,\ldots,\xi_m$, we obtain a walk $\xi$ in $Y$ from $u$ to $v$ satisfying
\begin{equation}\label{eq:detour-walk}
 L(f)\cap V(\gamma)\ne\varnothing
 \qquad\text{for every }f\in E(\xi).
\end{equation}
Since $V(\gamma)\cap L(f^+)=\varnothing$, it follows
that $f^+\notin E(\xi)$.

We next show that
\begin{equation}\label{eq:detour-polygon}
 E(Z)\setminus\{f^+\}\subseteq E(\xi).
\end{equation}
Indeed, by deleting loops from $\xi$, we obtain a
simple path $\xi'$ from $u$ to $v$ with
\[
 E(\xi')\subseteq E(\xi)
 \quad\text{and}\quad
 f^+\notin E(\xi').
\]
Since $f^+$ joins $u$ and $v$, the union of $\xi'$
and $f^+$ is a simple cycle in $Y$. By
Lemma~\ref{lem:polygons}(4), we can see that this
cycle is a polygon. Since $Z$ is the unique polygon
containing $f^+$, we have
\[
 E(\xi')=E(Z)\setminus\{f^+\},
\]
which proves \eqref{eq:detour-polygon}.

Combining \eqref{eq:detour-walk} and
\eqref{eq:detour-polygon}, we get 
\eqref{eq:detour-labels}. Finally, by
\eqref{eq:polygon-labels} and the assumption that
$V(\gamma)\cap L(f^+)=\varnothing$, we have
\begin{align*}
 |V(\gamma)\cap gH_e|
 &=\sum_{f\in E(Z)\setminus\{f^+\}}
   |V(\gamma)\cap L(f)|
 \geq |E(Z)|-1=2N-1.
\end{align*}
This completes the proof.
\end{proof}

In the following, we illustrate Corollary~\ref{cor:polygon-detour} by
constructing an explicit detour in the first quotient
$\Gamma_1$.

\begin{example}[A detour in the first quotient]
\label{ex:first-detour}
Consider the quotient map
$\pi_0:\Gamma_0\to\Gamma_1$ constructed in
Section~\ref{subsec:induction}. Write
$A=\langle a\rangle$ and $B=\langle b\rangle$.
Recall that in $\operatorname{Cay}(\Gamma_0,S)$,
the two four-cycles $A$ and $B$ intersect only at
$\id$, and every path joining $a^2$ to $b^2$ passes
through $\id$ {\rm(}see Figure~\ref{fig-freeprod}{\rm)}.

We now construct a path from $a^2$ to $b^2$ in
$\operatorname{Cay}(\Gamma_1,S)$ that avoids $\id$.
To this end, let $N=N_0$ and set $\omega=a^2b^2\in\Gamma_1$.
Since $X_0$ consists of a single edge $e$ with
$E_e=\{\id\}$, it follows from \eqref{eq:He-order}
and \eqref{eq:central} that
\[
 H_e=\langle a^2,b^2\rangle\cong D_{2N},
 \qquad |H_e|=2N,\qquad
 \operatorname{ord}(\omega)=N.
\]

Consider the polygon $Z_{H_e}$ associated with the
new vertex $H_e$ of $T^+$. By
Definition~\ref{def:auxiliary}, for each $h\in H_e$,
the edge
$ 
 f_h:=(e,hE_e)
$ 
joins $hA$ to $hB$ and has label $L(f_h)=\{h\}$.
In particular, $f_{\id}$ joins $A$ to $B$ and has
label $\{\id\}$ {\rm(}see Figure~\ref{fig:first-detour} for an illustration{\rm)}.
\begin{figure}[htbp]
\centering
\begin{tikzpicture}[x=1.88cm,y=1.7cm,
                    font=\normalfont\small,thick]
\definecolor{bagA}{RGB}{0,91,168}
\definecolor{bagB}{RGB}{194,69,10}
\tikzset{
 av/.style={circle,fill=bagA,inner sep=2.7pt},
 bv/.style={circle,fill=bagB,inner sep=2.7pt}
}
\coordinate (a) at (-.92,1.1);
\coordinate (b) at (.92,1.1);

\draw (a)--node[above] {$f_{\id}$} (b);

\draw (a)--node[above left] {$f_{a^2}$} (-1.75,.48)
 --node[left] {$f_{\omega}$} (-1.75,-.48)
 --node[below left] {$f_{\omega a^2}$} (-.92,-1.1);

\draw (b)--node[above right] {$f_{b^2}$} (1.75,.48)
 --node[right] {$f_{\omega^{-1}}$} (1.75,-.48)
 --node[below right] {$f_{\omega^{-1}b^2}$} (.92,-1.1);

\draw[densely dotted]
 (-.92,-1.1) to[bend right=22] (.92,-1.1);

\node[av,label={[bagA]below right:$A$}] at (a) {};
\node[bv,label={[bagB]below left:$B$}] at (b) {};
\node[bv,label={[bagB]right:$a^2B$}] at (-1.75,.48) {};
\node[av,label={[bagA]left:$b^2A$}] at (1.75,.48) {};
\node[av,label={[bagA]right:$\omega A$}] at (-1.75,-.48) {};
\node[bv,label={[bagB]left:$\omega^{-1}B$}] at (1.75,-.48) {};
\node[bv,label={[bagB]below:$\omega a^2B$}] at (-.92,-1.1) {};
\node[av,label={[bagA]below:$\omega^{-1}b^2A$}] at (.92,-1.1) {};
\end{tikzpicture}
\caption{The illustration for polygon $Z_{H_e}$ of length $2N$ in $Y$,
where $H_e\cong D_{2N}$ and $\omega=a^2b^2$.
Here blue and orange vertices represent left cosets of
$A$ and $B$, respectively. 
The top edge $f_{\id}$
has label $\{\id\}$. The remaining $2N-1$ edges form
a path from $A$ to $B$, and their labels partition
$H_e\setminus\{\id\}$ into singletons.
The dotted arc represents the omitted portion of
the polygon.}
\label{fig:first-detour}
\end{figure}
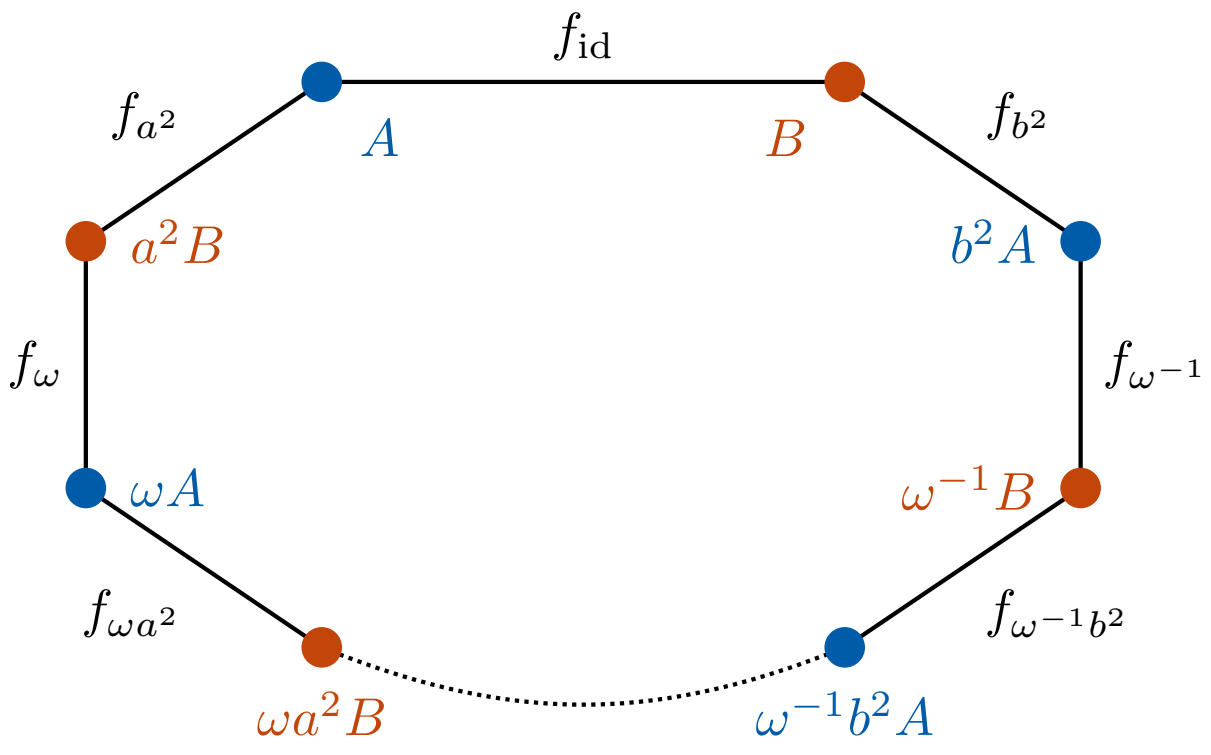

To describe the cyclic order of the edges of $Z_{H_e}$,
we observe that, for every $0\leq j\leq N-1$,
\begin{equation}\label{eq:first-polygon-order}
 \omega^j B
 \mathrel{\overset{f_{\omega^j}}{\longleftrightarrow}}
 \omega^j A
 \mathrel{\overset{f_{\omega^j a^2}}{\longleftrightarrow}}
 \omega^{j+1}B.
\end{equation}
Indeed, the edge $f_{\omega^j}$ joins $\omega^j B$
to $\omega^j A$, while the endpoints of
$f_{\omega^j a^2}$ are
\[
 \omega^j a^2 A=\omega^j A
 \quad\text{and}\quad
 \omega^j a^2 B=\omega^j a^2b^2B=\omega^{j+1}B.
\]
Since $\omega$ has order $N$, the last pair of edges
returns to $B$. Moreover, the decomposition
$
 H_e=\langle\omega\rangle
 \sqcup\langle\omega\rangle a^2
$ 
shows that the $2N$ edges in
\eqref{eq:first-polygon-order}, as $j$ ranges from
$0$ to $N-1$, are distinct and exhaust $E(Z_{H_e})$. 
In particular, the first two edges are $f_{\id}$
and $f_{a^2}$, while the last two are $f_{\omega^{-1}}$
and $f_{b^2}$, since
\[
 \omega^{N-1}a^2
 =\omega^{-1}a^2
 =(a^2b^2)^{-1}a^2
 =b^2.
\]

We now remove $f_{\id}$ from $Z_{H_e}$ and follow
the remaining path from $A$ to $B$. Reading the
unique site in each successive edge label, we get 
the sequence
\begin{equation}\label{eq:first-detour-sites}
 a^2\xrightarrow{\ b^2\ }\omega
 \xrightarrow{\ a^2\ }\omega a^2
 \xrightarrow{\ b^2\ }\omega^2
 \xrightarrow{\ a^2\ }\cdots
 \xrightarrow{\ b^2\ }\omega^{-1}
 \xrightarrow{\ a^2\ }b^2,
\end{equation}
where each arrow denotes right multiplication by
the indicated group element.
By \eqref{eq:polygon-labels}, this sequence lists
every element of $H_e\setminus\{\id\}$ exactly once. 
Since $S=\{a^{\pm1},b^{\pm1}\}$, each arrow in
\eqref{eq:first-detour-sites} can be realized by
two successive steps in $\operatorname{Cay}(\Gamma_1,S)$,
namely
\[
 h\longrightarrow hb\longrightarrow hb^2
 \quad\text{or}\quad
 h\longrightarrow ha\longrightarrow ha^2,
 \qquad h\in H_e.
\]
It remains to check that the intermediate sites
also avoid $\id$.
In fact, by \eqref{eq:expanded-intersections},
\[
 H_e\cap A=\langle a^2\rangle
 \quad\text{and}\quad
 H_e\cap B=\langle b^2\rangle.
\]
In particular, $a,b\notin H_e$. Hence, for every
$h\in H_e$,
$
 ha\notin H_e
 \ \text{and}\ 
 hb\notin H_e.
$ 
Thus all the intermediate sites lie outside $H_e$
and, in particular, differ from $\id$.

Therefore, we have obtained a walk from $a^2$ to $b^2$ in
$\operatorname{Cay}(\Gamma_1,S)$ avoiding $\id$.
By erasing loops, we get a path $\gamma$ with the same
endpoints that still avoids $\id$.
Furthermore, from Corollary~\ref{cor:polygon-detour}, we can see that $\gamma$ must
visit every site in $H_e\setminus\{\id\}$. Hence
\[
 V(\gamma)\cap H_e=H_e\setminus\{\id\}
 \quad\text{and}\quad
 |V(\gamma)\cap H_e|=2N-1.
\]
Thus the lower bound in Corollary \ref{cor:polygon-detour} is
attained in this example.
\end{example}

\smallskip
\noindent\textbf{Local injectivity and lifting.}
We now return to the general case $n\geq0$.
Recall from \eqref{eq:bass-serre-tree} and
\eqref{eq:auxiliary-graph} that $T$ and $Y$ have
the same vertex and edge types. The quotient map $\pi:\Gamma\to\Gamma^+$ induces a
graph map $\Phi:T\to Y$. We will show that, for every
fixed finite subtree of $T$, the restriction of $\Phi$ to $K$ is injective for all
sufficiently large admissible $N$. This local injectivity will allow us to lift portions of paths in the quotient back to the original Cayley graph in Section~\ref{sec:separate}.

\begin{lemma}[Local injectivity]\label{lem:local}
The quotient map $\pi:\Gamma\to\Gamma^+$ induces a
surjective graph map $\Phi:T\to Y$ given by
\begin{equation}\label{eq:tree-map}
 \Phi(gA_v)=\pi(g)A_v
 \quad\text{and}\quad
 \Phi(gE_e)=\pi(g)E_e.
\end{equation}
Moreover, the following statements hold.
\begin{enumerate}

\item
For every $t\in V(T)$, the map $\Phi$ induces a
bijection between the edges of $T$ incident to $t$
and the edges of $Y$ incident to $\Phi(t)$.

\item
For any two distinct vertices $t,t'\in V(T)$,
\begin{equation}\label{eq:tree-local-injectivity}
 d_T(t,t')<2N
 \quad\Longrightarrow\quad
 \Phi(t)\ne\Phi(t').
\end{equation}
In particular, the restriction of $\Phi$ to any
subtree of $T$ of diameter less than $2N$ is injective.

\item
For every finite set $F\subseteq\Gamma$, there exists
$N_F<\infty$ such that, for every admissible $N\geq N_F$,
the corresponding quotient map $\pi$ is injective on $F$.
\end{enumerate}
\end{lemma}

\begin{proof}
Recall from \eqref{eq:quotient-vertex} that $\pi$
is injective on each vertex group $A_v$ and hence
on each edge group $E_e$. As before, we identify
these groups with their images under $\pi$.

We first verify that \eqref{eq:tree-map} defines a surjective graph map. Indeed, by \eqref{eq:image-cosets},
for any $g,g'\in\Gamma$, we have
\[
 \begin{aligned}
 gA_v=g'A_v
 &\quad\Longrightarrow\quad
 \pi(g)A_v=\pi(g')A_v,\\
 gE_e=g'E_e
 &\quad\Longrightarrow\quad
 \pi(g)E_e=\pi(g')E_e.
 \end{aligned}
\]
Thus $\Phi$ is independent of the choice of coset
representatives.

Moreover, for every $e=\{v,w\}\in E(X)$, the edge
$gE_e$ of $T$ joins $gA_v$ to $gA_w$, while its
image $\pi(g)E_e$ in $Y$ joins $\pi(g)A_v$ to
$\pi(g)A_w$. Hence $\Phi$ preserves incidence.
Its surjectivity follows from that of $\pi$. 
In particular, by \eqref{eq:image-cosets} and
\eqref{eq:edge-label}, we have
\begin{equation}\label{eq:image-bag}
 B^+_{\Phi(t)}=\pi(B_t)
 \quad\text{and}\quad
 L(\Phi(f))=\pi(C_f)
\end{equation}
for every $t\in V(T)$ and $f\in E(T)$.

(1) 
Fix $t=gA_v\in V(T)$ and an edge
$e=\{v,w\}\in E(X)$. By
Theorem~\ref{thm:bass-serre}(2), for every $x\in\Gamma$,
\begin{align*}
 xE_e\text{ is incident to }t
 &\quad\Longleftrightarrow\quad xA_v=gA_v
 \quad\Longleftrightarrow\quad x\in gA_v.
\end{align*}
Hence the edges of type $e$ incident to $t$ in $T$
are precisely
$
 \{guE_e:u\in A_v\}.
$ 
Similarly, by Definition~\ref{def:auxiliary}, the
edges of type $e$ incident to $\Phi(t)=\pi(g)A_v$
in $Y$ are precisely
$
 \{\pi(g)uE_e:u\in A_v\}.
$ 

Since $\pi$ is injective on $A_v$ and $E_e\leq A_v$,
both sets are indexed by the same left cosets of
$E_e$ in $A_v$. More precisely, for every
$u,u'\in A_v$, we have 
\[
 guE_e=gu'E_e
 \quad\Longleftrightarrow\quad u^{-1}u'\in E_e
 \quad\Longleftrightarrow\quad
 \pi(g)uE_e=\pi(g)u'E_e.
\]
Combining this with 
$
 \Phi(guE_e)=\pi(g)uE_e,
$ 
we see that the map $\Phi$ induces a bijection between the two
sets of incident edges of type $e$. Taking the
disjoint union over all edges $e$ of $X$ incident
to $v$ proves (1) .

(2) 
Let $t,t'\in V(T)$ be distinct vertices satisfying
$d_T(t,t')<2N$. Denote by
$
 t=t_0,t_1,\ldots,t_m=t'
$ 
the unique simple path in $T$ joining $t$ to $t'$,
where $m=d_T(t,t')<2N$.
By~(1), consecutive edges of this path
have distinct images under $\Phi$. Hence
$
 \Phi(t_0),\Phi(t_1),\ldots,\Phi(t_m)
$ 
is a walk in $Y$ of length $m$ with no immediate
reversal.

Now suppose that $\Phi(t)=\Phi(t')$. Choose
$0\leq i<j\leq m$ such that $\Phi(t_i)=\Phi(t_j)$
and $j-i$ is minimal. Since $Y$ is a simple graph and the walk has no immediate reversal, we have $j-i\geq3$.
In addition, by minimality, one has that the vertices
$
 \Phi(t_i),\Phi(t_{i+1}),\ldots,\Phi(t_{j-1})
$ 
are pairwise distinct. Thus the corresponding
subwalk is a simple cycle of length
$
 j-i\leq m<2N,
$ 
contradicting \eqref{eq:Y-girth}.
This proves \eqref{eq:tree-local-injectivity}. 
In particular, if $T'\subseteq T$ is a subtree with
$\operatorname{diam}(T')<2N$, then $\Phi$ is injective
on $V(T')$ and hence on $T'$.

(3) 
Fix a nonempty finite set $F\subseteq\Gamma$ and
choose $v\in V(X)$. Let
\[
 D_F=\max_{g,h\in F}d_T(gA_v,hA_v)<\infty.
\]
Since $T$ is fixed independently of the choice of $N$,
we may take $N_F$ sufficiently large that $2N_F>D_F$.

Now let $N\geq N_F$ be admissible and suppose that
$\pi(g)=\pi(h)$ for some $g,h\in F$. By
\eqref{eq:tree-map}, we have 
\[
 \Phi(gA_v)=\pi(g)A_v
 =\pi(h)A_v=\Phi(hA_v).
\]
Since
$
 d_T(gA_v,hA_v)\leq D_F<2N,
$ 
it follows from \eqref{eq:tree-local-injectivity} that
$gA_v=hA_v$. Consequently,
\[
 g^{-1}h\in A_v\cap\ker\pi=\{\id\},
\]
where the last equality follows from
\eqref{eq:quotient-vertex}. Hence $g=h$, proving
(3). 
\end{proof}

By Lemma~\ref{lem:local}(1), once a
preimage of one endpoint of an edge in $Y$ is fixed,
the edge has a unique lift to $T$. 
The following corollary shows that the sites in its label can
also be lifted uniquely to the corresponding
separating set. We will use this property in
Section~\ref{subsec:transfer}.

\begin{corollary}[Lifting an edge and the sites in its label]
\label{cor:lift-label}
Let $f^+=\{u,v\}$ be an edge of $Y$ and fix
$t\in V(T)$ such that $\Phi(t)=u$. Then there exists
a unique edge $f=\{t,t'\}$ of $T$ satisfying
$
 \Phi(f)=f^+
 \ \text{and}\ 
 \Phi(t')=v.
$
Moreover,
\begin{equation}\label{eq:lift-label}
 L(f^+)
 =B^+_{\Phi(t)}\cap B^+_{\Phi(t')}
 =\pi(B_t\cap B_{t'})
 =\pi(C_f).
\end{equation}
In particular, the restriction
\begin{equation}\label{eq:label-bijection}
 \pi|_{C_f}:C_f\longrightarrow L(f^+)
\end{equation}
is a bijection.
\end{corollary}

\begin{proof}
The existence and uniqueness of $f$ follow from
Lemma~\ref{lem:local}(1). Since $\Phi$
preserves incidence and $\Phi(t)=u$, we have
$\Phi(t')=v$.
Moreover, by \eqref{eq:label-intersection}, \eqref{eq:image-bag}
and \eqref{eq:image-bag-intersection}, we obtain
\begin{align*}
 L(f^+)
 =B^+_{\Phi(t)}\cap B^+_{\Phi(t')}
 =\pi(B_t)\cap\pi(B_{t'})
 =\pi(B_t\cap B_{t'})
 =\pi(C_f),
\end{align*}
where the last equality follows from
Lemma~\ref{lem:bag-separator}. This proves
\eqref{eq:lift-label}. 
Finally, writing $f=gE_e$, we have $C_f=gE_e$.
Since $\pi$ is injective on $E_e$, it is also
injective on its left coset $gE_e$. Together with
\eqref{eq:lift-label}, this proves
\eqref{eq:label-bijection}.
\end{proof}

\subsection{The limiting group}\label{subsec:limit}

Consider the sequence of quotients
\[
 \Gamma_0\xrightarrow{\pi_0}\Gamma_1
 \xrightarrow{\pi_1}\Gamma_2
 \xrightarrow{\pi_2}\cdots
\]
constructed in Section~\ref{subsec:induction}, where,
for each $n\geq0$, the parameter $N_n$ is chosen to
satisfy \eqref{eq:admissible} with respect to $P_n$.
In this subsection, we construct the direct limit
$\Gamma_\infty$ of this sequence and show that
$\Gamma_\infty$ is nonamenable and has one end.
We mention that both conclusions hold for any admissible choice of the parameters $(N_n)_{n\geq0}$.

\smallskip
\noindent\textbf{The direct limit.}
For $0\leq n<m$, let
\[
 \pi_{n,m}=\pi_{m-1}\circ\cdots\circ\pi_n:
 \Gamma_n\longrightarrow\Gamma_m
\]
and let $\pi_{n,n}$ be the identity map on $\Gamma_n$.
Since
$
 \pi_{0,m}=\pi_{n,m}\circ\pi_{0,n}, 
 \ 0\leq n\leq m,
$ 
we have
$
 \ker\pi_{0,0}\subseteq\ker\pi_{0,1}
 \subseteq\ker\pi_{0,2}\subseteq\cdots.
$ 
Consequently,
\[
 R_\infty:=\bigcup_{n\geq0}\ker\pi_{0,n}
\]
is a normal subgroup of $\Gamma_0$. We then define
\begin{equation}\label{eq:direct-limit}
 \Gamma_\infty=\Gamma_0/R_\infty,
\end{equation}
which is the direct limit of the above sequence of quotients (see Robinson~\cite[\S1.4, especially p.~23]{robinson}).

For each $n\geq0$, since
$\ker\pi_{0,n}\subseteq R_\infty$, the natural quotient
map $\pi_{0,\infty}:\Gamma_0\to\Gamma_\infty$ factors
through $\pi_{0,n}$. More precisely, there exists a
unique surjective homomorphism
$\pi_{n,\infty}:\Gamma_n\to\Gamma_\infty$ such that
\[
 \pi_{n,\infty}(\pi_{0,n}(g))=gR_\infty, 
 \quad \text{for }g\in\Gamma_0.
\]
It follows that, for all $0\leq n\leq m$,
\begin{equation*}\label{eq:limit-compatibility}
 \pi_{n,\infty}
 =\pi_{m,\infty}\circ\pi_{n,m}.
\end{equation*}
Moreover, we claim that for each $n\geq0$,
\begin{equation}\label{eq:limit-kernel}
 \ker\pi_{n,\infty}
 =\bigcup_{m\geq n}\ker\pi_{n,m}.
\end{equation}
Indeed, for any $x=\pi_{0,n}(g)\in\Gamma_n$,
\begin{align*}
 x\in\ker\pi_{n,\infty}
\iff g\in R_\infty
 &\iff g\in\ker\pi_{0,m}
       \text{ for some }m\geq n\\
 &\iff x\in\ker\pi_{n,m}
       \text{ for some }m\geq n,
\end{align*}
where the second equivalence follows from the
monotonicity of the sequence
$(\ker\pi_{0,m})_{m\geq0}$.

We next record some properties of $\Gamma_\infty$
that will be used both in the proof of one-endedness
below and in the analysis of connection probabilities
in Section~\ref{sec:separate} below.

\begin{lemma}[Properties of the limiting group]\label{lem:limit}
The following statements hold.
\begin{enumerate}
\item
For every $n\geq0$ and $x,y\in\Gamma_n$,
\[
 \pi_{n,\infty}(x)=\pi_{n,\infty}(y)
 \quad\Longleftrightarrow\quad
 \pi_{n,m}(x)=\pi_{n,m}(y)
 \text{ for all sufficiently large }m.
\]
In particular, for every word $w$ in $S$,
\begin{equation}\label{eq:eventual-relation}
 w=\id\text{ in }\Gamma_\infty
 \quad\Longleftrightarrow\quad
 w=\id\text{ in }\Gamma_m
 \text{ for all sufficiently large }m.
\end{equation}

\item
For every integer $R\geq1$, there exists $n_0=n_0(R)$
such that, for all $n\geq n_0$, the map $\pi_{n,\infty}$
induces a rooted, label-preserving graph isomorphism
between the subgraphs induced by the balls of radius
$R$ about $\id$ in $\operatorname{Cay}(\Gamma_n,S)$
and $\operatorname{Cay}(\Gamma_\infty,S)$.

\item
For every $n\geq0$, the map $\pi_{n,\infty}$ is
injective on each vertex group and each edge group
of $X_n$. In particular,
\begin{equation}\label{eq:limit-edge-order}
 |\pi_{n,\infty}(E_e)|=2^n
 \qquad\text{for every }e\in E(X_n).
\end{equation}

\item
There exist surjective homomorphisms
\[
 \alpha_\infty:\Gamma_\infty\to P_0=C_4\times C_4
 \quad\text{and}\quad
 \eta_\infty:\Gamma_\infty\to Q=C_2*C_4
\]
such that
\begin{equation}\label{eq:limit-quotients}
 \alpha_\infty\circ\pi_{0,\infty}=\alpha,
 \qquad
 \eta_\infty\circ\pi_{0,\infty}=\eta_0.
\end{equation}
\end{enumerate}
\end{lemma}

\begin{proof}
(1) 
Fix $n\geq0$ and $x,y\in\Gamma_n$.
By \eqref{eq:limit-kernel},
\begin{align*}
 \pi_{n,\infty}(x)=\pi_{n,\infty}(y)
 &\iff x^{-1}y\in\ker\pi_{n,\infty}\\
 &\iff x^{-1}y\in\ker\pi_{n,m}
       \text{ for some }m\geq n\\
 &\iff \pi_{n,m}(x)=\pi_{n,m}(y)
       \text{ for some }m\geq n.
\end{align*}
Since the kernels $\ker\pi_{n,m}$ are increasing in $m$,
thus the last condition is equivalent to
\[
 \pi_{n,m}(x)=\pi_{n,m}(y)
 \qquad\text{for all sufficiently large }m.
\]

For a word $w$ in $S$, denote by $w_m$ and $w_\infty$
the elements represented by $w$ in $\Gamma_m$ and
$\Gamma_\infty$, respectively. Since
$
 \pi_{0,m}(w_0)=w_m
 \ \text{and}\ 
 \pi_{0,\infty}(w_0)=w_\infty,
$ 
taking $n=0$, $x=w_0$ and $y=\id$ in the above
equivalence yields \eqref{eq:eventual-relation}.

(2) Fix an integer $R\geq1$. For $k\geq0$, let
$\mathcal W_k$ denote the set of all words in $S$
of length at most $k$, including the empty word.
Since $S$ is finite, so is $\mathcal W_k$. 
By \eqref{eq:eventual-relation} and the finiteness
of $\mathcal W_{2R+1}$, there exists $n_0=n_0(R)$
such that, for all $n\geq n_0$,
\begin{equation}\label{eq:bounded-word-relation}
 w_n=\id
 \quad\Longleftrightarrow\quad
 w_\infty=\id
 \qquad\text{for every }w\in\mathcal W_{2R+1}.
\end{equation}
Indeed, if $w_\infty=\id$, then $w_n=\id$ for all
sufficiently large $n$, whereas if $w_\infty\ne\id$,
then $w_n\ne\id$ for every $n\geq0$, since
$\pi_{n,\infty}(w_n)=w_\infty$.

Fix $n\geq n_0$. The vertex sets of the two balls
are given by
\[
 B_{\Gamma_n}(\id,R)
 =\{u_n:u\in\mathcal W_R\},
 \qquad
 B_{\Gamma_\infty}(\id,R)
 =\{u_\infty:u\in\mathcal W_R\},
\]
where the balls are taken with respect to the
corresponding Cayley graph distances.
Since $\pi_{n,\infty}(u_n)=u_\infty$, we have
\[
 \pi_{n,\infty}\bigl(B_{\Gamma_n}(\id,R)\bigr)
 =B_{\Gamma_\infty}(\id,R).
\]
Moreover, for any $u,v\in\mathcal W_R$, we have
$uv^{-1}\in\mathcal W_{2R}$. Thus, by
\eqref{eq:bounded-word-relation}, one has 
\begin{align*}
 u_n=v_n
 &\iff (uv^{-1})_n=\id
 \iff (uv^{-1})_\infty=\id
 \iff u_\infty=v_\infty.
\end{align*}
Hence $\pi_{n,\infty}$ induces a bijection between
the two balls.

It remains to verify that this bijection preserves
adjacency and edge labels in both directions.
Here the oriented edge from $x$ to $xs$ is labelled
by $s\in S$. For any $u,v\in\mathcal W_R$ and $s\in S$,
we have $usv^{-1}\in\mathcal W_{2R+1}$. Applying
\eqref{eq:bounded-word-relation} again, we obtain
\begin{align*}
 u_ns=v_n
 \iff (usv^{-1})_n=\id
 \iff (usv^{-1})_\infty=\id
 \iff u_\infty s=v_\infty.
\end{align*}
Since $\pi_{n,\infty}(\id)=\id$, this proves
the desired rooted, label-preserving isomorphism.

(3) Fix $n\geq0$ and $v\in V(X_n)$.
By \eqref{eq:quotient-vertex} and
\eqref{eq:vertex-preservation}, the restriction
of $\pi_n$ to $A_v$ is injective and $\pi_n(A_v)$
is contained in a vertex group of $X_{n+1}$.
Applying these two properties successively, we see
that, for every $m\geq n$, the restriction of
$\pi_{n,m}$ to $A_v$ is injective and
$\pi_{n,m}(A_v)$ is contained in a vertex group
of $X_m$. In particular,
\[
 \ker\pi_{n,m}\cap A_v=\{\id\}
 \qquad\text{for every }m\geq n.
\]
It follows from \eqref{eq:limit-kernel} that
\begin{align*}
 \ker\pi_{n,\infty}\cap A_v
=\left(\bigcup_{m\geq n}\ker\pi_{n,m}\right)
   \cap A_v
 =\bigcup_{m\geq n}
   \bigl(\ker\pi_{n,m}\cap A_v\bigr)
 =\{\id\}.
\end{align*}
Thus $\pi_{n,\infty}$ is injective on $A_v$.

For each $e=\{v,w\}\in E(X_n)$, we have
$E_e\leq A_v\cap A_w$ and $|E_e|=2^n$
by~(\ref{ih:1}). Consequently,
\[
 |\pi_{n,\infty}(E_e)|=|E_e|=2^n,
\]
which proves \eqref{eq:limit-edge-order}. 
In particular, choosing an edge $e_n\in E(X_n)$
for each $n\geq0$, we obtain a sequence of finite
subgroups of $\Gamma_\infty$ given by
\[
 H_n:=\pi_{n,\infty}(E_{e_n}),
 \qquad |H_n|=2^n.
\]

(4) For each $n\geq0$, let
$
 \rho_n:\Gamma_n\to P_n
 \ \text{and}\ 
 \eta_n:\Gamma_n\to Q
$ 
be the surjective homomorphisms in~(\ref{ih:2})
and~(\ref{ih:3}), respectively. 
By~(\ref{ih:2})(b), there exists a homomorphism
$\sigma_n:P_n\to P_0$ such that
$
 \alpha=\sigma_n\circ\rho_n\circ\pi_{0,n}.
$ 
Thus $\ker\pi_{0,n}\subseteq\ker\alpha$. 
Additionally, by~(\ref{ih:3})(a) we have 
\[
 (\eta_n\circ\pi_{0,n})(a)=\bar a=\eta_0(a),
 \qquad
 (\eta_n\circ\pi_{0,n})(b)=\bar b=\eta_0(b).
\]
Combining this with $\Gamma_0=\langle a,b\rangle$, we get 
$
 \eta_0=\eta_n\circ\pi_{0,n}.
$ 
Consequently, for every $n\geq0$,
\[
 \ker\pi_{0,n}\subseteq\ker\alpha\cap\ker\eta_0.
\]
Taking the union over $n$ gives
\[
 R_\infty
 =\bigcup_{n\geq0}\ker\pi_{0,n}
 \subseteq\ker\alpha\cap\ker\eta_0.
\]
Hence the maps
\[
 \alpha_\infty(gR_\infty):=\alpha(g),
 \qquad
 \eta_\infty(gR_\infty):=\eta_0(g),
 \qquad g\in\Gamma_0,
\]
are well-defined homomorphisms satisfying
\eqref{eq:limit-quotients}. 
Furthermore, their surjectivity
follows from that of $\alpha$ and $\eta_0$.
\end{proof}

By Lemma~\ref{lem:limit}(4),
we can see that 
$ \alpha_\infty(a)=(a,\id)
 \ \text{and}\ 
 \alpha_\infty(b)=(\id,b).
$ 
Since the four elements
$
 (a,\id),\ (a^{-1},\id),\ 
 (\id,b),\ (\id,b^{-1})
$ 
are distinct and nontrivial in $P_0=C_4\times C_4$,
the same holds for $a,a^{-1},b,b^{-1}$ in
$\Gamma_\infty$. In particular,
$\operatorname{Cay}(\Gamma_\infty,S)$ is $4$-regular.

\smallskip
\noindent\textbf{Ends of the approximating groups.}
By Lemma~\ref{lem:limit}(2), we can see that the
Cayley graphs $\operatorname{Cay}(\Gamma_n,S)$
converge locally to
$\operatorname{Cay}(\Gamma_\infty,S)$ as $n\to\infty$.
We next examine how the number of ends changes
under this convergence. We begin with the
approximating groups $\Gamma_n$. 
For that, recall that an infinite, connected, locally finite
graph has infinitely many ends if, for every
integer $k\geq1$, there exists a finite set of
vertices whose removal leaves at least $k$
infinite components.

\begin{proposition}\label{prop:many-ends-before-limit}
For any choice of parameters $(N_k)_{k\geq0}$
satisfying \eqref{eq:admissible} for every $k\geq0$,
the group $\Gamma_n$ has infinitely many ends
for every $n\geq0$.
\end{proposition}

\begin{proof}
Fix $n\geq0$ and write
$G_n=\operatorname{Cay}(\Gamma_n,S)$.
We first show that the Bass--Serre tree $T_n$
has minimum degree at least two and contains
infinitely many vertices of degree at least three. 
For each $v\in V(X_n)$ and each edge $e$ incident
to $v$, the edges of type $e$ incident to
$gA_v$ in $T_n$ are precisely
$
 \{guE_e:u\in A_v\}.
$ 
Hence, by Theorem~\ref{thm:bass-serre}(2),
\begin{equation}\label{eq:tree-degree}
 \deg_{T_n}(gA_v)
 =\sum_{e\in E(X_n):\,v\in e}
   [A_v:E_e].
\end{equation}
Moreover, since $X_n$ is reduced and has at least one edge
by~(\ref{ih:1}), every index in
\eqref{eq:tree-degree} is at least two.
Consequently,
$\deg_{T_n}(t)\geq2$ for every $t\in V(T_n)$.

For $n=0$, the tree $T_0$ is $4$-regular.
Suppose now that $n\geq1$ and fix
$e\in E(X_{n-1})$. Recall from
Section~\ref{subsec:induction} that, in passing
from $X_{n-1}$ to $X_n$, we insert a vertex
$m_e$ with vertex group $H_e$. As shown in
the verification of~(\ref{ih:1}), this vertex
is retained after the collapses. 
By \eqref{eq:He-order} and~(\ref{ih:1}), one has 
\[
 |H_e|=2^nN_{n-1}
 \quad\text{and}\quad
 |E_f|=2^n, 
 \qquad\text{for }f\in E(X_n).
\]
Thus, for every edge $f$ of $X_n$ incident to
$m_e$,
$
 [H_e:E_f]=N_{n-1}.
$ 
Since $P_{n-1}$ maps onto $P_0$ by~(\ref{ih:2})(b),
we have $|P_{n-1}|\geq|P_0|=16$. Hence, by
\eqref{eq:tree-degree} and \eqref{eq:admissible}, we get 
\[
 \deg_{T_n}(gH_e)\geq N_{n-1}\geq4
 \qquad(g\in\Gamma_n).
\]
Moreover, $\Gamma_n$ is infinite, since it maps
onto $Q=C_2*C_4$ by~(\ref{ih:3}).
As $H_e$ is finite, we have
$
 [\Gamma_n:H_e]=\infty.
$ 
Hence $T_n$ contains infinitely many vertices
of type $m_e$, each of degree at least four.

We next show that deleting a suitable finite
subtree of $T_n$ produces arbitrarily many
infinite components. To do this, 
fix an integer $k\geq1$ and choose a finite
subtree $K$ of $T_n$ containing at least $k$
vertices of degree at least three in $T_n$.
Let $\partial_E K$ denote the edge boundary
of $V(K)$ in $T_n$. Since $|E(K)|=|V(K)|-1$,
we have
\begin{align*}
 |\partial_E K|
 &=\sum_{t\in V(K)}\deg_{T_n}(t)-2|E(K)|
 =2+\sum_{t\in V(K)}
       \bigl(\deg_{T_n}(t)-2\bigr)
 \geq k+2,
\end{align*}
where the last inequality follows from the
choice of $K$ and the fact that $T_n$ has
minimum degree at least two.
Since $T_n$ is a tree, each component of
$T_n\setminus V(K)$ is joined to $K$ by
exactly one edge of $\partial_E K$.
Moreover, each such component is infinite.
Indeed, a finite component would contain a
vertex of degree one in $T_n$, contradicting
the fact that $T_n$ has no leaves.

Writing $\mathcal D$ for the collection of
components of $T_n\setminus V(K)$. Therefore, we
have
\begin{equation}\label{eq:tree-infinite-components}
 |\mathcal D|=|\partial_E K|\geq k+2,
 \qquad
 |V(D)|=\infty
 \quad(D\in\mathcal D).
\end{equation}

We now transfer this separation from $T_n$
to $G_n$. Set
\[
 F=\bigcup_{t\in V(K)}B_t
\]
and, for each $D\in\mathcal D$, let
\[
 U_D=
 \left(\bigcup_{t\in V(D)}B_t\right)\setminus F.
\]
Since $K$ and all the vertex groups of $X_n$
are finite, we have $|F|<\infty$. 
Recall from Section~\ref{subsect-trees} that,
for every $x\in\Gamma_n$,
\[
 \{t\in V(T_n):x\in B_t\}
 =\{xA_v:v\in V(X_n)\}.
\]
In particular, each site belongs to exactly
$|V(X_n)|$ bags. Since every $D\in\mathcal D$
contains infinitely many vertices by
\eqref{eq:tree-infinite-components}, it follows
that
$|U_D|=\infty, \ D\in\mathcal D $.  
In addition, 
note that for $x\in\Gamma_n\setminus F$, the set
$ 
 \{t\in V(T_n):x\in B_t\}
$ 
is nonempty, disjoint from $V(K)$ and connected
by Lemma~\ref{lem:bag-properties}(1). 
Hence, it is contained in exactly one component
of $T_n\setminus V(K)$. Consequently,
\begin{equation}\label{eq:component-partition}
 \Gamma_n\setminus F
 =\bigsqcup_{D\in\mathcal D}U_D.
\end{equation} 
Moreover, by Lemma~\ref{lem:bag-properties}(2),
the endpoints of every edge of $G_n\setminus F$
belong to a common bag. Hence no edge of
$G_n\setminus F$ joins $U_D$ to $U_{D'}$ for
distinct $D,D'\in\mathcal D$.

Finally, it follows from \eqref{eq:component-partition}
that every component of $G_n\setminus F$ is
contained in some $U_D$.
Since $G_n$ is connected and locally finite
and $F$ is finite, $G_n\setminus F$ has only
finitely many components. As each $U_D$ is
infinite, it must contain at least one infinite
component of $G_n\setminus F$. 
Thus, by \eqref{eq:tree-infinite-components},
$G_n\setminus F$ has at least
$|\mathcal D|\geq k+2$ infinite components.
Since $k$ is arbitrary, $G_n$ has infinitely
many ends.
\end{proof}

Although every $\Gamma_n$ has infinitely
many ends, we will show that $\Gamma_\infty$
has only one end. The edge groups of $X_n$
play a crucial role in both arguments.
For each fixed $n$, their cosets give rise to
finite separating sets in
$\operatorname{Cay}(\Gamma_n,S)$.
In addition, by
Lemma~\ref{lem:limit}(3),
the vertex and edge groups of $X_n$ embed in
$\Gamma_\infty$. Identifying these groups with
their images, we have, for every $n\geq0$,
\[
 \Gamma_\infty
 =\langle A_v:v\in V(X_n)\rangle,
 \qquad
 |A_v\cap A_w|\geq2^n
 \quad\text{for every }\{v,w\}\in E(X_n).
\]
We will use these properties to establish
one-endedness. 
More precisely, suppose that
$\operatorname{Cay}(\Gamma_\infty,S)$ has more
than one end. By Hamann, Lehner, Miraftab and
R\"uhmann~\cite[Corollary~4.3]{hlmr}, it admits
a splitting tree-decomposition with respect to
$\Gamma_\infty$ (see
Corollary~\ref{cor:splitting-decomposition} below).
We will show that the induced action of
$\Gamma_\infty$ on the associated tree has
uniformly bounded edge stabilizers. Taking $n$
sufficiently large, the above properties then
force all the vertex groups of $X_n$ to fix a
common vertex of the tree, leading to a
contradiction.

\smallskip
\noindent\textbf{Tree-decompositions and ends.}
In Section~\ref{subsect-trees}, we considered bags
given by left cosets of vertex groups and indexed
by the vertices of a Bass--Serre tree. We now
consider a more general setting in which the bags
need not be cosets or even finite. We follow the
terminology of Hamann, Lehner, Miraftab and
R\"uhmann~\cite[\S\S2--4]{hlmr}.

Let $G$ be an infinite, connected, locally finite
graph. A \emph{tree-decomposition} of $G$ is a pair
$
 \bigl(\mathcal T,(D_t)_{t\in V(\mathcal T)}\bigr),
$ 
where $\mathcal T$ is a tree and
$D_t\subseteq V(G)$, called the \emph{bag} at $t$,
satisfying the following conditions.
\begin{enumerate}
\item[(T1)]
$\displaystyle\bigcup_{t\in V(\mathcal T)}D_t=V(G)$.

\item[(T2)]
For every $\{x,y\}\in E(G)$, there exists
$t\in V(\mathcal T)$ such that
$\{x,y\}\subseteq D_t$.

\item[(T3)]
For every $x\in V(G)$, the set
$
 \{t\in V(\mathcal T):x\in D_t\}
$ 
induces a connected subtree of $\mathcal T$.
\end{enumerate}
In particular, the bags introduced in
Section~\ref{subsect-trees} form a tree-decomposition
of the corresponding Cayley graph by
Lemma~\ref{lem:bag-properties}.

As in Lemma~\ref{lem:bag-separator}, each edge of
$\mathcal T$ gives rise to a separation of $G$.
More precisely, fix $f=\{t,t'\}\in E(\mathcal T)$
and let $\mathcal T_1$ and $\mathcal T_2$ be the
components of $\mathcal T-f$ containing $t$ and
$t'$, respectively. Set
\[
 C_f=D_t\cap D_{t'},\quad
 U_f=\bigcup_{s\in V(\mathcal T_1)}D_s,
 \quad
 V_f=\bigcup_{s\in V(\mathcal T_2)}D_s.
\]
We call $C_f$ the \emph{adhesion set} at $f$.
Then one has 
\begin{equation}\label{eq:adhesion-separation}
 U_f\cup V_f=V(G)
 \qquad\text{and}\qquad
 U_f\cap V_f=C_f.
\end{equation}
Indeed, the first equality follows from (T1).
For the second, it suffices to show that
$U_f\cap V_f\subseteq C_f$.
In fact, if $x\in U_f\cap V_f$, then there exist
$s_i\in V(\mathcal T_i)$, $i=1,2$, such that
$x\in D_{s_1}\cap D_{s_2}$. Since the unique path
in $\mathcal T$ from $s_1$ to $s_2$ contains $f$,
it follows from (T3) that
$
 x\in D_t\cap D_{t'}=C_f.
$ 
Moreover, by (T2), no edge of $G$ joins
$U_f\setminus C_f$ to $V_f\setminus C_f$.
Consequently, every path in $G$ from
$U_f\setminus C_f$ to $V_f\setminus C_f$
intersects $C_f$.

To describe when such a separation distinguishes
two ends of $G$, we first recall the definition of
an end in terms of rays. 
A \emph{ray} in $G$ is a one-way infinite simple
path. 
For a ray $R=(x_0,x_1,\ldots)$, any subpath
$(x_k,x_{k+1},\ldots)$, $k\geq0$, is called
a \emph{tail} of $R$.
We say two rays are equivalent if, for
every finite set $K\subseteq V(G)$, some component
of $G\setminus K$ contains a tail of each ray.
An \emph{end} of $G$ is an equivalence class of rays.
Since every infinite connected locally finite graph
contains a ray, $G$ has one end if and only if
$G\setminus K$ has exactly one infinite component
for every finite $K\subseteq V(G)$, in agreement
with the definition in Section~\ref{sec:intro}.

Suppose that $f\in E(\mathcal T)$ and $|C_f|<\infty$.
Since every ray visits $C_f$ only finitely many times,
it follows from \eqref{eq:adhesion-separation} and
the separation property above that every ray has
a tail contained in either $U_f\setminus C_f$ or
$V_f\setminus C_f$. Moreover, equivalent rays have
tails on the same side of $f$. 
We say that $f$ \emph{distinguishes two ends}
$\omega_1$ and $\omega_2$ of $G$ if, after possibly
interchanging $U_f$ and $V_f$, every ray in
$\omega_1$ has a tail in $U_f\setminus C_f$ and
every ray in $\omega_2$ has a tail in
$V_f\setminus C_f$. In particular,
\begin{equation}\label{eq:distinguish-ends}
 |U_f\setminus C_f|
 =|V_f\setminus C_f|=\infty.
\end{equation}

We are interested in tree-decompositions that are
compatible with a group action on $G$.
Let $\Lambda$ be a group acting on $G$ by graph
automorphisms. We say a tree-decomposition
$\bigl(\mathcal T,(D_t)_{t\in V(\mathcal T)}\bigr)$
of $G$ is \emph{$\Lambda$-invariant}
if $\Lambda$ acts on $\mathcal T$ by tree
automorphisms in such a way that
\begin{equation}\label{eq:invariant-bags}
 D_{gt}=gD_t:=\{gx:x\in D_t\}
 \qquad(g\in\Lambda,\ t\in V(\mathcal T)).
\end{equation}
In particular, for every $f=\{t,t'\}\in E(\mathcal T)$
and $g\in\Lambda$,
\begin{equation}\label{eq:invariant-adhesion}
 C_{gf}
 =D_{gt}\cap D_{gt'}
 =g(D_t\cap D_{t'})
 =gC_f.
\end{equation}
A $\Lambda$-invariant tree-decomposition is called
a \emph{splitting tree-decomposition} with respect
to $\Lambda$ if the following conditions hold.
\begin{enumerate}
\item[(i)]
Some edge of $\mathcal T$ distinguishes two ends
of $G$.

\item[(ii)]
$|C_f|<\infty$ for every $f\in E(\mathcal T)$.

\item[(iii)]
$\Lambda$ acts transitively on $E(\mathcal T)$.
\end{enumerate}

The following result guarantees the existence of
such a decomposition whenever $G$ has more than
one end.

\begin{corollary}[Hamann, Lehner, Miraftab and
R\"uhmann~{\cite[Corollary~4.3]{hlmr}}]
\label{cor:splitting-decomposition}
Let $\Lambda$ be a group acting by automorphisms
on a connected, locally finite graph $G$ with
at least two ends. Then $G$ admits a splitting
tree-decomposition with respect to $\Lambda$.
\end{corollary}

We are now ready to establish the two main
properties of $\Gamma_\infty$.

\begin{proposition}\label{prop:oneend}
For any choice of parameters $(N_n)_{n\geq0}$
satisfying \eqref{eq:admissible} for every $n\geq0$,
the limiting group $\Gamma_\infty$ is nonamenable
and has one end.
\end{proposition}

\begin{proof}
(1) 
By Lemma~\ref{lem:limit}(4), 
there exists a surjective homomorphism
$
 \eta_\infty:\Gamma_\infty\rightarrow Q=C_2*C_4.
$
Now consider the canonical surjective homomorphism
\[
 \theta:C_2*C_4\longrightarrow C_2\times C_4.
\]
By Serre~\cite[Part~I, \S1.3, Proposition~4]{serre},
$\ker\theta$ is a free group of rank
$
 (2-1)(4-1)=3.
$ 
In particular, $Q$ contains a subgroup isomorphic
to $F_2$ and, therefore,  is nonamenable
by~\cite[Corollary~4.5.2]{ccgroups}.
Since every quotient of an amenable group is
amenable~(see e.g.\ \cite[Proposition~4.5.4]{ccgroups}),
it follows that $\Gamma_\infty$ is nonamenable.

(2) 
Suppose, to the contrary, that
$
 G:=\operatorname{Cay}(\Gamma_\infty,S)
$ 
has more than one end. 
Consider the action of
$\Gamma_\infty$ on $G$ by left multiplication.
By Corollary~\ref{cor:splitting-decomposition},
there exists a splitting tree-decomposition
$
 \bigl(\mathcal T,(D_t)_{t\in V(\mathcal T)}\bigr)
$ 
of $G$ with respect to $\Gamma_\infty$.

We first establish a uniform bound on the orders
of the edge stabilizers of $\mathcal T$.
By (i), there exists an edge
$f_0\in E(\mathcal T)$ distinguishing two ends
of $G$. Since $G$ is connected and every path
from $U_{f_0}\setminus C_{f_0}$ to
$V_{f_0}\setminus C_{f_0}$ intersects $C_{f_0}$,
we have $C_{f_0}\ne\varnothing$.
Combining this with (ii), we may thus set
\[
 M=|C_{f_0}|\in[1,\infty).
\]
Moreover, for every $f\in E(\mathcal T)$, by (iii), there
exists $g\in\Gamma_\infty$ such that $f=gf_0$.
It follows from \eqref{eq:invariant-adhesion} that
$
 C_f=gC_{f_0}
 \  \text{and hence}\ 
 |C_f|=M.
$

Now fix $f\in E(\mathcal T)$ and $x\in C_f$.
For every $g\in\operatorname{Stab}_{\Gamma_\infty}(f)$,
we have
$
 gC_f=C_{gf}=C_f.
$ 
This holds even if $g$ interchanges the two endpoints
of $f$. Since $\Gamma_\infty$ acts freely on
$V(G)$ by left multiplication, the map
\[
 \operatorname{Stab}_{\Gamma_\infty}(f)
 \longrightarrow C_f,\qquad g\longmapsto gx,
\]
is injective. Consequently,
\begin{equation}\label{eq:uniform-edge-stabilizer}
 |\operatorname{Stab}_{\Gamma_\infty}(f)|
 \leq M
 \qquad\text{for every }f\in E(\mathcal T).
\end{equation}

We next use \eqref{eq:uniform-edge-stabilizer}
and the growth of the edge groups of $X_n$ to
show that $\Gamma_\infty$ fixes a vertex of
$\mathcal T$.
To this end, choose $n\geq0$ sufficiently large that
$
 2^n>M.
$ 
By Lemma~\ref{lem:limit}(3),
we may identify the vertex and edge groups of
$X_n$ with their images under $\pi_{n,\infty}$.
In particular, for every $e=\{v,w\}\in E(X_n)$,
\begin{equation}\label{eq:large-intersection}
 E_e\leq A_v\cap A_w,
 \qquad |E_e|=2^n>M.
\end{equation}
Since $X_n$ is a connected path with at least one
edge by~(\ref{ih:1}), every vertex of $X_n$ is
incident to an edge. Hence
\[
 |A_v|\geq2^n>M
 \qquad\text{for every }v\in V(X_n).
\]

Fix $v\in V(X_n)$ and $t\in V(\mathcal T)$.
Since $A_v$ is finite, the orbit
$
 A_vt:=\{gt:g\in A_v\}
$ 
is finite. Let $\mathcal T_v$ be the smallest
subtree of $\mathcal T$ containing $A_vt$.
Then $\mathcal T_v$ is finite and $A_v$-invariant.

Starting from $\mathcal T_v$, successively remove
all leaves at each step until a single vertex or
a single edge remains. Since tree automorphisms
preserve leaves, the remaining subtree is
$A_v$-invariant throughout this procedure.
If the final subtree consisted of a single edge
$f$, then
$ 
 A_v\leq\operatorname{Stab}_{\Gamma_\infty}(f),
$ 
which, by \eqref{eq:uniform-edge-stabilizer}, would
imply that
\[
 M<|A_v|
 \leq|\operatorname{Stab}_{\Gamma_\infty}(f)|
 \leq M,
\]
leading to a contradiction. Thus $A_v$ fixes a vertex
$u_v\in V(\mathcal T)$.

We claim that $u_v=u_w$ for every
$e=\{v,w\}\in E(X_n)$. Indeed, by
\eqref{eq:large-intersection},
\[
 E_e
 \leq A_v\cap A_w
 \leq\operatorname{Stab}_{\Gamma_\infty}(u_v)
 \cap\operatorname{Stab}_{\Gamma_\infty}(u_w).
\]
Thus every element of $E_e$ fixes both $u_v$
and $u_w$, and hence fixes pointwise the unique
path in $\mathcal T$ joining them. 
If $u_v\ne u_w$, then, for any edge $f$ on this
path, we have
$
 E_e\leq\operatorname{Stab}_{\Gamma_\infty}(f).
$
Combining this with \eqref{eq:uniform-edge-stabilizer}
and \eqref{eq:large-intersection}, we obtain
\[
 2^n=|E_e|
 \leq|\operatorname{Stab}_{\Gamma_\infty}(f)|
 \leq M<2^n,
\]
leading to a contradiction. Hence $u_v=u_w$.
Since $X_n$ is connected, there exists
$u\in V(\mathcal T)$ such that
\[
 A_v\leq\operatorname{Stab}_{\Gamma_\infty}(u)
 \qquad\text{for every }v\in V(X_n).
\]

Recall that $\Gamma_n$ is generated by the vertex
groups of $X_n$ and that $\pi_{n,\infty}$ is
surjective. Under the above identification,
\[
 \Gamma_\infty
 =\langle A_v:v\in V(X_n)\rangle
 \leq\operatorname{Stab}_{\Gamma_\infty}(u).
\]
Consequently,
\begin{equation}\label{eq:common-fixed-vertex}
 gu=u
 \qquad\text{for every }g\in\Gamma_\infty.
\end{equation}

It remains to show that \eqref{eq:common-fixed-vertex}
contradicts the choice of $f_0$.
By \eqref{eq:invariant-bags} and
\eqref{eq:common-fixed-vertex}, we can see that 
\[
 gD_u=D_{gu}=D_u
 \qquad\text{for every }g\in\Gamma_\infty.
\]
Moreover, since
$C_f\subseteq D_u$ and $|C_f|=M\geq1$
for every edge $f$ incident to $u$, $D_u\ne\varnothing$.
Therefore, the transitivity of the action of $\Gamma_\infty$
on $V(G)$ implies that
$
 D_u=V(G).
$  
Without loss of generality, suppose that $u$ belongs
to the component $\mathcal T_1$ of $\mathcal T-f_0$
corresponding to $U_{f_0}$. Then
\[
 V(G)=D_u\subseteq U_{f_0}\subseteq V(G),
\]
and hence $U_{f_0}=V(G)$. Then it follows from
\eqref{eq:adhesion-separation} that
$
 V_{f_0}
 =U_{f_0}\cap V_{f_0}
 =C_{f_0}.
$ 
This contradicts \eqref{eq:distinguish-ends}, since
$f_0$ distinguishes two ends of $G$.
Thus $G$ has one end.
\end{proof}


\section{Finite separators in successive quotients}\label{sec:separate}

Recall from Propositions~\ref{prop:many-ends-before-limit}
and~\ref{prop:oneend} that, for any admissible choice
of the parameters $(N_n)_{n\geq0}$, each $\Gamma_n$
has infinitely many ends, whereas $\Gamma_\infty$
is one-ended and nonamenable. In particular, by
Lemma~\ref{prop:many}, we have 
\[
 p_u(\operatorname{Cay}(\Gamma_n,S))
 =p_u^{\mathrm s}(\operatorname{Cay}(\Gamma_n,S))
 =1, 
 \quad\text{for }n\geq0.
\]
Our aim in this section is to choose the parameters
$(N_n)_{n\geq0}$ so that the same equalities hold
for $\Gamma_\infty$.

Throughout this section, for $\Gamma=\Gamma_n$ or $\Gamma_\infty$, write
$\Pp_p^\Gamma$ for the law of Bernoulli site
percolation on $\operatorname{Cay}(\Gamma,S)$ and
set
\[
 \tau_p^\Gamma(x,y)
 =\Pp_p^\Gamma(x\leftrightarrow y),
 \qquad x,y\in\Gamma,\quad x\ne y.
\]
From Corollary~\ref{cor:generating-set}, we can see that it suffices
to show that \eqref{eq:main-two-point}. 

Note that Lemma~\ref{lem:limit}(2) implies that the Cayley graphs $\operatorname{Cay}(\Gamma_n,S)$
converge locally to
$\operatorname{Cay}(\Gamma_\infty,S)$ as
$n\to\infty$. 
However, notice that the event that two sites
are connected may depend on the states of sites
arbitrarily far from them. 
Indeed, as illustrated
in Example~\ref{ex:first-detour}, a path in a
quotient may bypass the image of a separating set
in the original Cayley graph.

To overcome this difficulty, we first obtain an
upper bound on the two-point function in terms
of finite sets of closed sites in
Section~\ref{subsec:exterior}. In
Section~\ref{subsec:transfer}, we use the geometric
properties established in Section~\ref{subsec:geometry}
to show that, by choosing $N_n$ sufficiently large,
this upper bound can be transferred from $\Gamma_n$
to $\Gamma_{n+1}$ with an arbitrarily small error.
We then choose the parameters recursively in
Section~\ref{subsec:choice} to obtain
\eqref{eq:main-two-point}.

\subsection{Connection probabilities with an open exterior}
\label{subsec:exterior}

To obtain an upper bound on $\tau_p^\Gamma(x,y)$,
we consider the probability that a finite set of
closed sites prevents $x$ from being connected to $y$.
For this purpose, we introduce the following
modification of Bernoulli site percolation.

Fix distinct sites $x,y\in\Gamma$ and a finite set
$F\subseteq\Gamma$ containing $x$ and $y$.
Let $(\xi_z)_{z\in\Gamma}$ be a family of independent
Bernoulli random variables with parameter $p$.
Define
\begin{equation}\label{def-xi}
 \xi_z^F=
 \begin{cases}
  \xi_z,& z\in F,\\
  1,& z\notin F.
 \end{cases}
\end{equation}
Thus all sites outside $F$ are declared open.
We denote by
\[
 \tau_{p,F}^\Gamma(x,y)
 =\Pp_p^\Gamma
 \bigl(x\overset{\xi^F}{\longleftrightarrow}y\bigr)
\]
the probability that $x$ and $y$ are connected
by an open path in the configuration $\xi^F$.
For any two finite sets $F_1,F_2\subseteq\Gamma$
such that $\{x,y\}\subseteq F_1\subseteq F_2$, we have from \eqref{def-xi} that 
\[
 \xi_z\leq\xi_z^{F_2}\leq\xi_z^{F_1}
 \qquad\text{for every }z\in\Gamma.
\]
Combining this with the fact that  connectivity is an increasing event, it follows
that
\[
 \tau_p^\Gamma(x,y)
 \leq\tau_{p,F_2}^\Gamma(x,y)
 \leq\tau_{p,F_1}^\Gamma(x,y).
\]
Therefore, we can define
\begin{equation}\label{eq:exterior}
 \widehat\tau_p^\Gamma(x,y)
 =\inf_{\{x,y\}\subseteq F\subseteq\Gamma:\, 
                    |F|<\infty}
    \tau_{p,F}^\Gamma(x,y)
 \geq\tau_p^\Gamma(x,y).
\end{equation}

To see the connection between \eqref{eq:exterior}
and finite separating sets, we observe that $x$ and $y$
are disconnected in $\xi^F$ if and only if every
path from $x$ to $y$ meets the set
$\{z\in F:\xi_z=0\}.$ 
Here and below, a separating set is allowed to
contain $x$ or $y$. 
Let $(F_k)_{k\geq1}$ be any increasing sequence
of finite subsets of $\Gamma$ such that
$\{x,y\}\subseteq F_1$ and
$\bigcup_{k\geq1}F_k=\Gamma$.
By monotonicity,
\[
 \widehat\tau_p^\Gamma(x,y)
 =\lim_{k\to\infty}\tau_{p,F_k}^\Gamma(x,y).
\]
Consequently,
\begin{equation}\label{eq:finite-closed-separator}
 1-\widehat\tau_p^\Gamma(x,y)
 =\Pp_p^\Gamma\left(
 \text{$\exists$ a finite set of closed sites meeting every path from $x$ to $y$}
 \right).
\end{equation}

We will use the auxiliary connection probability
$\widehat\tau_p^\Gamma$ only for the approximating
groups $\Gamma_n$, $n\geq0$. In particular, we will
not need to establish the existence of finite
closed separating sets in the limiting Cayley graph. 
Recall that, by Lemma~\ref{lem:bag-separator},
each edge of $T_n$ gives rise to a separating set
of $2^n$ sites in $\operatorname{Cay}(\Gamma_n,S)$.
As in the proof of Lemma~\ref{prop:many}, we use
a collection of pairwise disjoint separating sets
to obtain the following estimate.

\begin{lemma}\label{lem:initial-separation}
For every $n\geq0$ and $m\geq1$, there exists
$y_m\in\Gamma_n\setminus\{\id\}$ such that
\begin{equation*}
 \widehat\tau_p^{\Gamma_n}(\id,y_m)
 \leq\bigl[1-(1-p)^{2^n}\bigr]^m
 \qquad\text{for every }p\in[0,1).
\end{equation*}
In particular, for every $n\geq0$ and $p\in[0,1)$,
\begin{equation*}
 \inf_{y\in\Gamma_n\setminus\{\id\}}
 \widehat\tau_p^{\Gamma_n}(\id,y)=0.
\end{equation*}
\end{lemma}

\begin{proof}
Fix $n\geq0$ and write $X=X_n$ and $T=T_n$.
Recall from the proof of
Proposition~\ref{prop:many-ends-before-limit}
that $T$ is an infinite locally finite tree.
Choose a ray in $T$ starting at a vertex $t_0$
such that $\id\in B_{t_0}$.
Since $X$ is finite, there exists an edge
$e\in E(X)$ such that infinitely many edges of
the ray are of type $e$. We then enumerate these edges
in the order in which they occur along the ray
as $f_1,f_2,\ldots$. 
By \eqref{eq:bass-serre-tree} and
\eqref{eq:separator-coset}, the separating sets
$C_{f_1},C_{f_2},\ldots$ are distinct left cosets
of the same subgroup $E_e$ of $\Gamma_n$.
Hence, by~(\ref{ih:1}), we see that 
\begin{equation}\label{eq:disjoint-separators}
 C_{f_i}\cap C_{f_j}=\varnothing
 \quad\text{for }i\ne j,
 \qquad
 |C_{f_i}|=|E_e|=2^n 
 \quad\text{for } i\geq1.
\end{equation}

Fix $m\geq1$. Since, by
Lemma~\ref{lem:bag-properties}(1),
\[
 \{t\in V(T):\id\in B_t\}
 =\{A_v:v\in V(X)\}
\]
is finite, we may choose a vertex $t_m$ on the
ray beyond $f_m$ such that $\id\notin B_{t_m}$.
We also choose any $y_m\in B_{t_m}$. 
For each $1\leq i\leq m$, the vertices $t_0$
and $t_m$ lie in distinct components of $T-f_i$.
Since $\id\in B_{t_0}$ and $y_m\in B_{t_m}$,
it follows from Lemma~\ref{lem:bag-separator}
that every path from $\id$ to $y_m$ in
$\operatorname{Cay}(\Gamma_n,S)$ intersects
$C_{f_i}$. This is immediate if either endpoint belongs to $C_{f_i}$.

Let 
\[
 F_m=\{\id,y_m\}\cup\bigcup_{i=1}^m C_{f_i}.
\]
If $\id$ and $y_m$ are connected by an open path
in the configuration $\xi^{F_m}$, then each of
the sets $C_{f_1},\ldots,C_{f_m}$ contains at
least one open site. Thus we have 
\[
 \left\{\id\overset{\xi^{F_m}}{\longleftrightarrow}y_m\right\}
 \subseteq
 \bigcap_{i=1}^m
 \bigcup_{z\in C_{f_i}}\{\xi_z=1\}.
\]
Combining this with \eqref{eq:exterior}, \eqref{eq:disjoint-separators}
and independence, we obtain
\begin{align*}
 \widehat\tau_p^{\Gamma_n}(\id,y_m)
 &\leq\tau_{p,F_m}^{\Gamma_n}(\id,y_m)
 \leq\prod_{i=1}^m
       \Pp_p^{\Gamma_n}
       \left(\bigcup_{z\in C_{f_i}}\{\xi_z=1\}\right)\\
 &=\prod_{i=1}^m
       \bigl[1-(1-p)^{|C_{f_i}|}\bigr]
 =\bigl[1-(1-p)^{2^n}\bigr]^m.
\end{align*}
This proves the first inequality in the lemma.

Finally, for fixed $n\geq0$ and $p\in[0,1)$,
\[
 0\leq
 \inf_{y\in\Gamma_n\setminus\{\id\}}
 \widehat\tau_p^{\Gamma_n}(\id,y)
 \leq\bigl[1-(1-p)^{2^n}\bigr]^m
 \longrightarrow0
 \qquad\text{as }m\to\infty.
\]
This completes the proof. 
\end{proof}

Lemma~\ref{lem:initial-separation} allows us to
choose, for each $n\geq0$ and $p<1$, a site
$y\in\Gamma_n\setminus\{\id\}$ such that
$\widehat\tau_p^{\Gamma_n}(\id,y)$ is arbitrarily
small. The next question is whether this estimate
can be preserved, up to an arbitrarily small error,
under the quotient map
$\pi_n:\Gamma_n\to\Gamma_{n+1}$.

\subsection{Passing to a quotient}\label{subsec:transfer}

Fix $n\geq0$ and write
$\Gamma=\Gamma_n$, $X=X_n$ and $T=T_n$.
For each admissible $N$, let
$
 \pi_N:\Gamma\longrightarrow\Gamma^+(N)
$ 
be the quotient map constructed in
Section~\ref{subsec:induction} with parameter $N$.
Throughout this subsection, all limits as
$N\to\infty$ are taken over the admissible values
of $N$.

The main result of this subsection is the following
comparison of the connection probabilities defined
in \eqref{eq:exterior}.

\begin{lemma}\label{lem:transfer}
For every $y\in\Gamma\setminus\{\id\}$ and
$p\in[0,1)$, we have $\pi_N(y)\ne\id$ for all
sufficiently large admissible $N$. Moreover,
\begin{equation*}
 \limsup_{N\to\infty}
 \widehat\tau_p^{\Gamma^+(N)}(\id,\pi_N(y))
 \leq\widehat\tau_p^\Gamma(\id,y).
\end{equation*}
\end{lemma}

Fix $y\in\Gamma\setminus\{\id\}$ and $p\in[0,1)$.
To prove Lemma \ref{lem:transfer}, it suffices, by
\eqref{eq:exterior}, to show that for every finite
set $F\subseteq\Gamma$ containing $\id$ and $y$,
\begin{equation}\label{eq:transfer-fixed-F}
 \limsup_{N\to\infty}
 \widehat\tau_p^{\Gamma^+(N)}(\id,\pi_N(y))
 \leq\tau_{p,F}^\Gamma(\id,y).
\end{equation}
We henceforth fix such a set $F$.

For each sufficiently large admissible $N$, we
will construct a finite set
$F^+\subseteq\Gamma^+(N)$ containing $\id$ and
$\pi_N(y)$, together with a coupling of the two
configurations with open exteriors, such that
\begin{equation}\label{eq:transfer-error}
 \tau_{p,F^+}^{\Gamma^+(N)}(\id,\pi_N(y))
 \leq\tau_{p,F}^\Gamma(\id,y)+\delta_N,
\end{equation}
where $\delta_N\to0$ as $N\to\infty$.
Since
\[
 \widehat\tau_p^{\Gamma^+(N)}(\id,\pi_N(y))
 \leq\tau_{p,F^+}^{\Gamma^+(N)}(\id,\pi_N(y)),
\]
this will yield \eqref{eq:transfer-fixed-F}.
The main difficulty in establishing
\eqref{eq:transfer-error} is that an open path
in the quotient may bypass the image of a
separating set in the original Cayley graph.
We will show that the probability of such a
detour obstructing the path comparison tends
to zero as $N\to\infty$.

To explain the main idea, recall from
Section~\ref{subsec:geometry} the auxiliary graph
$Y$ and the map $\Phi:T\to Y$. We use $\pi_N$ to
compare sites in the two Cayley graphs and $\Phi$
to compare the corresponding bags. We work with
the expanded path of groups $X^+$ before the
collapses, since these leave the quotient group
and its Cayley graph unchanged. For simplicity,
we suppress the dependence on $N$ and write
$\Gamma^+$ and $\pi$ for $\Gamma^+(N)$ and
$\pi_N$, respectively.

The proof consists of three main steps.
First, we choose a finite subtree $K$ of $T$ and
show that, with probability tending to one as
$N\to\infty$, every polygon meeting $K^+:=\Phi(K)$
contains an edge outside $K^+$ whose label consists
entirely of closed sites
(see Lemma~\ref{lem:closed-labels}).

Second, after deleting one such edge from each
of these polygons, we record an open path in the
quotient as a walk of bags and show that every
excursion outside $K^+$ returns along the same
edge by which it left $K^+$
(see Lemmas~\ref{lem:return-edge}
and~\ref{lem:record-walk}).

Finally, by lifting the portions of the walk
inside $K^+$ and replacing the excursions by paths
avoiding $F$, we obtain an open path in the
original Cayley graph
(see Lemma~\ref{lem:lift-walk}).

\smallskip
\noindent\textbf{A finite subtree and its image.}
Recall that all sites outside $F$ are declared
open in the original Cayley graph. To replace
excursions outside $K^+$ by open paths in
$\operatorname{Cay}(\Gamma,S)$, we will choose
a finite subtree $K$ of $T$ such that any two
sites in a bag indexed by a vertex outside $K$
can be joined by a geodesic avoiding $F$.

Write $d$ for the graph distance in
$\operatorname{Cay}(\Gamma,S)$ and denote 
\[
 d_*=\max_{v\in V(X)}\operatorname{diam}_d(A_v).
\]
Since $X$ and all its vertex groups are finite,
we have $d_*<\infty$. Moreover, by the
left-invariance of $d$, for every
$t=gA_v\in V(T)$,
\[
 \operatorname{diam}_d(B_t)
 =\operatorname{diam}_d(gA_v)
 =\operatorname{diam}_d(A_v)
 \leq d_*.
\]

Consider the $d_*$-neighborhood of $F$ given by
\[
 N_{d_*}(F):=\{x\in\Gamma:d(x,F)\leq d_*\}.
\]
By local finiteness, we can see that $N_{d_*}(F)$ is finite.
Furthermore, by Lemma~\ref{lem:bag-properties}(1),
for each $x\in\Gamma$,
\[
 \{t\in V(T):x\in B_t\}
 =\{xA_v:v\in V(X)\}.
\]
It follows that
\[
 \{t\in V(T):B_t\cap N_{d_*}(F)\ne\varnothing\}
 =
 \bigcup_{x\in N_{d_*}(F)}
 \{xA_v:v\in V(X)\}
\]
is finite. 
Let $K$ be the smallest subtree of $T$ containing
all these vertices. Since $K$ is the union of
the paths in $T$ joining pairs of these vertices,
it is finite.

By construction, for every $t\in V(T)\setminus V(K)$,
$ 
 B_t\cap N_{d_*}(F)=\varnothing.
$ 
Consequently, for any $x,x'\in B_t$,
\begin{equation}\label{eq:outside-bag-distance}
 d(x,x')\leq d_*<d(x,F).
\end{equation}
In particular, every geodesic from $x$ to $x'$
in $\operatorname{Cay}(\Gamma,S)$ avoids $F$.
Indeed, if $z$ is a site on such a geodesic, then
$
 d(x,z)\leq d(x,x')<d(x,F),
$ 
and hence $z\notin F$.
Note that the geodesic need not be contained
in $B_t$.

We next choose $N$ sufficiently large so that
both $K$ and the subgraph of
$\operatorname{Cay}(\Gamma,S)$ induced by its
bags are preserved under the corresponding maps
$\Phi$ and $\pi$.
Let 
\[
 F_K=\bigcup_{t\in V(K)}B_t,
 \qquad
 F_KS=\{xs:x\in F_K,\ s\in S\}.
\]
By construction, we have 
$
 F\subseteq N_{d_*}(F)\subseteq F_K.
$ 
Moreover, $F_K\cup F_KS$ is finite, since $K$,
$S$ and all the bags are finite.
From this and  
Lemma~\ref{lem:local}(3), we may
assume that $N$ is sufficiently large so that
\begin{equation}\label{eq:local-injectivity}
 2N>|E(K)|
 \quad\text{and}\quad
 \pi|_{F_K\cup F_KS}\text{ is injective}.
\end{equation}
Since
$
 \operatorname{diam}_T(K)\leq |E(K)|<2N,
$ 
Lemma~\ref{lem:local}(2) implies
that $\Phi$ is injective on $K$.
Furthermore, since $\id,y\in F\subseteq F_K$
and $y\ne\id$, we have $\pi(y)\ne\id$.

We claim that $\pi$ preserves adjacency between
sites in $F_K$ in both directions. Indeed, for
any $x,x'\in F_K$ and $s\in S$, we have
$xs\in F_KS$. Hence, by
\eqref{eq:local-injectivity},
\[
 \pi(x')=\pi(x)s
 \quad\Longleftrightarrow\quad
 \pi(x')=\pi(xs)
 \quad\Longleftrightarrow\quad
 x'=xs.
\]
Consequently, for all $x,x'\in F_K$,
\begin{equation}\label{eq:adjacency-FK}
 \{x,x'\}\in E(\operatorname{Cay}(\Gamma,S))
 \quad\Longleftrightarrow\quad
 \{\pi(x),\pi(x')\}
 \in E(\operatorname{Cay}(\Gamma^+,S)).
\end{equation}

Let $K^+=\Phi(K)$ be the image subgraph of $K$
in $Y$, that is,
\[
 V(K^+):=\{\Phi(t):t\in V(K)\},
 \qquad
 E(K^+):=\{\Phi(f):f\in E(K)\}.
\]
Since $\Phi$ is injective on $K$, it induces
an isomorphism from $K$ onto $K^+$. In particular,
$K^+$ is a tree and
\[
 |E(K^+)|=|E(K)|<2N.
\]
To control excursions outside $K^+$, we consider
the collection of polygons in $Y$ meeting $K^+$,
given by
\[
 \mathcal Z:=
 \{Z:Z\text{ is a polygon in }Y,\ 
 V(Z)\cap V(K^+)\ne\varnothing\}.
\]
We first show that $|\mathcal Z|$ is bounded
uniformly in $N$.
Indeed, since every edge of $Y$ belongs to exactly one
polygon by
Remark~\ref{rem:edge-subgraph}(\ref{rem:unique-subgraph}),
each polygon in $\mathcal Z$ contributes at least
two to the sum of the degrees of the vertices
in $K^+$. Hence, by
Lemma~\ref{lem:local}(1), we obtain 
\begin{equation}\label{eq:polygon-count}
 |\mathcal Z|
 \leq\frac12\sum_{u\in V(K^+)}\deg_Y(u)
 =\frac12\sum_{t\in V(K)}\deg_Y(\Phi(t))
 =\frac12\sum_{t\in V(K)}\deg_T(t)
 =:M_K<\infty.
\end{equation}
In particular, $M_K$ is independent of $N$.
Furthermore, since each polygon has $2N$ edges,
for every $Z\in\mathcal Z$,
\begin{equation}\label{eq:available-edges}
 |E(Z)\setminus E(K^+)|
 \geq 2N-|E(K^+)|
 =2N-|E(K)|.
\end{equation}
Thus, while the number of polygons meeting $K^+$
is uniformly bounded in $N$, the number of edges
in each such polygon lying outside $E(K^+)$
tends to infinity as $N\to\infty$.

\smallskip
\noindent\textbf{Coupling the configurations.}
We now construct a coupling of the two site
percolation configurations with open exteriors.
In the quotient, we will sample the states of
all sites in $\pi(F_K)$ as well as those in
the edge labels of every polygon meeting $K^+$.
To this end, set
\begin{equation}\label{eq:F-plus}
 F^+=\pi(F_K)\cup
 \bigcup_{Z\in\mathcal Z}
 \bigcup_{f^+\in E(Z)}L(f^+).
\end{equation}
Since $F_K$ and $\mathcal Z$ are finite and each
polygon has $2N$ edge labels of size $2^n$,
we have
\[
 \{\id,\pi(y)\}\subseteq\pi(F)
 \subseteq\pi(F_K)\subseteq F^+
 \quad\text{and}\quad |F^+|<\infty.
\]

Let $(\omega_z)_{z\in F^+}$ be a family of
independent Bernoulli random variables with
parameter $p$. Define the configuration
$\xi^+=(\xi_z^+)_{z\in\Gamma^+}$ on
$\operatorname{Cay}(\Gamma^+,S)$ by
\[
 \xi_z^+=
 \begin{cases}
  \omega_z,&z\in F^+,\\
  1,&z\notin F^+.
 \end{cases}
\]
Using $\xi^+$, define the configuration
$\xi=(\xi_x)_{x\in\Gamma}$ on
$\operatorname{Cay}(\Gamma,S)$ by
\[
 \xi_x=
 \begin{cases}
  \xi_{\pi(x)}^+,&x\in F,\\
  1,&x\notin F.
 \end{cases}
\]
Since $\pi$ is injective on $F$ by
\eqref{eq:local-injectivity} and $\pi(F)\subseteq F^+$,
the random variables $(\xi_x)_{x\in F}$ are
independent Bernoulli random variables with
parameter $p$. Thus, $\xi$ and $\xi^+$ have the
required marginal distributions. We denote
the joint law of $(\xi,\xi^+)$ by $\Pp$.
In particular, we can see that 
\begin{equation}\label{eq:coupling-marginals}
 \begin{aligned}
 \Pp\left(\id\overset{\xi}{\longleftrightarrow}y\right)
 =\tau_{p,F}^\Gamma(\id,y),\quad 
 \Pp\left(\id\overset{\xi^+}{\longleftrightarrow}\pi(y)\right)
 =\tau_{p,F^+}^{\Gamma^+}(\id,\pi(y)).
 \end{aligned}
\end{equation}
Moreover, by construction, we have 
\begin{equation}\label{eq:coupling-domination}
 \xi_x\geq\xi_{\pi(x)}^+
 \qquad\text{for every }x\in\Gamma.
\end{equation}

The next step is to prevent an open path in the
quotient from using a polygon to bypass $K^+$.
For this purpose, we seek, in each polygon
$Z\in\mathcal Z$, an edge outside $E(K^+)$
whose label consists entirely of closed sites. 
For each $Z\in\mathcal Z$, define
\[
 \mathcal A_Z=
 \bigcup_{f^+\in E(Z)\setminus E(K^+)}
 \bigcap_{z\in L(f^+)}\{\xi_z^+=0\}
\]
and set
\begin{equation}\label{eq:closed-label-event}
 \mathcal A=\bigcap_{Z\in\mathcal Z}\mathcal A_Z.
\end{equation}
The following lemma shows that $\mathcal A$
occurs with probability tending to one as
$N\to\infty$.

\begin{lemma}[Closed labels on polygons meeting $K^+$]
\label{lem:closed-labels}
Let $M_K$ be as in \eqref{eq:polygon-count}.
Then
\begin{equation}\label{eq:detour-error}
 \Pp(\mathcal A^c)
 \leq M_K\left[1-(1-p)^{2^n}\right]^{2N-|E(K)|}.
\end{equation}
In particular, for fixed $n\geq0$, $p\in[0,1)$
and $F$,
$
 \lim_{N\to\infty}\Pp(\mathcal A)=1.
$ 
\end{lemma}

\begin{proof}
Fix $Z\in\mathcal Z$. By
Lemma~\ref{lem:polygons}(1),
the edge labels of $Z$ are pairwise disjoint
and satisfy
$
 |L(f^+)|=2^n
 \ \text{for every }f^+\in E(Z).
$
Combining this with the fact that  $L(f^+)\subseteq F^+$ by \eqref{eq:F-plus},
we have
\[
 \Pp\left(
 \bigcap_{z\in L(f^+)}\{\xi_z^+=0\}
 \right)=(1-p)^{2^n}.
\]
Moreover, these events are independent as
$f^+$ ranges over $E(Z)$.
Consequently, by \eqref{eq:available-edges},
\begin{align*}
 \Pp(\mathcal A_Z^c)
 &=
 \prod_{f^+\in E(Z)\setminus E(K^+)}
 \Pp\left(
 \bigcup_{z\in L(f^+)}\{\xi_z^+=1\}
 \right)\\
 &=
 \bigl[1-(1-p)^{2^n}\bigr]^{
       |E(Z)\setminus E(K^+)|}
 \leq
 \bigl[1-(1-p)^{2^n}\bigr]^{2N-|E(K)|}.
\end{align*}
Taking a union bound over $Z\in\mathcal Z$
and using \eqref{eq:polygon-count}, we obtain
\begin{align*}
 \Pp(\mathcal A^c)
 &=\Pp\left(
    \bigcup_{Z\in\mathcal Z}\mathcal A_Z^c
    \right)\\
 \leq\sum_{Z\in\mathcal Z}\Pp(\mathcal A_Z^c)
 \leq M_K
       \bigl[1-(1-p)^{2^n}\bigr]^{2N-|E(K)|},
\end{align*}
which proves \eqref{eq:detour-error}.
Note that no independence between distinct
polygons is required.

Finally, since $n$, $K$ and $M_K$ are independent
of $N$ and
$
 0\leq1-(1-p)^{2^n}<1,
$ 
the right-hand side of \eqref{eq:detour-error}
tends to zero as $N\to\infty$.
\end{proof}

In view of Lemma~\ref{lem:closed-labels}, it remains
to show that, on $\mathcal A$, an open connection
in the quotient gives rise to an open connection
in the original Cayley graph. More precisely,
we will prove that
\begin{equation}\label{eq:path-comparison-goal}
 \mathcal A\cap
 \left\{\id\overset{\xi^+}{\longleftrightarrow}\pi(y)\right\}
 \subseteq
 \left\{\id\overset{\xi}{\longleftrightarrow}y\right\}.
\end{equation}

\smallskip
\noindent\textbf{Excursions outside $K^+$.}
To prove \eqref{eq:path-comparison-goal}, we first
examine how a walk in the auxiliary graph $Y$
can leave and return to $K^+$ after deleting
one edge from each polygon in $\mathcal Z$. 
Suppose that $\mathcal A$ occurs. By
\eqref{eq:closed-label-event}, for each
$Z\in\mathcal Z$, we may choose an edge
$
 f_Z^+\in E(Z)\setminus E(K^+)
$ 
such that
\[
 \xi_z^+=0
 \qquad\text{for every }z\in L(f_Z^+).
\]
Let $Y'$ be the graph obtained from $Y$ by
deleting all the chosen edges, that is,
\begin{equation}\label{eq:deleted-graph}
 V(Y')=V(Y),
 \qquad
 E(Y')=E(Y)\setminus
 \{f_Z^+:Z\in\mathcal Z\}.
\end{equation}
Since none of the deleted edges belongs to $K^+$,
we have $K^+\subseteq Y'$.

Note that these deletions affect only the auxiliary
graph $Y$. Both the Cayley graph
$\operatorname{Cay}(\Gamma^+,S)$ and the
configuration $\xi^+$ remain unchanged.
Moreover, for every $f^+\in E(Y)$,
\begin{equation}\label{eq:open-label-retained}
 \xi_x^+=1\text{ for some }x\in L(f^+)
 \quad\Longrightarrow\quad
 f^+\in E(Y').
\end{equation}

Recall that a \emph{walk} of length $\ell$ in a
graph is a sequence
$
 u_0,f_1,u_1,f_2,\ldots,f_\ell,u_\ell,
$ 
where $f_i$ joins $u_{i-1}$ and $u_i$ for every
$1\leq i\leq\ell$. 
A walk may visit a vertex or
traverse an edge more than once. 
When the vertices of a walk are pairwise distinct, we call it a \emph{path}.
Moreover, let
$
 W=(u_0,f_1,u_1,\ldots,f_\ell,u_\ell)
$ 
be a walk in $Y'$ with both endpoints in $K^+$.
We call a segment
$
 u_i,f_{i+1},u_{i+1},\ldots,f_j,u_j
$ 
of $W$ an \emph{excursion outside $K^+$} if
$j\geq i+2$ and
\[
 u_i,u_j\in V(K^+),
 \qquad
 u_k\notin V(K^+)
 \quad\text{for all }i<k<j.
\]

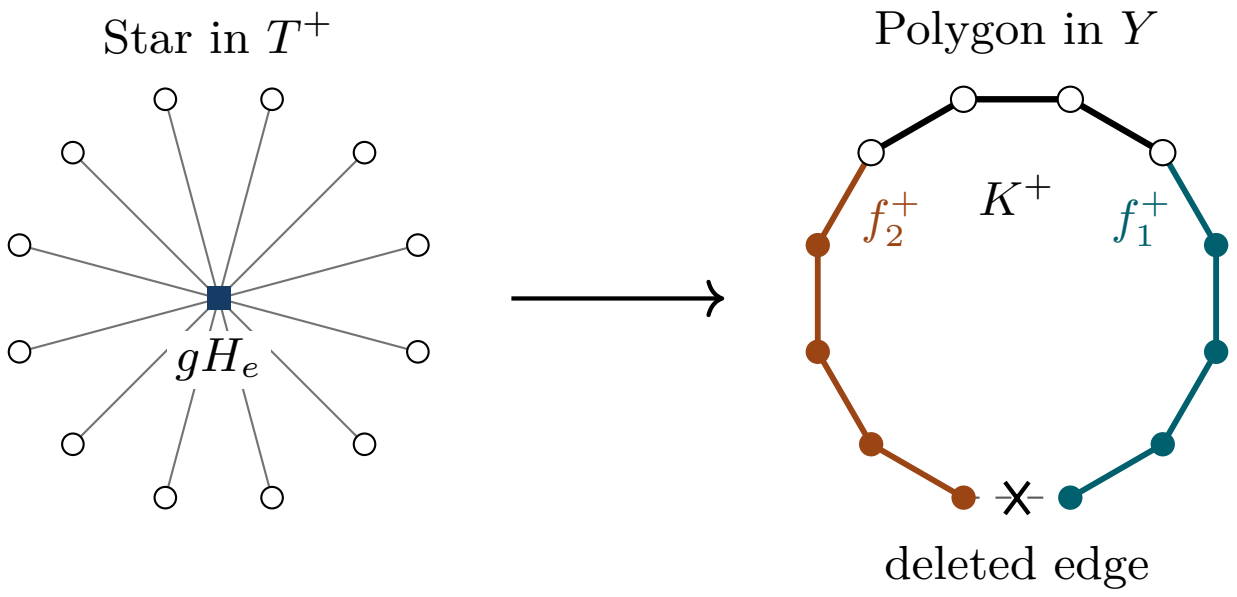
\begin{figure}[htbp]

\centering
\begin{tikzpicture}[scale=.88,font=\footnotesize]
\definecolor{darkteal}{RGB}{0,96,109}
\definecolor{umber}{RGB}{155,69,21}
\begin{scope}[xshift=-3cm]
 \foreach \j in {0,...,11}{
  \coordinate (a\j) at ({15+30*\j}:1.55);
  \draw[black!55] (0,0) -- (a\j);
  \filldraw[fill=white] (a\j) circle (2.3pt);
 }
 \fill[linkink] (-.09,-.09) rectangle (.09,.09);
 \node[fill=white,inner sep=1.5pt] at (0,-.46) {$gH_e$};
 \node at (0,2) {Star in $T^+$};
\end{scope}
\draw[->,thick] (-.8,0) -- (.8,0);
\begin{scope}[xshift=3cm]
 \foreach \j in {0,...,11}{
   \coordinate (b\j) at ({15+30*\j}:1.55);
 }
 \draw[line width=1.1pt,darkteal] (b1)--(b0)--(b11)--(b10)--(b9);
 \draw[line width=1.1pt,umber] (b4)--(b5)--(b6)--(b7)--(b8);
 \draw[black,very thick] (b1)--(b2)--(b3)--(b4);
 \draw[dashed,black!65] (b8)--(b9);
 \draw[thick] (-.09,-1.62)--(.09,-1.38) (-.09,-1.38)--(.09,-1.62);
 \foreach \j in {0,9,10,11}{\fill[darkteal] (b\j) circle (2.6pt);}
 \foreach \j in {5,6,7,8}{\fill[umber] (b\j) circle (2.6pt);}
 \foreach \j in {1,2,3,4}{\filldraw[fill=white] (b\j) circle (2.7pt);}
 \node at (0,2) {Polygon in $Y$};
 \node at (0,.78) {$K^+$};
 \node[darkteal] at (.94,.60) {$f_1^+$};
 \node[umber] at (-.94,.60) {$f_2^+$};
 \node at (0,-2.02) {deleted edge};
\end{scope}
\end{tikzpicture}
\caption{The star at $gH_e$ in $T^+$ and the
corresponding polygon $Z=Z_{gH_e}$ in $Y$
(schematic). The bold arc lies in $K^+$.
Deleting the dashed edge $f_Z^+$ prevents an
excursion leaving $K^+$ along $f_1^+$ from
first returning along $f_2^+$.}
\label{fig:extension}
\end{figure}

The purpose of the deletions in
\eqref{eq:deleted-graph} is to ensure that every
excursion outside $K^+$ returns along the same
edge by which it left $K^+$.
Figure~\ref{fig:extension} illustrates this
property for a single polygon meeting $K^+$.

Recall that an edge $f$ of a graph $H$ is called
a \emph{bridge} if its endpoints belong to distinct
connected components of $H-f$.

\begin{lemma}[Excursions outside $K^+$]
\label{lem:return-edge}
Suppose that $\mathcal A$ occurs. Then $K^+$ is
an induced subtree of $Y'$, and every edge of
$Y'$ with exactly one endpoint in $K^+$ is a
bridge. In particular, for every excursion
$
 u_i,f_{i+1},u_{i+1},\ldots,f_j,u_j
$ 
outside $K^+$, we have
\begin{equation}\label{eq:return-edge}
 f_{i+1}=f_j,\qquad
 u_i=u_j,\qquad
 u_{i+1}=u_{j-1}.
\end{equation}
\end{lemma}

\begin{proof}
We first show that no simple cycle of $Y'$ meets
$K^+$. Suppose otherwise and let $Z$ be such a
cycle. Since $Y'$ is a subgraph of $Y$, it follows
from Lemma~\ref{lem:polygons}(4)
that $Z$ is a polygon in $Y$. Moreover,
$
 V(Z)\cap V(K^+)\ne\varnothing,
$ 
so $Z\in\mathcal Z$. However, by \eqref{eq:deleted-graph}, we see that $f_Z^+\in E(Z)$ was deleted from $Y$. This leads a contradiction.
In particular, $K^+$ is an induced subtree of $Y'$.
Indeed, any edge of $Y'$ joining two vertices of
$K^+$ but not belonging to $K^+$ would form a
simple cycle with the unique path in $K^+$
between its endpoints.

Now let $f^+=\{u,v\}\in E(Y')$ with
$
 u\in V(K^+)
 \ \text{and}\ 
 v\notin V(K^+).
$
If there were a path from $u$ to $v$ in $Y'-f^+$,
then this path together with $f^+$ would form
a simple cycle of $Y'$ meeting $K^+$ at $u$.
Thus $f^+$ is a bridge of $Y'$.
Since $K^+$ is connected and $f^+\notin E(K^+)$,
all vertices of $K^+$ belong to the component
of $Y'-f^+$ containing $u$. Consequently, any
walk leaving $K^+$ by traversing $f^+$ from
$u$ to $v$ must traverse $f^+$ from $v$ to $u$
upon its first return to $K^+$.
Applying this observation to $f^+=f_{i+1}$
gives \eqref{eq:return-edge}.
\end{proof}

We next explain how to associate with an open path
in $\operatorname{Cay}(\Gamma^+,S)$ a walk in $Y'$
to which Lemma~\ref{lem:return-edge} applies.
In doing so, we also need to record the open site
at which each change of bag takes place.

\smallskip
\noindent\textbf{Recording and lifting open paths.}
By Lemma~\ref{lem:return-edge}, each excursion
outside $K^+$ returns along the same edge
$f^+$ by which it left $K^+$. However, the two
traversals of $f^+$ may take place at different
sites of $L(f^+)$. To keep track of these sites,
we record both the current site and the bag
containing it.

In the next two lemmas, we assume that
$\mathcal A$ occurs.
Recall that $V(Y')=V(Y)$ consists of the old
vertices of $T^+$. We consider pairs $(x,u)\in\Gamma^+\times V(Y')$
satisfying
\begin{equation}\label{eq:site-bag-pair}
 \xi_x^+=1
 \qquad\text{and}\qquad
 x\in B_u^+.
\end{equation}
We allow the following two types of steps between
such pairs.

\begin{enumerate}
\item[(i)] \emph{Cayley step.}
A step of the form
\[
 (x,u)\longrightarrow(x',u),
 \qquad
 \{x,x'\}\in E(\operatorname{Cay}(\Gamma^+,S)),
\]
corresponds to traversing a Cayley edge within
the bag $B_u^+$.

\item[(ii)] \emph{Change of bag.}
A step of the form
\[
 (x,u)\longrightarrow(x,u'),
 \qquad
 f^+=\{u,u'\}\in E(Y),\quad x\in L(f^+),
\]
corresponds to changing bags at the site $x$.
Since $\xi_x^+=1$, it follows from
\eqref{eq:open-label-retained} that $f^+\in E(Y')$.
\end{enumerate}
Thus a Cayley step changes only the first
coordinate, whereas a change of bag changes
only the second.

\begin{lemma}[Recording an open path in the quotient]
\label{lem:record-walk}
Suppose that $\mathcal A$ occurs. Let
$
 \mathcal P=(x_0,x_1,\ldots,x_\ell)
$ 
be an open path in $\operatorname{Cay}(\Gamma^+,S)$
with $x_0=\id$ and $x_\ell=\pi(y)$.
Then there exists a sequence of pairs
$
 q_0,q_1,\ldots,q_\beta
$ 
satisfying \eqref{eq:site-bag-pair}, with each
successive pair obtained by one of the two steps
defined above, such that the following hold.
\begin{enumerate}
\item[(i)]
After suppressing consecutive repetitions, the
first coordinates give the path $\mathcal P$.

\item[(ii)]
After suppressing consecutive repetitions, the
second coordinates give a walk in $Y'$ with
both endpoints in $K^+$.
\end{enumerate}
\end{lemma}

\begin{proof}
We first show that any two old bags containing
a common open site $x$ can be joined by a sequence
of changes of bag at $x$.
To do this, let $u,u'\in V(Y')$ be of types $v,w\in V(X)$,
respectively, and suppose that
$
 x\in B_u^+\cap B_{u'}^+,
 \  \xi_x^+=1.
$
Then $u=xA_v$ and $u'=xA_w$.
By Lemma~\ref{lem:polygons}(3),
the subgraph $Y_x$ of $Y$ is isomorphic to $X$
and contains both $u$ and $u'$. Moreover,
\[
 x\in L(f^+)
 \qquad\text{for every }f^+\in E(Y_x).
\]
Since $\xi_x^+=1$, it follows from
\eqref{eq:open-label-retained} that $Y_x\subseteq Y'$.
Thus the path in $Y_x$ from $u$ to $u'$ gives
the required sequence of changes of bag at $x$.

We now apply this observation to $\mathcal P$.
For each $1\leq i\leq\ell$, write
$
 x_i=x_{i-1}s_i,\ s_i\in S.
$
By~(\ref{ih:1}), there exists $v_i\in V(X)$
such that $s_i\in A_{v_i}$. Setting
$
 u_i=x_{i-1}A_{v_i},
$ 
we then obtain
$
 \{x_{i-1},x_i\}\subseteq B_{u_i}^+.
$ 
In particular, for every $1\leq i<\ell$,
$
 x_i\in B_{u_i}^+\cap B_{u_{i+1}}^+.
$ 
Since $x_i$ is open, the preceding argument gives
a path
$
 P_i=(u_{i,0},u_{i,1},\ldots,u_{i,r_i})
$ 
in $Y'$ such that
$
 u_{i,0}=u_i,\  u_{i,r_i}=u_{i+1},
$ 
and
\[
 x_i\in L(\{u_{i,j-1},u_{i,j}\})
 \qquad\text{for }1\leq j\leq r_i.
\]
Here if $u_i=u_{i+1}$, we take $r_i=0$.

Starting from $q_0=(x_0,u_1)$, we construct the
sequence of pairs as follows. For each
$1\leq i\leq\ell$, first take the Cayley step
\[
 (x_{i-1},u_i)\longrightarrow(x_i,u_i).
\]
If $i<\ell$, follow this step by the changes
of bag along $P_i$,
\[
 (x_i,u_{i,0})
 \longrightarrow(x_i,u_{i,1})
 \longrightarrow\cdots
 \longrightarrow(x_i,u_{i,r_i}).
\]
Since $u_{i,0}=u_i$ and $u_{i,r_i}=u_{i+1}$,
these steps concatenate to give a sequence
$q_0,\ldots,q_\beta$ with
$q_0=(\id,u_1)$ and $ q_\beta=(\pi(y),u_\ell).$ 
Moreover by construction, after suppressing consecutive
repetitions, the first coordinates recover
$\mathcal P$, while the second coordinates give
a walk in $Y'$ from $u_1$ to $u_\ell$.

It remains to verify that $u_1,u_\ell\in V(K^+)$.
Since $\id\in B_{u_1}^+$ and
$\pi(y)\in B_{u_\ell}^+$, by \eqref{eq:tree-map}, we have 
\[
 u_1=A_{v_1}=\Phi(A_{v_1}),
 \qquad
 u_\ell=\pi(y)A_{v_\ell}
        =\Phi(yA_{v_\ell}).
\]
As $\id,y\in F$, both $B_{A_{v_1}}$ and
$B_{yA_{v_\ell}}$ intersect $F$. Therefore, by the choice
of $K$, we have
\[
 A_{v_1},yA_{v_\ell}\in V(K).
\]
Consequently, $u_1,u_\ell\in V(K^+)$. 
\end{proof}

It remains to show that, on $\mathcal A$, an
open connection in the quotient gives rise to
an open connection in the original Cayley graph.
This is established in Lemma~\ref{lem:lift-walk}
below.

\begin{lemma}[Lifting an open path]
\label{lem:lift-walk}
Under the above coupling,
\begin{equation}\label{eq:path-comparison}
 \mathcal A\cap
 \left\{\id\overset{\xi^+}{\longleftrightarrow}\pi(y)\right\}
 \subseteq
 \left\{\id\overset{\xi}{\longleftrightarrow}y\right\}.
\end{equation}
\end{lemma}

\begin{proof}
Suppose that $\mathcal A$ occurs and that
$\mathcal P$ is an open path from $\id$ to
$\pi(y)$ in $\operatorname{Cay}(\Gamma^+,S)$.
By Lemma~\ref{lem:record-walk}, there exists
a sequence of pairs
$
 q_0,q_1,\ldots,q_\beta
$ 
associated with $\mathcal P$. 
We mark a pair if its second coordinate belongs
to $V(K^+)$. By Lemma~\ref{lem:record-walk}(ii),
both $q_0$ and $q_\beta$ are marked. Let
\[
 0=k_0<k_1<\cdots<k_m=\beta
\]
be the indices of the marked pairs.
Since $\Phi$ is an isomorphism from $K$ onto
$K^+$, we may write
\[
 q_{k_j}=(z_j,\Phi(t_j)),
 \qquad t_j\in V(K),\quad 0\leq j\leq m.
\]
In particular, $z_0=\id$ and $z_m=\pi(y)$.

For each $0\leq j\leq m$, by
\eqref{eq:image-bag},
$
 z_j\in B_{\Phi(t_j)}^+
 =\pi(B_{t_j})\subseteq\pi(F_K).
$ 
Combining this with the fact that  $\pi$ is injective on $F_K$ by
\eqref{eq:local-injectivity}, there exists a
unique $\widetilde z_j\in F_K$ such that
$\pi(\widetilde z_j)=z_j$.
We call $\widetilde z_j$ the \emph{lift} of
$z_j$ in $F_K$.

As $B_{t_j}\subseteq F_K$ and $z_j\in\pi(B_{t_j})$,
we have $\widetilde z_j\in B_{t_j}$.
Moreover, by \eqref{eq:coupling-domination},
\[
 \xi_{\widetilde z_j}
 \geq\xi_{\pi(\widetilde z_j)}^+
 =\xi_{z_j}^+=1.
\]
Thus, for every $0\leq j\leq m$,
\begin{equation}\label{eq:marked-lifts}
 \widetilde z_j\in B_{t_j},
 \quad
 \pi(\widetilde z_j)=z_j,
 \quad
 \xi_{\widetilde z_j}=1.
\end{equation}
In particular, since $\id,y\in F_K$,
$
 \widetilde z_0=\id
 \ \text{and}\ 
 \widetilde z_m=y.
$

It remains to construct, for each $1\leq j\leq m$,
an open walk $W_j$ in $\operatorname{Cay}(\Gamma,S)$
from $\widetilde z_{j-1}$ to $\widetilde z_j$.
To this end, consider the segment
$
 q_{k_{j-1}},q_{k_{j-1}+1},\ldots,q_{k_j}
$ 
between two consecutive marked pairs.
We distinguish three cases.

\smallskip
\noindent\emph{Case 1. A Cayley step.}
Suppose that $k_j=k_{j-1}+1$ and the step is
a Cayley step. Then $t_{j-1}=t_j$ and
$
 \{z_{j-1},z_j\}
 \in E(\operatorname{Cay}(\Gamma^+,S)).
$ 
By \eqref{eq:adjacency-FK} and
\eqref{eq:marked-lifts},
\[
 \{\widetilde z_{j-1},\widetilde z_j\}
 \in E(\operatorname{Cay}(\Gamma,S)).
\]
Since both sites are open, we take $W_j$ to
be the walk consisting of this single edge.

\smallskip
\noindent\emph{Case 2. A change of bag.}
Suppose that $k_j=k_{j-1}+1$ and the step is
a change of bag. Then $z_{j-1}=z_j$.
By the uniqueness of the lift in $F_K$,
$ 
 \widetilde z_{j-1}=\widetilde z_j.
$ 
We take $W_j$ to be the walk of length zero
at this open site.

\smallskip
\noindent\emph{Case 3. An excursion outside $K^+$.}
Suppose that $k_j>k_{j-1}+1$.
Since all the intermediate pairs are unmarked,
the first step is a change of bag along an edge
\[
 f^+=\{\Phi(t_{j-1}),u'\},
 \qquad u'\notin V(K^+),
\]
and the last step is a change of bag corresponding
to the first return to $K^+$. 
By Lemma~\ref{lem:return-edge}, the last step
traverses $f^+$ in the reverse direction.
In particular,
\[
 \Phi(t_{j-1})=\Phi(t_j).
\]
Together with the fact that $\Phi$ is injective on $K$, we have
$t_{j-1}=t_j=:t$. 
Thus the segment has the form
\[
 (z_{j-1},\Phi(t))
 \longrightarrow(z_{j-1},u')
 \longrightarrow\cdots
 \longrightarrow(z_j,u')
 \longrightarrow(z_j,\Phi(t)).
\]
By the definition of a change of bag, we see that 
$ 
 z_{j-1},z_j\in L(f^+).
$ 
Moreover, by Corollary~\ref{cor:lift-label}, there exists
a unique edge $f=\{t,t'\}$ of $T$ such that
$\Phi(f)=f^+$, and
\[
 \Phi(t')=u',
 \qquad
 L(f^+)=\pi(B_t\cap B_{t'}).
\]
Since $B_t\cap B_{t'}\subseteq F_K$ and $\pi$
is injective on $F_K$, it follows that
\begin{equation}\label{eq:excursion-lifts}
 \widetilde z_{j-1},\widetilde z_j
 \in B_t\cap B_{t'}.
\end{equation}
Moreover, $t'\notin V(K)$, since
$\Phi(t')=u'\notin V(K^+)$. 
We now take $W_j$ to be a geodesic from
$\widetilde z_{j-1}$ to $\widetilde z_j$ in
$\operatorname{Cay}(\Gamma,S)$. By
\eqref{eq:outside-bag-distance} and
\eqref{eq:excursion-lifts},
\[
 d(\widetilde z_{j-1},\widetilde z_j)
 \leq d_*<d(\widetilde z_{j-1},F).
\]
Thus $W_j$ avoids $F$. Since all sites outside
$F$ are open, $W_j$ is an open path joining
$\widetilde z_{j-1}$ and $\widetilde z_j$.

In all three cases, $W_j$ is an open walk from
$\widetilde z_{j-1}$ to $\widetilde z_j$.
By concatenating $W_1,\ldots,W_m$, we get an open walk
\[
 \id=\widetilde z_0
 \xrightarrow{\ W_1\ }\widetilde z_1
 \xrightarrow{\ W_2\ }\cdots
 \xrightarrow{\ W_m\ }\widetilde z_m=y
\]
in $\operatorname{Cay}(\Gamma,S)$.
Erasing loops yields an open path from $\id$
to $y$, proving \eqref{eq:path-comparison}. 
\end{proof}

We are now ready to prove Lemma~\ref{lem:transfer}
by combining the probability estimate
\eqref{eq:detour-error} with the event inclusion
\eqref{eq:path-comparison}.

\begin{proof}[Proof of Lemma~\ref{lem:transfer}]
Fix $y\in\Gamma\setminus\{\id\}$, $p\in[0,1)$
and a finite set $F\subseteq\Gamma$ containing
$\id$ and $y$. Let $K$ be the finite subtree of
$T$ constructed above. By
\eqref{eq:local-injectivity}, for all sufficiently
large admissible $N$, the map $\pi$ is injective
on $F_K\supseteq F$. In particular,
$\pi(y)\ne\id$.

We now consider the coupling of $\xi$ and $\xi^+$
constructed above. By \eqref{eq:path-comparison}, we can see that 
\[
 \left\{\id\overset{\xi^+}{\longleftrightarrow}\pi(y)\right\}
 \subseteq
 \left\{\id\overset{\xi}{\longleftrightarrow}y\right\}
 \cup\mathcal A^c.
\]
Hence, by \eqref{eq:exterior}, \eqref{eq:coupling-marginals} and
\eqref{eq:detour-error}, we have
\begin{align}
 \widehat\tau_p^{\Gamma^+}(\id,\pi(y))
 &\leq\tau_{p,F^+}^{\Gamma^+}(\id,\pi(y))
 =\Pp\left(
 \id\overset{\xi^+}{\longleftrightarrow}\pi(y)
 \right)
 \nonumber\\
 &\leq\Pp\left(
 \id\overset{\xi}{\longleftrightarrow}y
 \right)+\Pp(\mathcal A^c)
 \leq\tau_{p,F}^\Gamma(\id,y)
 +M_K\left[1-(1-p)^{2^n}\right]^{2N-|E(K)|}.
 \label{eq:one-step-error}
\end{align}
In addition, 
since $n$, $p$, $K$ and $M_K$ are fixed as
$N\to\infty$ and $p<1$, we have
\[
 \lim_{N\to\infty}
 M_K\left[1-(1-p)^{2^n}\right]^{2N-|E(K)|}=0.
\]
Taking the upper limit in \eqref{eq:one-step-error}
and restoring the dependence on $N$, we obtain
\[
 \limsup_{N\to\infty}
 \widehat\tau_p^{\Gamma^+(N)}(\id,\pi_N(y))
 \leq\tau_{p,F}^\Gamma(\id,y),
\]
which proves \eqref{eq:transfer-fixed-F}.
Finally, taking the infimum over all finite
sets $F\subseteq\Gamma$ containing $\id$ and $y$
gives, by \eqref{eq:exterior},
\[
 \limsup_{N\to\infty}
 \widehat\tau_p^{\Gamma^+(N)}(\id,\pi_N(y))
 \leq\widehat\tau_p^\Gamma(\id,y).
\]
This proves Lemma~\ref{lem:transfer}.
\end{proof}

\subsection{Choice of the quotients}\label{subsec:choice}

We now combine Lemmas~\ref{lem:initial-separation}
and~\ref{lem:transfer} to choose the parameters
$(N_n)_{n\geq0}$ recursively so that
\eqref{eq:main-two-point} holds in $\Gamma_\infty$. 
The key observation is that the estimate in
Lemma~\ref{lem:transfer} holds simultaneously
for any finite collection of pairs
$(p,y)\in[0,1)\times(\Gamma\setminus\{\id\})$.
This allows us, when passing from $\Gamma_n$ to
$\Gamma_{n+1}$, to control the auxiliary connection probabilities associated with the sites chosen in $\Gamma_0,\ldots,\Gamma_n$, each at its respective parameter.

More precisely, fix $\Gamma=\Gamma_n$ and let
\[
 (p_i,x_i)\in[0,1)\times
 (\Gamma\setminus\{\id\}),
 \qquad 1\leq i\leq k.
\]
For every $\varepsilon>0$ and all sufficiently
large admissible $N$, we have $\pi_N(x_i)\ne\id$
and
\begin{equation}\label{eq:finite-transfer}
 \widehat\tau_{p_i}^{\Gamma^+(N)}
 (\id,\pi_N(x_i))
 \leq
 \widehat\tau_{p_i}^{\Gamma}(\id,x_i)
 +\varepsilon,
 \qquad 1\leq i\leq k.
\end{equation}
Indeed, it suffices to take $N$ larger than the
maximum of the finitely many thresholds provided
by Lemma~\ref{lem:transfer} for the individual
pairs $(p_i,x_i)$. 
By choosing a summable sequence of errors in
\eqref{eq:finite-transfer}, we can control the
cumulative error over all subsequent quotients.
This leads to the following proposition.

\begin{proposition}\label{prop:choice}
There exists a sequence of parameters
$(N_n)_{n\geq0}$ satisfying \eqref{eq:admissible}
for every $n\geq0$ such that Bernoulli site
percolation on $\operatorname{Cay}(\Gamma_\infty,S)$
satisfies
\[
 \inf_{y\in\Gamma_\infty\setminus\{\id\}}
 \tau_p^{\Gamma_\infty}(\id,y)=0
 \qquad\text{for every }p\in[0,1).
\]
\end{proposition}

\begin{proof}
For each $n\geq0$, set
$
 p_n=1-2^{-n-1}
 \ \text{and}\ 
 \varepsilon_n:=2^{-n-3}.
$ 
Then it is clear that  $p_n\uparrow1$, $\varepsilon_n\downarrow0$
and
\begin{equation}\label{eq:error-tail}
 \sum_{n=j}^{\infty}\varepsilon_n
 =2\varepsilon_j
 \qquad\text{for every }j\geq0.
\end{equation}

We will recursively choose sites
$y_n\in\Gamma_n\setminus\{\id\}$ and admissible
parameters $N_n$. For each $j\geq0$, we write
\[
 y_j^{(m)}=\pi_{j,m}(y_j)
 \quad(m\geq j),
 \qquad
 y_j^{(\infty)}=\pi_{j,\infty}(y_j)
\]
for the images of $y_j$ in the successive
quotients and in the limiting group, respectively.
In particular, we have $y_j^{(j)}=y_j$.
Suppose that $\Gamma_n$ has been constructed and
that the sites $y_0,\ldots,y_{n-1}$ have been
chosen so that
$
 y_j^{(n)}\ne\id, 
 \ 0\leq j<n .
$
For $n=0$, this condition is vacuous.
By Lemma~\ref{lem:initial-separation}, we may
choose $y_n\in\Gamma_n\setminus\{\id\}$ such that
\begin{equation}\label{eq:choice-yn}
 \widehat\tau_{p_n}^{\Gamma_n}(\id,y_n)
 <\varepsilon_n.
\end{equation}
Applying \eqref{eq:finite-transfer} to the
$n+1$ pairs
$
 (p_j,y_j^{(n)}),\  0\leq j\leq n,
$ 
with $\varepsilon=\varepsilon_n$, we may choose
a single admissible $N_n$ sufficiently large
that, for every $0\leq j\leq n$,
\begin{equation}\label{eq:nontrivial-images}
 y_j^{(n+1)}
 =\pi_n(y_j^{(n)})\ne\id
\end{equation}
and
\begin{equation}\label{eq:recursive-transfer}
 \widehat\tau_{p_j}^{\Gamma_{n+1}}
 (\id,y_j^{(n+1)})
 \leq
 \widehat\tau_{p_j}^{\Gamma_n}
 (\id,y_j^{(n)})+\varepsilon_n.
\end{equation}
This completes the recursive construction.

Fix $j\geq0$. By the choice of $y_j$ and
\eqref{eq:nontrivial-images}, we have
$
 y_j^{(m)}\ne\id
 \ \text{for every }m\geq j.
$ 
Combining this with 
Lemma~\ref{lem:limit}(1), we have 
\begin{equation}\label{eq:limit-nontrivial}
 y_j^{(\infty)}\ne\id\quad \text{for all }j\geq 0. 
\end{equation}
Moreover, iterating \eqref{eq:recursive-transfer}
for $n=j,\ldots,m-1$ and using
\eqref{eq:exterior}, \eqref{eq:choice-yn}
and \eqref{eq:error-tail}, we obtain, for every
$m\geq j$,
\begin{equation}\label{eq:decay-Gamma-m}
 \begin{aligned}
 \tau_{p_j}^{\Gamma_m}(\id,y_j^{(m)})
 &\leq
 \widehat\tau_{p_j}^{\Gamma_m}(\id,y_j^{(m)})
 \leq
 \widehat\tau_{p_j}^{\Gamma_j}(\id,y_j)
 +\sum_{n=j}^{m-1}\varepsilon_n
 \leq
 \varepsilon_j+\sum_{n=j}^{\infty}\varepsilon_n
 =3\varepsilon_j.
 \end{aligned}
\end{equation}

We next transfer the uniform bound
\eqref{eq:decay-Gamma-m} to $\Gamma_\infty$
by first restricting the connection event
to a finite ball.
Choose a word $w$ in $S$ representing $y_j$
in $\Gamma_j$, and fix an integer $R\geq|w|$.
Since the quotient maps preserve the generators,
the same word represents $y_j^{(m)}$ in $\Gamma_m$
and $y_j^{(\infty)}$ in $\Gamma_\infty$. Hence
\[
 y_j^{(m)}\in B_{\Gamma_m}(\id,R),
 \qquad
 y_j^{(\infty)}\in B_{\Gamma_\infty}(\id,R).
\]
By Lemma~\ref{lem:limit}(2),
for all sufficiently large $m$, the map
$\pi_{m,\infty}$ induces a rooted,
label-preserving isomorphism between the
two balls
$
 B_{\Gamma_m}(\id,R)
 \ \text{and}\ 
 B_{\Gamma_\infty}(\id,R).
$ 
Furthermore, by \eqref{eq:limit-compatibility},
\[
 \pi_{m,\infty}(y_j^{(m)})
 =\pi_{m,\infty}\circ\pi_{j,m}(y_j)
 =\pi_{j,\infty}(y_j)
 =y_j^{(\infty)}.
\]

For simplicity, write
$
 B_m(R)=B_{\Gamma_m}(\id,R),
$  
$ B_\infty(R)=B_{\Gamma_\infty}(\id,R),
$
and let $x\overset{B}{\longleftrightarrow}y$
denote the event that $x$ and $y$ are connected
by an open path contained in $B$.
Since Bernoulli site percolation has the same
law on the two balls under the above isomorphism,
it follows from \eqref{eq:decay-Gamma-m} that
\begin{align}\label{eq-boundpj}
 &\Pp_{p_j}^{\Gamma_\infty}
 \left(\id\overset{B_\infty(R)}{\longleftrightarrow}
 y_j^{(\infty)}\right)
=
 \Pp_{p_j}^{\Gamma_m}
 \left(\id\overset{B_m(R)}{\longleftrightarrow}
 y_j^{(m)}\right)
\leq
 \tau_{p_j}^{\Gamma_m}(\id,y_j^{(m)})
 \leq3\varepsilon_j.
\end{align}
Moreover, note that every finite path is contained in a sufficiently large ball. Hence, we have
\[
 \left\{\id\overset{B_\infty(R)}
 {\longleftrightarrow}y_j^{(\infty)}\right\}
 \uparrow
 \left\{\id\longleftrightarrow y_j^{(\infty)}\right\}
 \qquad\text{as }R\to\infty.
\]
As the bound in \eqref{eq-boundpj} is independent of $R$, from continuity we have 
\begin{equation}\label{eq:decay-Gamma-infty}
 \tau_{p_j}^{\Gamma_\infty}
 (\id,y_j^{(\infty)})
 \leq3\varepsilon_j.
\end{equation}

Finally, fix $p\in[0,1)$. Since $p_j\uparrow1$,
we have $p\leq p_j$ for all sufficiently large $j$.
By \eqref{eq:limit-nontrivial}, monotonicity
in $p$ and \eqref{eq:decay-Gamma-infty}, we arrive at 
\begin{align*}
 0
 &\leq
 \inf_{y\in\Gamma_\infty\setminus\{\id\}}
 \tau_p^{\Gamma_\infty}(\id,y)
 \leq
 \tau_p^{\Gamma_\infty}
 (\id,y_j^{(\infty)})
 \leq
 \tau_{p_j}^{\Gamma_\infty}
 (\id,y_j^{(\infty)})
 \leq3\varepsilon_j
 \longrightarrow0
 \qquad\text{as }j\to\infty.
\end{align*}
Hence, the proof is complete.  
\end{proof}

\subsection{Proof of Theorem~\ref{thm:example}
and a cubic example}\label{subsec:cubic}

\begin{proof}[Proof of Theorem~\ref{thm:example}]
Choose the sequence $(N_n)_{n\geq0}$ given by
Proposition~\ref{prop:choice}. Since each $N_n$
is admissible, Proposition~\ref{prop:oneend}
implies that the resulting group $\Gamma_\infty$
is one-ended and nonamenable.
Moreover, since $\pi_{0,\infty}$ is surjective, we have
$\Gamma_\infty=\langle a,b\rangle$, and 
by Lemma~\ref{lem:limit}(4) we have 
\[
 \alpha_\infty(a)=(a,\id),
 \qquad
 \alpha_\infty(b)=(\id,b).
\]
Together with the relations $a^4=b^4=\id$,
this implies that
$
 \operatorname{ord}(a)
 =\operatorname{ord}(b)=4.
$ 

For $S=\{a,a^{-1},b,b^{-1}\}$, by 
Proposition~\ref{prop:choice} we can see that 
\[
 \inf_{y\in\Gamma_\infty\setminus\{\id\}}
 \tau_p^{\Gamma_\infty}(\id,y)=0
 \qquad\text{for every }p\in[0,1).
\]
It follows from Corollary~\ref{cor:generating-set}
that, for every finite symmetric generating set
$S'$ of $\Gamma_\infty$,
\[
 p_u(\operatorname{Cay}(\Gamma_\infty,S'))
 =p_u^{\mathrm s}(\operatorname{Cay}(\Gamma_\infty,S'))
 =1.\qedhere
\]
\end{proof}

\smallskip
\noindent\textbf{A cubic example.}
The Cayley graph
$\operatorname{Cay}(\Gamma_\infty,S)$ constructed
above is $4$-regular. Therefore, it is natural to
ask whether one can obtain a \emph{cubic} Cayley
graph, that is, a Cayley graph in which every
vertex has degree three, with the same properties.

We first show that this cannot be achieved by
changing the generating set of $\Gamma_\infty$.
Consider the composite surjective homomorphism
\[
 \beta:\Gamma_\infty
 \xrightarrow{\ \alpha_\infty\ }C_4\times C_4
 \xrightarrow{\ q\ }C_2\times C_2,
\]
where $q$ is the natural quotient map. Since
\[
 \ker q
 =\langle a^2\rangle\times\langle b^2\rangle
 =\{h\in C_4\times C_4:h^2=\id\},
\]
we have
\begin{equation}\label{eq:involution-image}
 g^2=\id
 \quad\Longrightarrow\quad
 \beta(g)=\id
 \qquad(g\in\Gamma_\infty).
\end{equation}

Suppose that $\Gamma_\infty$ admits a symmetric
generating set $S'$ with $|S'|\leq3$.
Since $S'$ is symmetric, it contains at most one
pair $\{g,g^{-1}\}$ of distinct mutually inverse
elements. By \eqref{eq:involution-image}, all
remaining elements of $S'$ have trivial image
under $\beta$. Moreover,
\[
 \beta(g^{-1})=\beta(g)^{-1}=\beta(g),
\]
since every element of $C_2\times C_2$ has
order dividing two. Consequently,
$
 |\langle\beta(S')\rangle|\leq2,
$ 
contradicting the surjectivity of $\beta$, since
\[
 \langle\beta(S')\rangle
 =\beta(\langle S'\rangle)
 =\beta(\Gamma_\infty)
 =C_2\times C_2.
\]
Thus every symmetric generating set of
$\Gamma_\infty$ contains at least four elements. Since $S=\{a,a^{-1},b,b^{-1}\}$ is a symmetric generating set of cardinality four, the minimum degree of a Cayley graph of $\Gamma_\infty$ is exactly four.

To obtain a cubic example, we modify the initial
free product in our construction so that one of
the two generators is an involution. The remaining
steps of the construction can then be carried out
with only minor changes.

\begin{corollary}\label{cor:cubic}
There exist a one-ended nonamenable group
$\Lambda$ and a symmetric generating set
$S\subseteq\Lambda\setminus\{\id\}$ with $|S|=3$
such that
\[
 p_u(\operatorname{Cay}(\Lambda,S))
 =p_u^{\mathrm s}(\operatorname{Cay}(\Lambda,S))
 =1.
\]
\end{corollary}

\begin{proof}
We replace the initial group $C_4*C_4$ by
\[
 \Gamma_0=C_8*C_2
 =\langle a,b\mid a^8=b^2=\id\rangle
\]
and take $S=\{a,a^{-1},b\}$.
The choice of $C_8$ allows us to map this factor
onto $C_4$ while retaining a nontrivial involution
in the kernel.

More precisely, let
\[
 P_0=C_8\times C_2,
 \qquad
 Q=C_4*C_2
 =\langle\bar a,\bar b
   \mid\bar a^4=\bar b^2=\id\rangle.
\]
Define the surjective homomorphisms
$\rho_0=\alpha:\Gamma_0\to P_0$ and
$\eta_0:\Gamma_0\to Q$ by
\begin{equation}\label{eq:cubic-maps}
 \rho_0(a)=(a,\id),
 \quad \rho_0(b)=(\id,b),\quad 
 \eta_0(a)=\bar a,
 \quad \eta_0(b)=\bar b.
\end{equation}

With $P_0$, $Q$ and $\alpha$ replaced by the
above choices, the induction hypotheses
(\ref{ih:1})--(\ref{ih:3}) hold for $\Gamma_0$.  Indeed, the initial path
consists of a single edge with trivial edge group
and vertex groups $\langle a\rangle$ and
$\langle b\rangle$, giving~(\ref{ih:1}).
Moreover, since $\rho_0$ is injective on both factors,
(\ref{ih:2}) holds with $\sigma$ equal to the
identity map on $P_0$. Finally,
(\ref{ih:3})(a) follows from \eqref{eq:cubic-maps},
and for~(\ref{ih:3})(b) we take $c=a^4$, since
$ 
 c\ne\id,\  c^2=\id$
and $\eta_0(c)=\bar a^4=\id.$

The induction step in
Section~\ref{subsec:induction} applies with these
modified initial groups and homomorphisms.
In particular, for each edge $e$, we still have
$\eta(c_e)=\id$ by~(\ref{ih:3})(b).
Moreover, since the vertex group containing $d_e$
embeds in $P$, it follows from
\eqref{eq:admissible-power} that
$d_e^{N/2}=\id$. Hence
\[
 \eta(t_e^{N/2})
 =\eta(c_ed_e)^{N/2}
 =\eta(d_e)^{N/2}
 =\id.
\]
Thus the factorization in
\eqref{eq:factored-maps} remains valid.

To illustrate the effect of this modification,
consider the first quotient, with $N=N_0$.
Taking $c=a^4$ and $d=b$, we obtain the enlarged
edge groups $\langle a^4\rangle$ and
$\langle b\rangle$, both of order two.
Since the initial edge group $E_e$ is trivial,
the projection
\[
 \operatorname{pr}_2:H_e\longrightarrow D_{2N}
\]
is an isomorphism, as its kernel is $E_e$.
Under this identification, $a^4$ and $b$
correspond to the two generating reflections of
$D_{2N}$.
Therefore, the expanded path of groups is 
\[
 \langle a\rangle
 \mathrel{\overset{\langle a^4\rangle}
 {\longleftrightarrow}}
 D_{2N}
 \mathrel{\overset{\langle b\rangle}
 {\longleftrightarrow}}
 \langle b\rangle.
\]
Since the edge group $\langle b\rangle$ coincides
with the vertex group at the right endpoint,
collapsing this edge yields the reduced path
\[
 \langle a\rangle
 \mathrel{\overset{\langle a^4\rangle}
 {\longleftrightarrow}}
 D_{2N}.
\]
In particular,
\[
 \Gamma_1
 =\langle a\rangle*_{\langle a^4\rangle}D_{2N},
 \qquad b\in D_{2N}.
\]
By \eqref{eq:central} and \eqref{eq:factored-maps},
the half-turn
\[
 z_e=(a^4b)^{N/2}
\]
is a central involution in $D_{2N}$ satisfying
$
 z_e\notin\langle a^4\rangle,
 \  \eta_1(z_e)=\id.
$ 
Thus $z_e$ satisfies~(\ref{ih:3})(b) for the
remaining edge.

Let $\Lambda$ be the direct limit of the resulting
sequence of quotients. The proof of
Lemma~\ref{lem:limit} applies with the modified
groups $P_0$ and $Q$. In particular, $\Lambda$
admits surjective homomorphisms
\[
 \Lambda\longrightarrow C_8\times C_2
 \qquad\text{and}\qquad
 \Lambda\longrightarrow C_4*C_2.
\]
Since $C_4*C_2\cong C_2*C_4$ is nonamenable,
so is $\Lambda$.

Furthermore, for every $n\geq0$, the finite
vertex groups of $X_n$ embed in $\Lambda$
and generate $\Lambda$. Identifying these groups
with their images, we have
\[
 |A_v\cap A_w|\geq2^n
 \qquad\text{for every }\{v,w\}\in E(X_n).
\]
Hence, the proof of Proposition~\ref{prop:oneend}  shows that $\Lambda$ has one end.

It remains to choose the parameters so that
the required percolation properties hold.
Recall that the geometric arguments in
Section~\ref{subsec:geometry} are carried out
on the expanded path of groups before any
collapses. Thus they also apply to the
first quotient above, in which the edge incident
to $\langle b\rangle$ is subsequently collapsed.
In particular, the edge labels of each polygon
still form a partition of the corresponding new
bag, as in
Lemma~\ref{lem:polygons}(1).

Moreover, by~(\ref{ih:1}), each generator belongs
to a vertex group, so every Cayley edge is
contained in a bag. The initial Bass--Serre tree $T_0$ is now
the $(8,2)$-biregular tree, since the initial edge group is trivial
and the two vertex groups have orders eight and two.
For Lemma~\ref{lem:initial-separation}, all that is needed from
the proof of Proposition~\ref{prop:many-ends-before-limit} is that
each $T_n$ is infinite and locally finite. Indeed, $\Gamma_n$
maps onto the infinite group $Q$, so every finite vertex group
has infinitely many cosets, and \eqref{eq:tree-degree} gives
finite degrees. Consequently, the proofs of
Lemmas~\ref{lem:initial-separation}
and~\ref{lem:transfer} apply without change.
Choosing the parameters recursively as in the
proof of Proposition~\ref{prop:choice}, we obtain
\[
 \inf_{y\in\Lambda\setminus\{\id\}}
 \tau_p^\Lambda(\id,y)=0
 \qquad\text{for every }p\in[0,1).
\]
It follows from Corollary~\ref{cor:generating-set}
that
\[
 p_u(\operatorname{Cay}(\Lambda,S))
 =p_u^{\mathrm s}(\operatorname{Cay}(\Lambda,S))
 =1.
\]
Finally, the surjection from $\Lambda$ onto
$C_8\times C_2$ ensures that $a,a^{-1}$ and $b$
are distinct and nontrivial in $\Lambda$.
Thus $\operatorname{Cay}(\Lambda,S)$ is cubic.
\end{proof}


\appendix

\section{Proof of Lemma~\ref{lem:tree-free-product}}
\label{app:stabilizers}

\begin{proof}
Recall that in Section~\ref{subsect-trees}, we constructed
a group acting on a tree from a path of groups. Here we
proceed in the reverse direction. Starting with the action
of $G$ on $T$, we equip the quotient graph
$Y=G\backslash T$ with vertex and edge groups and then
recover $G$ by Serre's structure theorem.

First, we observe that the action of $G$ on $T$ is without
inversions. Indeed, any element interchanging the two
endpoints of an edge $f$ would be a nontrivial element
of $\operatorname{Stab}_G(f)$, contrary to our assumption.

Now let $\pi:T\to Y$ be the natural projection and let $S$
be a spanning tree of $Y$. We first choose a representative
$t_v\in\pi^{-1}(v)$ for each $v\in V(Y)$ such that the
chosen vertices span a copy of $S$ in $T$. 
To this end, fix a root $v_0$ of $S$ and choose
$t_{v_0}\in\pi^{-1}(v_0)$. Suppose that $t_v$ has
been chosen and that $w$ is a child of $v$ in $S$.
For the edge $e=\{v,w\}\in E(S)$, choose an edge
$f=\{x,y\}\in E(T)$ satisfying
\[
 \pi(f)=e,\qquad \pi(x)=v,\qquad \pi(y)=w.
\]
Since $\pi(x)=\pi(t_v)$, there exists $g\in G$ such
that $gx=t_v$. Set
$
 t_w=gy.
$ 
Then $\pi(t_w)=w$ and $\{t_v,t_w\}\in E(T)$.
Proceeding inductively along $S$, we obtain a subtree
$\widetilde S$ of $T$ such that
\[
 V(\widetilde S)=\{t_v:v\in V(Y)\}
 \quad\text{and}\quad
 \pi|_{\widetilde S}:\widetilde S\to S
\]
is a graph isomorphism.

We now associate a graph of groups $(\mathcal G,Y)$
with the action of $G$ on $T$. For each $v\in V(Y)$,
assign the vertex group
\[
 G_v:=\operatorname{Stab}_G(t_v).
\]
For each $e\in E(S)$, let $\widetilde e$ be its unique
lift in $\widetilde S$. 
Moreover, for each $e\in E(Y)\setminus E(S)$,
choose an orientation of $e$ and a lift $\widetilde e$
whose initial vertex is the chosen representative of
the initial vertex of $e$. By assumption, the corresponding
edge groups satisfy
\[
 G_e:=\operatorname{Stab}_G(\widetilde e)
 =\{\id\}
 \qquad\text{for every }e\in E(Y).
\]
In particular, the embeddings of each edge group into
its endpoint groups are uniquely determined.

Let $\pi_1(\mathcal G,Y,S)$ denote the fundamental group
of this graph of groups relative to the spanning tree
$S$, as defined in Serre~\cite[Chapter~I, \S5.1]{serre}.
Since $T$ is a tree and the action is without inversions,
Serre's structure theorem
\cite[Chapter~I, \S5.4, Theorem~13, (1)$\Rightarrow$(3), p.~55]{serre} gives an
isomorphism
\begin{equation}\label{eq:serre-structure}
 \pi_1(\mathcal G,Y,S)\cong G,
\end{equation}
whose restriction to each vertex group $G_v$ is the
natural inclusion into $G$.

Since every edge group is trivial, the presentation of
$\pi_1(\mathcal G,Y,S)$ imposes no additional relations
among the vertex groups. Moreover, each unoriented edge
of $Y$ outside $S$ contributes one free generator.
It follows from Serre~\cite[Chapter~I, \S5.1, Example~1, p.~43]{serre} that
\begin{equation}\label{eq:serre-free-product}
 \pi_1(\mathcal G,Y,S)
 \cong F*\Bigl(\mathop{*}_{v\in V(Y)}G_v\Bigr),
\end{equation}
where $F$ is a free group of rank
$
 |E(Y)\setminus E(S)|
 =|E(Y)|-|V(Y)|+1.
$ 
Combining \eqref{eq:serre-structure} and
\eqref{eq:serre-free-product} yields
\eqref{eq:tree-free-product}.
\end{proof}

\noindent{\bf Acknowledgement.} \rm 
L.-J.\ Huang is partially supported by National Key R\&D Program of China No.\ 2023YFA1010400, the National Natural Science Foundation of China No.\ 12622110, 12471136, and the Fujian Natural Science Foundation Youth Project (No.\ 2026J0141). P.\ Tang is supported by the National Natural Science Foundation of China No.\ 12571151.

\bigskip 

\noindent{\bf Statement on AI use.}
The authors have been interested in
Question~\ref{q:one-end} since 2019.
Following the public release of ChatGPT-6.3 Astra,
the authors revisited this question with its
assistance. ChatGPT-6.3 Astra constructed the
counterexample presented in this paper and produced
an initial, condensed draft of the manuscript.
The authors carefully reviewed the proof of the
main theorem and those of all auxiliary results,
and substantially rewrote the manuscript to improve
the clarity and accessibility of the arguments.
During the revision process, the authors also used
ChatGPT-6.3 Astra to assist with the exposition
and language editing. The authors take full
responsibility for the mathematical content and
the final version of the manuscript.

\providecommand{\bysame}{\leavevmode\hbox to3em{\hrulefill}\thinspace}
\providecommand{\MR}{\relax\ifhmode\unskip\space\fi MR }
\providecommand{\MRhref}[2]{%
  \href{http://www.ams.org/mathscinet-getitem?mr=#1}{#2}
}
\providecommand{\href}[2]{#2}

\end{document}